%% file: main.tex
\documentclass{article}
\usepackage[utf8]{inputenx}
\usepackage{tikz-cd}
\usepackage{indentfirst}
\usepackage{microtype}
\usepackage{amsfonts}
\usepackage{mathtools}
\usepackage[english]{babel}
\usepackage{euscript}
\usepackage{setspace}
\usepackage{amsthm}
\usepackage[bottom]{footmisc}
\usepackage{bbm}
\usepackage{xpatch}
\usepackage{pgfplots}
\pgfplotsset{compat = 1.15}
\usetikzlibrary{arrows.meta}
\usepackage{amsmath,url}
\usepackage{wrapfig}
\usepackage{dsfont} 
\usepackage{caption}
\usepackage{float}
\usepackage{bm}
\usepackage [a4paper, top=3.5cm, bottom=3.5cm, left=3.3cm, right=3.3cm] {geometry}
\usepackage{comment}
\usepackage{todonotes}
\usepackage{amssymb}
\usepackage{overpic}
\usepackage{mathrsfs} 
\usepackage{hyperref}
\usepackage{makeidx}

\usepackage{resmes}

\usepackage{graphicx}
\usepackage[export]{adjustbox}
\graphicspath{ {./images/} }

\usepackage{diagbox}
\usepackage{makecell}

\usepackage{lettrine}
\theoremstyle{definition}
\newtheorem{definition}{Definition}[section]
\newtheorem{theorem}[definition]{Theorem}
\newtheorem{proposition}[definition]{Proposition}
\newtheorem{example}[definition]{Example} 
\newtheorem{rk}[definition]{Remark}
\newtheorem{lemma}[definition]{Lemma}

\newtheorem{corollary}[definition]{Corollary}

\let\oldexample\example
\renewenvironment{example}[1][] 
  {\if\relax\detokenize{#1}\relax\oldexample\else\oldexample[#1]\fi
   \pushQED{\qed}\ignorespaces} 
  {\hfill$\blacklozenge$\par}                  

\usepackage{stackengine}

\newcommand{\eval}{\mathbb{E}}

\newcommand{\vertiii}[1]{\left|\!\left|\!\left|#1\right|\!\right|\!\right|}

 \newcommand{\calB}{\mathcal{B}} 
  
  \newcommand{\calI}{\mathcal{I}}
  \newcommand{\calL}{\mathcal{L}}
\newcommand{\calM}{\mathcal{M}} \newcommand{\calN}{\mathcal{N}} \newcommand{\calO}{\mathcal{O}}
\newcommand{\calP}{\mathcal{P}}  
\newcommand{\calS}{\mathcal{S}}  
  \newcommand{\calX}{\mathcal{X}}

\newcommand{\Tr}{\mathrm{Tr}}  
\newcommand{\Law}{\mathcal{L}} 

\newcommand{\set}[1]{\left \{ #1 \right \} }

\renewcommand{\sp}[2]{ \left \langle #1  ,    #2  \right  \rangle } 

\renewcommand{\inf}{\mathop{\mathrm{inf}\vphantom{\mathrm{sup}}}}

\newcommand{\E}{\mathbb{E}}
\newcommand{\R}{\mathbb{R}}
\newcommand{\N}{\mathbb{N}}

\renewcommand{\P}{\mathbb{P}}

\renewcommand{\d}{\textnormal{d}}

\newcommand{\norm}[1]{\left\lVert #1 \right\rVert}

\newcommand*\samethanks[1][\value{footnote}]{\footnotemark[#1]}

\title{Mean Field Limits for Stochastic Hilbert-Space-Valued Particle Systems on Digraph Measures}
\author{ Christian Kuehn\thanks{Technical University of Munich, School of Computation, Information and Technology, Department of Mathematics, Boltzmannstraße 3, 85748 Garching, Germany. E-Mail: ckuehn@ma.tum.de, giacomo.landi@tum.de}, Giacomo Landi\samethanks, Alejandro Morera Alvarez\samethanks}
\date{\today}

\begin{document}

\maketitle

\begin{abstract}
\input{abstract}
\end{abstract}
\tableofcontents
\input{Intro}
\input{Prerequisites}
\input{Main_Results}
\input{Discussion}
\input{Proofs_Main_Results}
\textbf{Statement on the use of AI:} AI tools were used for the preparation of this paper. First, they helped in the exploration of the mean-field and applications literature after the author had already read several classical publications. Second, they were used to improve and enhance the author's writing and idea-structuring. Third, they were used for image generation and typesetting of LaTeX formulas. Fourth, the tools served as a brainstorming partner when the author was unsure of how to proceed, explored alternative proof approaches, or to assess whether some argument/assumption from the author was mathematically rigorous enough. Suggestions were checked and developed in detail with the author's knowledge and the necessary literature. Tougher and deeper questions were instead addressed to and discussed with either co-authors via emails or in meetings.
\bibliographystyle{abbrv}
\bibliography{zReference}
\input{Appendix}

\end{document}

%% file: abstract.tex
We develop a mean-field theory for stochastic interacting particle systems on separable Hilbert spaces with heterogeneous interactions described by digraph measures. Extending recent finite-dimensional digraph-measure results to systems with quasi-contractive semigroup generators, we introduce a label-dependent limiting object, the independent process, and prove its well-posedness, label regularity, and quantitative coupling estimates. These results yield a mean-field convergence theorem for the finite particle system, including continuous label-weighted observables, and a weak Fokker--Planck equation for the limiting marginals. We further show that the Lipschitz conditions governing label regularity are sharp.

%% file: Intro.tex
\begin{section}{Introduction}\label{sec:intro}
Random systems of interacting particles arise naturally in the mathematical description of collective phenomena, where the evolution of each individual component is influenced by the state of the surrounding system. In many applications, two features are simultaneously present: the interaction between particles is heterogeneous, being determined by an underlying network structure~\cite{rodrigues2016kuramoto,berner2023adaptive}, and the state of each particle is itself infinite-dimensional~\cite{de2025stochastic,bauer2019mckean}. The aim of this work is to study a mean-field limit in which both of these features are kept.\\

For $N\in\N$, we consider a system of $N$ interacting particles whose states $u_i^N(t)$ evolve in a separable Hilbert space $H$ according to the system of stochastic evolution equations
\begin{equation}\label{eq:particle-system}
du_i^N(t) = L u_i^N(t)\,\d t + \frac{1}{N}\sum_{j=1}^{N} A^N_{ij}\, g(u_i^N(t), u_j^N(t))\,\d t + \frac{1}{N}\sum_{j=1}^{N} \hat{A}^N_{ij}\, h(u_i^N(t), u_j^N(t))\,\d W^Q_i(t),
\end{equation}
for $i=1,\ldots,N$. Here, $L$ is the generator of a quasi-contractive strongly continuous semigroup on $H$, $\{W^Q_i\}_{i=1}^N$ is a family of independent generalized $Q$-Wiener processes, and $g: H\times H\to H$, $h: H\times H\to L_2^{0,Q}$
are bounded Lipschitz interaction functions. The matrices $A^N=(A^N_{ij})_{i,j=1}^N$, $\hat A^N=(\hat A^N_{ij})_{i,j=1}^N$
encode the deterministic and stochastic interaction structures, respectively. The structure of the interaction terms in~\eqref{eq:particle-system} is relatively standard in the deterministic part, while the generality of node-state dependent ('multiplicative') noise involving a graph coupling between the noise terms is only rarely achieved in previous works. Furthermore, the reason for aiming to cover quasi-contractive semigroups is motivated by applications such as reaction-diffusion equations.\\

Our goal is to understand the limiting behavior of \eqref{eq:particle-system} as $N\to\infty$, while preserving the information contained in these heterogeneous interactions. The problem contains two features which have to be taken into account simultaneously. First, the state of each particle belongs to an infinite-dimensional space. Second, the particles are not assumed to interact through a homogeneous all-to-all network. Therefore, besides determining an effective equation for the limiting particle dynamics, we also have to describe an appropriate limit of the underlying interaction networks and incorporate this limit into the resulting mean-field equation.\\

In this setting, we establish well-posedness of the corresponding label-dependent limiting process, prove its regularity with respect to the graph label, and derive a quantitative coupling estimate with the finite particle system. This yields a mean-field convergence result on path space, which also holds when the empirical average is tested against a continuous function of the graph label. We further identify the limiting time marginals as a solution to a weak nonlinear Fokker--Planck equation and analyze the assumptions underlying the theory, including the sharpness of the label-regularity conditions.\\

Mean-field limits for interacting particle systems have been studied in many different settings, depending both on the particle dynamics and on the representation of the interaction structure. Classical results go back to the works of McKean \cite{mckean1966class,mckean1967propagation}, Braun and Hepp \cite{braun1977vlasov}, and Dobrushin \cite{dobrushin1979vlasov}; see also Sznitman \cite{sznitman2006topics} for the propagation-of-chaos approach.\\

First, in the deterministic setting, a large part of the classical theory concerns completely coupled systems, corresponding to $A^N_{ij}=1$. With exchangeable initial data, the particles are exchangeable and the interaction network does not contribute an additional variable to the limiting dynamics. More general systems of non-exchangeable particles have subsequently been considered by incorporating the graph structure into the limit. Different approaches have been developed depending on the chosen graph representation, including graphons \cite{lovasz2006limits,lovasz2012large,jabin2025mean,chiba2016mean,medvedev2014nonlinear,ayi2024large,ayi2026mean}, graphops \cite{backhausz2022action,gkogkas2022graphop}, and digraph measures \cite{kuehn2022vlasov}. In such settings, the limiting equation is typically of Vlasov type and keeps information on the network through an additional macroscopic variable.\\

Second, stochastic particle systems have also been studied for both homogeneous and heterogeneous interactions. In the homogeneous case one obtains the classical McKean--Vlasov stochastic differential equation \cite{mckean1966class,sznitman2006topics}; singular kinetic interactions have also been treated in \cite{bresch2025new}. When the interaction network is kept, graphon-based approaches have been considered in \cite{bayraktar2023graphon,bet2024weakly}. More recently, Kuehn and Pulido \cite{kuehn2026mean} studied finite-dimensional stochastic particle systems whose interaction networks converge in the sense of digraph measures, which cover graphons as a special case but include a much broader class of graph limits. In particular, they derived a mean-field limit in which the graph heterogeneity is represented by a continuum label and the limiting probability law depends explicitly on this additional variable.\\

In this work we use the strongly continuous semigroup $(S(t))_{t\ge0}$ generated by $L$ to formulate mild solutions of \eqref{eq:particle-system}. The quasi-contractive bound is used to obtain the stochastic-convolution maximal inequality needed for the estimates in the path supremum norm (cf. Lemma~\ref{lem:stoch-conv-max} and \nameref{H3}). However, there are different ways to approach the infinite-dimensional setting. In fact, there is a variational approach started by Pardoux \cite{pardoux1975equations} in his doctoral thesis and by Krylov--Rozovskii \cite{krylov2007stochastic}, and further developed by Pr\'ev\^{o}t--R\"ockner and Liu--R\"ockner, in which one works on a so-called Gelfand triple, and uses monotonicity, coercivity, and compactness arguments (see e.g.\ \cite{prevot2007concise}, \cite{liu2010spde}, \cite{liu2015stochastic}), instead of semigroup methods.\\

The system \eqref{eq:particle-system} can be viewed as an infinite-dimensional counterpart of the finite-dimensional digraph-measure setting. Indeed, for $H=\R^d$ and in the absence of the linear term $L$, one recovers a system closely related to the one considered in \cite{kuehn2026mean}. On the other hand, McKean--Vlasov stochastic evolution equations, which describe mean-field limits of systems with infinite-dimensional state spaces, have been studied; see, for example, \cite{hong2024mckean} and the references therein. These approaches typically consider homogeneous interactions. Our goal is therefore to study a setting in which both infinite-dimensional particle dynamics and a non-trivial limiting network structure are present.\\

To formulate the mean-field limit, it is convenient to work directly on path space. For $T>0$, let $\mathcal X_T\coloneqq C([0,T];H)$ and define the empirical path measure of the particle system by
$$\widehat\mu^N\coloneqq\frac{1}{N}\sum_{i=1}^N\delta_{u_i^N(\cdot)}\in\mathcal P(\mathcal X_T).$$
Its time marginals are given by
$$\widehat\mu_t^N\coloneqq(\operatorname{ev}_t)_\#\widehat\mu^N=\frac{1}{N}\sum_{i=1}^N\delta_{u_i^N(t)},\qquad t\in[0,T].$$
Because of the heterogeneous interaction structure, the limiting law is no longer described by a single probability measure, but by a family $(\mu_\alpha)_{\alpha\in I}$ indexed by the graph label $\alpha\in I=[0,1]$. We denote its time marginals by
$\mu_{\alpha,t}\coloneqq(\operatorname{ev}_t)_\#\mu_\alpha$ and introduce the averaged laws
$$\bar\mu\coloneqq\int_I\mu_\alpha\,\d\alpha,\qquad\bar\mu_t\coloneqq\int_I\mu_{\alpha,t}\,\d\alpha.$$
The limiting family is characterized through an associated independent process. Let $\eta,\hat{\eta}\in\calB(I,\mathcal M_+(I))$ be the digraph measures describing the limiting deterministic and stochastic interaction structures, respectively; the detailed description of digraph measures is given later but for now we can just think of them as families of measures on $I$ encoding the edges of the graph, i.e., they are measure-theoretic generalizations of graphons. For each $\alpha\in I$, with initial datum $\bar u_{\alpha,0}$ and generalized $Q$-Wiener process $W_\alpha^Q$ as in \nameref{H7}, we consider
\begin{align}
\bar u_\alpha(t)={}&S(t)\bar u_{\alpha,0}+\int_0^tS(t-s)\int_I\int_Hg\bigl(\bar u_\alpha(s),y\bigr)\,\mu_{\beta,s}(\d y)\,\eta^\alpha(\d\beta)\,\d s\nonumber\\&+\int_0^tS(t-s)\int_I\int_Hh\bigl(\bar u_\alpha(s),y\bigr)\,\mu_{\beta,s}(\d y)\,\hat{\eta}^{\,\alpha}(\d\beta)\,\d W_\alpha^Q(s),
\end{align}
with the consistency relation
$$\mu_\alpha=\mathcal L\bigl(\bar u_\alpha(\cdot)\bigr):=\textnormal{Law}\bigl(\bar u_\alpha(\cdot)\bigr).$$
For each fixed $\alpha$, the interaction with the remaining particles is therefore replaced by an interaction with their laws, while the heterogeneity of the underlying network is kept through the fiber measures $\eta^\alpha$ and $\hat{\eta}^{\,\alpha}$.
Our mean-field result shows that, under suitable assumptions on the particle dynamics and on the convergence of the interaction graphs, the empirical path measures converge to the averaged law $\bar\mu=\int_I\mu_\alpha\,\d\alpha$ of the independent process, that is, to the average over all labels of the laws $\mu_\alpha$ introduced above. Specifically, if the digraph measures associated with $A^N$ and $\hat A^N$ converge to $\eta$ and $\hat\eta$, respectively, then
$$\widehat\mu^N\longrightarrow\bar\mu=\int_I\mu_\alpha\,\d\alpha$$
weakly in probability as $N\to\infty$. The average over the labels appears because the empirical measure does not keep track of which particle carries which label. The label-resolved information is nevertheless present in the limit: it is carried by the family $(\mu_\alpha)_{\alpha\in I}$ itself, and it can be recovered from the particle system through empirical averages weighted by a function of the label (Theorem~\ref{thm:weighted-mfl}). Moreover, the time marginals $(\mu_{\alpha,t})_{\alpha\in I}$ of the independent process solve a system of infinite-dimensional nonlinear Fokker--Planck equations, which are coupled across the labels through the fiber measures. In weak form, for cylindrical test functions $\phi$, they satisfy
\begin{align}
\int_H \phi(x)\,\mu_{\alpha,t}(\d x)={}&\int_H \phi(x)\,\mu_{\alpha,0}(\d x)+\int_0^t\int_H\langle x,L^\ast D\phi(x)\rangle_H\,\mu_{\alpha,s}(\d x)\,\d s\nonumber\\
&+\int_0^t\int_H\left\langle D\phi(x),\int_I\int_Hg(x,y)\,\mu_{\beta,s}(\d y)\,\eta^\alpha(\d\beta)\right\rangle_H\mu_{\alpha,s}(\d x)\,\d s\nonumber\\
&+\frac12\int_0^t\int_H\operatorname{Tr}\left(\Sigma_\mu^\alpha(s,x)\Sigma_\mu^\alpha(s,x)^\ast D^2\phi(x)\right)\mu_{\alpha,s}(\d x)\,\d s,
\end{align}
where
$$\Sigma_\mu^\alpha(s,x)\coloneqq\int_I\int_Hh(x,y)\,\mu_{\beta,s}(\d y)\,\hat{\eta}^{\,\alpha}(\d\beta).$$
Thus, the limiting dynamics keep both the infinite-dimensional evolution generated by $L$ and the heterogeneous interaction structure encoded by the limiting digraph measures.\\

The paper is organized as follows. Section~\ref{sec:prerequisites} introduces the notation and the digraph-measure framework used throughout the paper. In Section~\ref{sec:main-results}, we present the well-posedness and label-regularity results, the quantitative coupling estimate, the resulting mean-field convergence and its label-weighted extension, and the Fokker--Planck equation. Section~\ref{sec:discussion} discusses the sharpness of the label-regularity assumptions. The proofs of the main results are given in Section~\ref{sec:proofs}, while additional proofs, including that of the well-posedness of the independent process, are collected in Appendices~\ref{App_A} and~\ref{subsec:existence}.
\end{section}

%% file: Prerequisites.tex
\begin{section}{Prerequisites}\label{sec:prerequisites}
\begin{subsection}{Wiener Processes on Hilbert Spaces}
Throughout this section, let $(H, \langle\cdot,\cdot\rangle_H)$ be a separable Hilbert space, and endow it with its norm topology $\calO(\|\cdot\|_H)$, as well as with its corresponding Borel $\sigma$-field $\calB(H) \coloneqq \sigma(\calO(\|\cdot\|_H))$. We write $\calP(H)$ for the set of all Borel probability measures on $H$. Let $T>0$ and let $(\Omega,\mathcal F,\mathbb P,(\mathcal F_t)_{t\ge0})$ be a filtered probability space. All Wiener processes in this section are taken with respect to this filtration, i.e.\ they are adapted and, for $0\le s\le t$, their increments from $s$ to $t$ are independent of $\mathcal F_s$. We follow both Da Prato and Zabczyk \cite{da2014stochastic} and Hairer \cite{hairer2009introduction}. The class of bounded linear operators on $H$ will be denoted by $\mathcal{S}_\infty(H)$, and we denote by $\mathcal{S}_1(H)\subseteq\mathcal{S}_\infty(H)$ the class of non-negative self-adjoint trace-class operators.
\begin{definition}\label{def:U0}
    Let $(U, \langle\cdot,\cdot\rangle_U)$ be a separable Hilbert space and let $Q\in\calS_\infty(U)$ be non-negative and self-adjoint. We write
    $$U_0\coloneqq Q^{1/2}(U)$$
    and equip it with the inner product $\langle u, v\rangle_{U_0} = \langle Q^{-1/2}u, Q^{-1/2}v\rangle_U$ for $u,v\in Q^{1/2}(U)$, where $Q^{-1/2}$ denotes the inverse of $Q^{1/2}$ restricted to $(\ker Q)^\perp$.
\end{definition}
When $Q$ is trace class, the space $U_0$ is the \textbf{Cameron--Martin space} of the Gaussian measure $\calN(0,Q)$, which is well defined due to \cite{da2014stochastic}, Proposition 2.18. We will only need it as the domain of the Hilbert--Schmidt operators for which the stochastic integral below is defined.

\begin{definition}[$Q$-Wiener Process, {\cite{da2014stochastic}{, Section 4.1}}]\label{def:QWiener}
    Let $Q\in\calS_1(U)$. A $U$-valued stochastic process $W^Q$ is a \textbf{$Q$-Wiener process}, if $W^Q(0)=0$, it has continuous trajectories and independent increments, and
    \begin{equation*}
        W^Q(t)-W^Q(s)\sim\calN\bigl(0,(t-s)Q\bigr), \qquad 0\le s\le t.
    \end{equation*}
\end{definition}
The trace-class assumption on $Q$ is what makes the above process $U$-valued. It excludes, however, one of the most common noises in applications, namely space-time white noise, which has the identity as covariance on $U=L^2(D)$ for a spatial domain $D$ and which drives, for instance, stochastic reaction-diffusion equations (cf.\ \cite{da2014stochastic,hairer2009introduction}). Dropping the trace-class assumption, one is led to the following weaker notion. We work with it throughout, because it covers trace-class and cylindrical noise at the same time and comes at no additional cost: the stochastic integral below only involves the space $U_0$ and integrands in $L_2(U_0,H)$, and it is constructed in essentially the same way in both cases.

\begin{definition}[Generalized Wiener Process, {\cite{da2014stochastic}{, Section 4.1.2}}]\label{def:gen-wiener}
A \textbf{generalized Wiener process} on $U$ is a linear mapping $a\mapsto \sp{W(\cdot)}{a} \coloneqq W_a(\cdot)$ from $U$ to real-valued Wiener processes, continuous in the sense that
\begin{equation*}
\lim_{n\to\infty}\|a_n - a\|_U = 0 \implies \lim_{n\to\infty}\mathbb{E}|W_a(t) - W_{a_n}(t)|^2 = 0, \qquad \forall\,t\geq 0.
\end{equation*}
There exists a self-adjoint non-negative operator $Q \in \calS_{\infty}(U)$ on $U$ such that
\begin{equation*}
\mathbb{E}[W_a(t)\,W_b(s)] = (t\wedge s)\,\langle Qa, b\rangle_U, \qquad a,b\in U,\; t,s\geq 0.
\end{equation*}
The operator $Q$ is called the \textbf{covariance} of the generalized Wiener process and we write $W^Q$ instead of $W$. When $Q = I$ (the identity), the process is called a \textbf{cylindrical Wiener process} on $U$.
\end{definition}
A generalized Wiener process need not take values in $U$, but it can always be realized as a Wiener process on a larger space.
\begin{proposition}[Realization on a Larger Space, {\cite{da2014stochastic}{, Sections 4.1.2 and 4.2.1}}]\label{prop:larger-space}
    Let $W^Q$ be a generalized Wiener process on $U$ with covariance $Q$. Then, there exists a separable Hilbert space $U_1$ such that the embedding $J\colon U_0\hookrightarrow U_1$ is Hilbert--Schmidt and such that $W^Q$ has a version with continuous trajectories in $U_1$. With respect to $U_1$, the process $W^Q$ is a $Q_1$-Wiener process in the sense of Def. \ref{def:QWiener} with $Q_1\coloneqq JJ^*\in\calS_1(U_1)$, and the stochastic integral defined below does not depend on the choice of $U_1$.
\end{proposition}
\begin{definition}\label{def:L02}
    Let $H$ and $U$ be separable Hilbert spaces.  The space
\begin{equation*}
L^{0,Q}_2 \coloneqq L_2(U_0, H)
\end{equation*}
is the set of \textbf{Hilbert--Schmidt operators} from $U_0$ to $H$, equipped with the norm
\begin{equation*}\label{eq:L02-norm}
\|\Phi\|_{L^{0,Q}_2}^2 = \sum_k\|\Phi(Q^{1/2}e_k)\|_H^2 = \operatorname{Tr}_H(\Phi\Phi^*).
\end{equation*}
Here, $(e_k)_k$ is an orthonormal basis of $(\ker Q)^\perp$, so that $(Q^{1/2}e_k)_k$ is an orthonormal basis of $U_0$, and $\Phi^*\colon H\to U_0$ is the Hilbert space adjoint of $\Phi$. We use this adjoint convention for all noise coefficients below. The space $L^{0,Q}_2$ is itself a separable Hilbert space.
\end{definition}
Hilbert--Schmidt operators form an ideal, in the sense that for every $B\in\calS_\infty(H)$ and every $\Phi\in L^{0,Q}_2$ we have $B\Phi\in L^{0,Q}_2$ with
\begin{equation}\label{eq:idealproperty}
    \norm{B\Phi}_{L^{0,Q}_2}\le\norm{B}_{\calS_\infty(H)}\norm{\Phi}_{L^{0,Q}_2}.
\end{equation}
We shall refer to this as the \textbf{ideal property}.
\begin{definition}
    An $L^{0,Q}_2$-valued stochastic process $\Phi\colon [0,T]\times\Omega \to L^{0,Q}_2$ is called \textbf{predictable}, if it is measurable with respect to the predictable $\sigma$-field generated by all left-continuous, $(\mathcal{F}_t)$-adapted processes.
\end{definition}
By defining 
\begin{equation*}
\mathcal{N}^2_{W^Q}(0,T; L^{0,Q}_2) \coloneqq \Bigl\{\Phi \text{ predictable, } L^{0,Q}_2\text{-valued} : \mathbb{E}\int_0^T \|\Phi(s)\|_{L^{0,Q}_2}^2\,\d s < \infty\Bigr\},
\end{equation*}
one can show, as in Section 4.2 of \cite{da2014stochastic}, that for $\Phi \in \mathcal{N}^2_{W^Q}(0,T; L^{0,Q}_2)$, the stochastic integral
\begin{equation*}
    \int_0^t \Phi(s)\,\d W^Q(s)
\end{equation*}
is well defined. Note that it takes values in $H$. For a predictable $U_0$-valued process $v$, the notation $\int_0^t\langle v(s),\d W^Q(s)\rangle_{U_0}$ denotes the scalar stochastic integral of the functional $z\mapsto\langle v(s),z\rangle_{U_0}$, whenever $\mathbb E\int_0^t\norm{v(s)}_{U_0}^2\,\d s<\infty$. For $\Phi\in\mathcal{N}^2_{W^Q}(0,T; L^{0,Q}_2)$ and a bounded predictable $H$-valued process $\xi$, we write $\int_0^t\langle \Phi(s)\,\d W^Q(s),\xi(s)\rangle_H$ and $\int_0^t\langle \xi(s),\Phi(s)\,\d W^Q(s)\rangle_H$ for $\int_0^t\langle \Phi(s)^*\xi(s),\d W^Q(s)\rangle_{U_0}$.
\begin{theorem}[It\^{o} Isometry, {\cite{da2014stochastic}{, Theorem 4.27, Eq. 4.30}}]\label{thm:ito-isom}
    For any $\Phi\in\mathcal{N}^2_{W^Q}(0,T; L^{0,Q}_2)$, the stochastic integral $\int_0^{\cdot}\Phi(s)\,\d W^Q(s)$ is a continuous, square-integrable $H$-valued martingale, and
\begin{equation}\label{eq:ito-isom}
\mathbb{E}\Bigl\|\int_0^t \Phi(s)\,\d W^Q(s)\Bigr\|_H^2 = \mathbb{E}\int_0^t \|\Phi(s)\|_{L^{0,Q}_2}^2\,\d s, \qquad t\in[0,T].
\end{equation}
\end{theorem}
The following maximal inequality is the Hilbert space analogue of the classical Burkholder--Davis--Gundy (BDG) inequality. It is perhaps one of the most important estimates for controlling stochastic integrals in \cite{kuehn2026mean} and will also be central in this work, now in the context of Hilbert spaces.
\begin{theorem}[Hilbert Space BDG Inequality, {\cite{da2014stochastic}{, Theorem 4.36}}]\label{thm:BDG}
For every $p > 0$ there exists a constant $c_p > 0$ such that for all $\Phi\in\mathcal{N}^2_{W^Q}(0,T; L^{0,Q}_2)$ and all $t\in[0,T]$,
\begin{equation*}\label{eq:BDG-p}
\mathbb{E}\sup_{s\in[0,t]}\Bigl\|\int_0^s \Phi(r)\,\d W^Q(r)\Bigr\|_H^{2p} \leq c_p\,\mathbb{E}\Bigl(\int_0^t \|\Phi(r)\|_{L^{0,Q}_2}^2\,\d r\Bigr)^p.
\end{equation*}
In particular, for the second moment, we have $c_1 = 4$ and therefore
\begin{equation}\label{eq:BDG}
\mathbb{E}\sup_{s\in[0,t]}\Bigl\|\int_0^s \Phi(r)\,\d W^Q(r)\Bigr\|_H^{2} \leq 4\,\mathbb{E}\int_0^t \|\Phi(r)\|_{L^{0,Q}_2}^2\,\d r.
\end{equation}
\end{theorem}
The stochastic convolutions in the mild formulation require a corresponding maximal inequality. They are not martingales, because the integrand $S(t-s)\Phi(s)$ depends on the upper limit $t$, so that Theorem~\ref{thm:BDG} does not apply to them, and the It\^o isometry only bounds $\sup_t\mathbb E\norm{\cdot}_H^2$, whereas all our estimates are in the path norm, that is, for $\mathbb E\sup_t\norm{\cdot}_H^2$. For contraction semigroups, a maximal inequality of this type is classical; see \cite{hausenblas2001note} and the references therein. The following lemma is therefore not new. We state it in the form needed below, namely for quasi-contractive semigroups as in \nameref{H3}, for generalized Wiener processes, and with the explicit constant $4e^{2\omega t}$, and we include the short proof by unitary dilation to keep the paper self-contained. It is also the reason why we assume quasi-contractivity in \nameref{H3}: for general $C_0$-semigroups, the factorization method \cite{daprato1987regularity} gives maximal estimates only for moments of order $p>2$ (cf.\ \cite{da2014stochastic}, Proposition 7.3), which does not fit the framework of this paper.

\begin{lemma}[Maximal Inequality for Stochastic Convolutions]\label{lem:stoch-conv-max}
Let $(S(t))_{t\ge0}$ be a $C_0$-semigroup on $H$ such that $\norm{S(t)}_{\calS_\infty(H)}\le e^{\omega t}$ for all $t\ge0$ and some $\omega\ge0$. Let $\Phi\in\mathcal N^2_{W^Q}(0,T;L_2^{0,Q})$. Then, the stochastic convolution
\begin{equation*}
  X(t)\coloneqq\int_0^t S(t-s)\Phi(s)\,\d W^Q(s),\qquad t\in[0,T],
\end{equation*}
admits a continuous $H$-valued modification. For this modification,
\begin{equation}\label{eq:stoch-conv-max}
  \mathbb E\sup_{0\le r\le t}\norm{X(r)}_H^2
  \le 4e^{2\omega t}\mathbb E\int_0^t\norm{\Phi(s)}_{L_2^{0,Q}}^2\,\d s,
  \qquad t\in[0,T].
\end{equation}
\end{lemma}
\begin{proof}
We use the unitary dilation argument of \cite[pp.~787--789]{hausenblas2001note}. The semigroup $R(t)\coloneqq e^{-\omega t}S(t)$ is a $C_0$-semigroup of contractions. The Sz.-Nagy dilation theorem for contraction semigroups \cite[Theorem~I.8.1]{sznagy1970harmonic}, applied to the complexification of $(R(t))_{t\ge0}$ and restricted to real scalars, gives a Hilbert space $\mathcal K$, an isometric embedding $J\colon H\to\mathcal K$, and a strongly continuous unitary group $(V(t))_{t\in\mathbb R}$ on $\mathcal K$ such that
\begin{equation*}
  R(t)=J^*V(t)J,\qquad t\ge0.
\end{equation*}
We may take $\mathcal K$ separable by using the minimal dilation. Set
\begin{equation*}
  Z(r)\coloneqq\int_0^r e^{-\omega s}V(-s)J\Phi(s)\,\d W^Q(s).
\end{equation*}
The integrand is predictable and
\begin{equation*}
  \norm{e^{-\omega s}V(-s)J\Phi(s)}_{L_2(U_0,\mathcal K)}^2
  =e^{-2\omega s}\norm{\Phi(s)}_{L_2^{0,Q}}^2.
\end{equation*}
Thus, $Z$ is a continuous square-integrable $\mathcal K$-valued martingale. Since bounded linear operators commute with the stochastic integral, the dilation identity gives, for each $r\in[0,T]$,
\begin{equation*}
  X(r)=e^{\omega r}J^*V(r)Z(r)
  \qquad\mathbb P\text{-almost surely}.
\end{equation*}
The right-hand side has continuous trajectories, by the strong continuity of $V$ and the continuity of $Z$, and therefore defines the required modification. Since $\norm{J^*}\le1$, $\norm{V(r)}=1$, and $\omega\ge0$, the martingale maximal inequality \eqref{eq:BDG} and the It\^o isometry yield
\begin{align*}
  \mathbb E\sup_{0\le r\le t}\norm{X(r)}_H^2
  &\le e^{2\omega t}\mathbb E\sup_{0\le r\le t}\norm{Z(r)}_{\mathcal K}^2\\
  &\le 4e^{2\omega t}\mathbb E\int_0^t e^{-2\omega s}\norm{\Phi(s)}_{L_2^{0,Q}}^2\,\d s\\
  &\le4e^{2\omega t}\mathbb E\int_0^t\norm{\Phi(s)}_{L_2^{0,Q}}^2\,\d s.
\end{align*}
This proves \eqref{eq:stoch-conv-max}.
\end{proof}
\end{subsection}


\begin{subsection}{Metric Measure Spaces and Digraph Measures}
Let $H$ and $U$ be separable Hilbert spaces, let $Q\colon U\to U$ be a non-negative self-adjoint operator, let $L\colon D(L)\subseteq H\to H$ be the infinitesimal generator of a $C_0$-semigroup $(S(t))_{t\ge0}$ on $H$ (cf. \cite{pazy2012semigroups}, Chapter 1), and $T>0$. We write
\begin{equation*}
  \mathcal X_T \coloneqq C([0,T];H),
  \qquad
  \norm{x}_{*,t}\coloneqq\sup_{0\le s\le t}\norm{x(s)}_{H},
  \qquad
  \norm{x}_{*,T}\coloneqq\sup_{0\le s\le T}\norm{x(s)}_{H}
\end{equation*}
for path space, the running supremum seminorm, and the full-time supremum norm. Since $H$ is separable, $\mathcal X_T$ is a Polish space under the supremum norm (cf. \cite{kechris2012classical}, Theorem 4.19). We write $\calB(\calX_T)$ for the Borel $\sigma$-field corresponding to the topology induced by the full-time supremum norm. For $t \in [0,T]$, let $\text{ev}_t: \calX_T \to H$ be the evaluation map at $t$, i.e.\,for $x \in \calX_T$, we set $\text{ev}_t(x) \coloneqq x(t)$. Finally, define $\calP(\calX_T)$ as the set of all Borel probability measures on $\calX_T$, and $\calP_2(\calX_T)$ and $\calP_2(H)$ as the sets of all probability measures on $\calX_T$ and on $H$, respectively, with finite second moment. We equip $\calP(\mathcal X_T)$ with the Borel $\sigma$-field induced by the topology of weak convergence, and $\calP_2(\mathcal X_T)$ with the Borel $\sigma$-field induced by the $2$-Wasserstein topology (cf. Def. \ref{def:W2t}). Since $\mathcal X_T$ is Polish, so is $\calP_2(\mathcal X_T)$ (cf. \cite{villani2009optimal}, Theorem 6.18), and the $2$-Wasserstein topology coincides on $\calP_2(\mathcal X_T)$ with the topology of weak convergence together with convergence of second moments (cf. \cite{villani2009optimal}, Def. 6.8 and Theorem 6.9). All measurability statements below refer to these Borel $\sigma$-fields on the corresponding spaces of probability measures.
\begin{definition}[Path Space Wasserstein Metric] \label{def:W2t}
For $\mu,\nu\in\calP_2(\mathcal X_T)$ and $t\in[0,T]$, define
\begin{equation*}
  W_{2,t}(\mu,\nu)
  \coloneqq
  \inf\Bigl\{
    \Bigl(\eval \norm{X-\widetilde X}_{*,t}^2\Bigr)^{1/2}
    :
    \calL(X)=\mu,\ \calL(\widetilde X)=\nu
  \Bigr\},
\end{equation*}
where $\calL(\cdot)$ is the law with respect to an underlying probability space. The full-time distance $W_{2,T}$ is a metric; for $t<T$, $W_{2,t}$ is a pseudometric, since it only compares paths up to time $t$. On $\calP_2(H)$, we write $W_p$, $p\in\{1,2\}$, for the usual Wasserstein distance of order $p$, and we equip $\calP_2(H)$ with the Borel $\sigma$-field induced by $W_2$.
\end{definition}

Next, we want to define objects to track the heterogeneity of the underlying graph. Similar to the case of graphons, we use the unit interval $I=[0,1]$ as the continuum limit of node/vertex labels. Measures indexed by labels from $I$ are then interpreted as connectivity ('edge densities') between the labeled node and its neighbourhood. More precisely, we need the following preliminary concept:

\begin{definition}[Space of Label-Indexed Law Families] \label{def:Ninfty}
Let $I=[0,1]$, endowed with its Borel $\sigma$-field $\calI$ and Lebesgue measure $\lambda$. We define
\begin{equation*}
  \widetilde{\calN}_\infty
  \coloneqq
  \left\{
    \mu=(\mu_\alpha)_{\alpha\in I}
    :\begin{aligned}
    &\alpha\mapsto \mu_\alpha\in\calP_2(\mathcal X_T)\text{ is Borel measurable},\\
    &\sup_{\alpha\in I}\int_{\mathcal X_T}\norm{x}_{*,T}^2\,\mu_\alpha(\d x)<\infty
    \end{aligned}
  \right\}.
\end{equation*}
For $\mu,\nu\in\widetilde{\calN}_\infty$ and $t\in[0,T]$, set
\begin{equation*}
  W_{2,t}^{\widetilde{\calN}_\infty,\infty}(\mu,\nu)
  \coloneqq
  \sup_{\alpha\in I} W_{2,t}(\mu_\alpha,\nu_\alpha).
\end{equation*}
For $\mu=(\mu_\alpha)_{\alpha\in I}\in\widetilde{\calN}_\infty$, its \textbf{averaged law} is the probability measure $\bar\mu\in\calP(\mathcal X_T)$ given by
\begin{equation*}
  \bar\mu(B)\coloneqq\int_I \mu_\alpha(B)\,\d\alpha,
  \qquad
  B\in\calB(\mathcal X_T).
\end{equation*}
\end{definition}
The following result will be used to obtain the well-posedness of the so-called independent process (see Def. \ref{def:indep-process}).
\begin{lemma}[Completeness of the Family-Law Space] \label{lem:Ninfty-complete}
The metric space $\bigl(\widetilde{\calN}_\infty,W_{2,T}^{\widetilde{\calN}_\infty,\infty}\bigr)$ is complete.
\end{lemma}
\begin{proof}[Proof]
Let $(\mu^{(n)})_{n\ge1}$ be a Cauchy sequence in
$\bigl(\widetilde{\calN}_\infty,W_{2,T}^{\widetilde{\calN}_\infty,\infty}\bigr)$.
For every fixed $\alpha\in I$, we have
\begin{equation*}
  W_{2,T}(\mu^{(n)}_\alpha,\mu^{(m)}_\alpha)
  \le
  W_{2,T}^{\widetilde{\calN}_\infty,\infty}(\mu^{(n)},\mu^{(m)}).
\end{equation*}
Hence, $(\mu^{(n)}_\alpha)_{n\ge1}$ is Cauchy in
$\bigl(\calP_2(\mathcal X_T),W_{2,T}\bigr)$. By completeness of this space,
there exists $\mu_\alpha\in\calP_2(\mathcal X_T)$ such that
\begin{equation*}
  W_{2,T}(\mu^{(n)}_\alpha,\mu_\alpha)\longrightarrow0
  \qquad\text{as }n\to\infty.
\end{equation*}
We set $\mu\coloneqq(\mu_\alpha)_{\alpha\in I}$ and check that
$\mu\in\widetilde{\calN}_\infty$. First, we verify that the map $\alpha\mapsto\mu_\alpha$ is Borel measurable
by showing that the inverse image of every closed set is Borel in $I$. For
every non-empty closed set $C\subseteq\calP_2(\mathcal X_T)$, the distance
function
\begin{equation*}
  d_C(\nu)\coloneqq\inf_{\rho\in C}W_{2,T}(\nu,\rho)
\end{equation*}
is $1$-Lipschitz, hence continuous. Since each map
$\alpha\mapsto\mu^{(n)}_\alpha$ is Borel measurable, so is the scalar map
$\alpha\mapsto d_C(\mu^{(n)}_\alpha)$. Moreover, the pointwise convergence above gives
\begin{equation*}
  \bigl|d_C(\mu^{(n)}_\alpha)-d_C(\mu_\alpha)\bigr|
  \le W_{2,T}(\mu^{(n)}_\alpha,\mu_\alpha)\longrightarrow0.
\end{equation*}
Thus, $\alpha\mapsto d_C(\mu_\alpha)$ is measurable as a pointwise limit of
real-valued measurable functions. The equality $d_C(\nu)=0$ means that
$\nu$ belongs to the closure of $C$, which is $C$ itself because $C$ is closed. Hence,
\begin{equation*}
  \{\alpha\in I:\mu_\alpha\in C\}
  =\{\alpha\in I:d_C(\mu_\alpha)=0\}
\end{equation*}
is Borel in $I$, being the inverse image of the Borel set $\{0\}\subset\R$
under this measurable scalar map. The inverse image of the empty set is
also Borel. Finally, the subsets of $\calP_2(\mathcal X_T)$ whose inverse
images under $\alpha\mapsto\mu_\alpha$ are Borel in $I$ form a
$\sigma$-field, since inverse images commute with complements and
countable unions. This $\sigma$-field contains every closed set and
therefore the Borel $\sigma$-field generated by them. This proves the
required Borel measurability. Next, we show the uniform second-moment bound. Since the sequence is Cauchy,
there exists $n_0\ge1$ such that
\begin{equation*}
  \sup_{\alpha\in I}
  W_{2,T}(\mu^{(n_0)}_\alpha,\mu^{(n)}_\alpha)\le1,
  \qquad n\ge n_0.
\end{equation*}
Letting $n\to\infty$ for each fixed $\alpha$ gives
$W_{2,T}(\mu^{(n_0)}_\alpha,\mu_\alpha)\le1$ for every $\alpha\in I$.
Let $\mathbf 0\in\mathcal X_T$ denote the path which is identically zero.
The only coupling with the Dirac measure $\delta_{\mathbf 0}$ pairs every
path with $\mathbf 0$, so that
\begin{align*}
  \left(\int_{\mathcal X_T}\norm{x}_{*,T}^2\,\mu_\alpha(\d x)\right)^{1/2}
  &=W_{2,T}(\mu_\alpha,\delta_{\mathbf 0})\\
  &\le W_{2,T}(\mu_\alpha,\mu^{(n_0)}_\alpha)
       +W_{2,T}(\mu^{(n_0)}_\alpha,\delta_{\mathbf 0})\\
  &\le 1+
  \left(\sup_{\beta\in I}
  \int_{\mathcal X_T}\norm{x}_{*,T}^2\,\mu^{(n_0)}_\beta(\d x)\right)^{1/2}.
\end{align*}
The right-hand side is finite because
$\mu^{(n_0)}\in\widetilde{\calN}_\infty$, and does not depend on $\alpha$.
Squaring and taking the supremum over $\alpha\in I$ proves the uniform
second-moment bound. Thus, $\mu\in\widetilde{\calN}_\infty$. Finally, let $\varepsilon>0$. By the Cauchy property, there exists
$n_\varepsilon\ge1$ such that
\begin{equation*}
  \sup_{\alpha\in I}
  W_{2,T}(\mu^{(n)}_\alpha,\mu^{(m)}_\alpha)\le\varepsilon,
  \qquad n,m\ge n_\varepsilon.
\end{equation*}
Fixing $n\ge n_\varepsilon$ and $\alpha\in I$, and letting $m\to\infty$,
we obtain $W_{2,T}(\mu^{(n)}_\alpha,\mu_\alpha)\le\varepsilon$.
Taking the supremum over $\alpha\in I$ yields
\begin{equation*}
  W_{2,T}^{\widetilde{\calN}_\infty,\infty}(\mu^{(n)},\mu)
  \le\varepsilon,
  \qquad n\ge n_\varepsilon.
\end{equation*}
Hence, the Cauchy sequence converges in the stated metric, proving
completeness.
\end{proof}
\begin{definition}[Bounded-Lipschitz Metric on $H$] \label{def:dBL-H}
Let $\rho,\nu\in\calP(H)$. We define
\begin{equation*}
  d_{\text{BL}}(\rho,\nu)
  \coloneqq
  \sup_{\varphi\in\text{BL}_1(H)}
  \left|
    \int_H \varphi(x)\,\rho(\d x)-\int_H \varphi(x)\,\nu(\d x)
  \right|,
\end{equation*}
where
\begin{equation*}
  \text{BL}_1(H)
  \coloneqq
  \Bigl\{
    \varphi\colon H\to\R
    :
    \norm{\varphi}_{\infty}+\text{Lip}(\varphi)\le1
  \Bigr\}.
\end{equation*}
\end{definition}
We write $\text{BL}(H)$ for the bounded Lipschitz functions on $H$, with norm $\norm{\varphi}_{\text{BL}(H)}\coloneqq\norm{\varphi}_{\infty}+\text{Lip}(\varphi)$, and define $\text{BL}_1(I)$ and $\text{BL}(I)$ analogously on $I$.
\begin{rk}\label{rmk:dBL-W2}
For $\rho,\nu\in\calP_2(H)$ one has, by an extension of the Kantorovich duality (cf. \cite{figalli2021invitation}, Section 2.6) and the classical $L^p$-hierarchy,
\begin{equation*}
  d_{\text{BL}}(\rho,\nu)\le W_1(\rho,\nu)\le W_2(\rho,\nu).
\end{equation*}
Hence, if $\mu_\alpha,\nu_\alpha\in\calP_2(\mathcal X_T)$ and $\mu_{\alpha,t}\coloneqq(\mathrm{ev}_t)_\#\mu_\alpha$, $\nu_{\alpha,t}\coloneqq(\mathrm{ev}_t)_\#\nu_\alpha$, then,
\begin{equation*}
  d_{\text{BL}}(\mu_{\alpha,t},\nu_{\alpha,t})
  \le W_2(\mu_{\alpha,t},\nu_{\alpha,t})
  \le W_{2,t}(\mu_\alpha,\nu_\alpha).
\end{equation*}
\end{rk}

We recall some more notions from \cite{kuehn2026mean} and \cite{kuehn2022vlasov}. Let $\calM_+(I)$ be the set of finite non-negative Borel measures on $I$ and endow it with the topology induced by the metric $d_{\text{BL}, I}$ over $I$, that is, we test over bounded Lipschitz functions on $I$ (cf. Def. \ref{def:DGMmetric}). The next definition formalizes what it means to have a limit at the level of the particle interaction and how to interpret local connectivity of a node via fiber measures.

\begin{definition}[Digraph Measure] \label{def:DGM}
A \textbf{digraph measure} (DGM) on $I$ is an element $\eta\in\calB(I,\calM_+(I))$, i.e.\ a bounded measurable map from $I$ to the set of finite non-negative Borel measures on $I$. For each $\alpha\in I$, the measure $\eta^\alpha\in\calM_+(I)$ is called the \textbf{fiber measure at} $\alpha$. For an adjacency matrix $A^N=(A_{ij}^N)_{1\le i,j\le N}$ with $A_{ij}^N\ge0$, we define the \textbf{associated DGM} $\eta_{A^N}\in\calB(I,\calM_+(I))$ by
\begin{equation*}
  \eta_{A^N}^\alpha
  \coloneqq
  \sum_{i=1}^N \mathbf 1_{I_i^N}(\alpha)\,
  \frac1N\sum_{j=1}^N A_{ij}^N\,\delta_{j/N},
\end{equation*}
where
\begin{equation*}
  I_1^N=[0,1/N],
  \qquad
  I_i^N=((i-1)/N,i/N]
  \quad\text{for }2\le i\le N,
\end{equation*}
and $\delta_{j/N}$ denotes the Dirac measure at the point $j/N\in I_j^N$, with $j \in \set{1,\dots,N}$. The DGM $\eta_{\hat A^N}$ is defined analogously for $\hat A^N$.
\end{definition}

Figure~\ref{fig:newimage} illustrates how the discrete interaction weights of each particle are encoded as a fiber measure on the label space $I$.
\begin{figure}[H]
    \centering
    \includegraphics[width=0.4\textwidth]{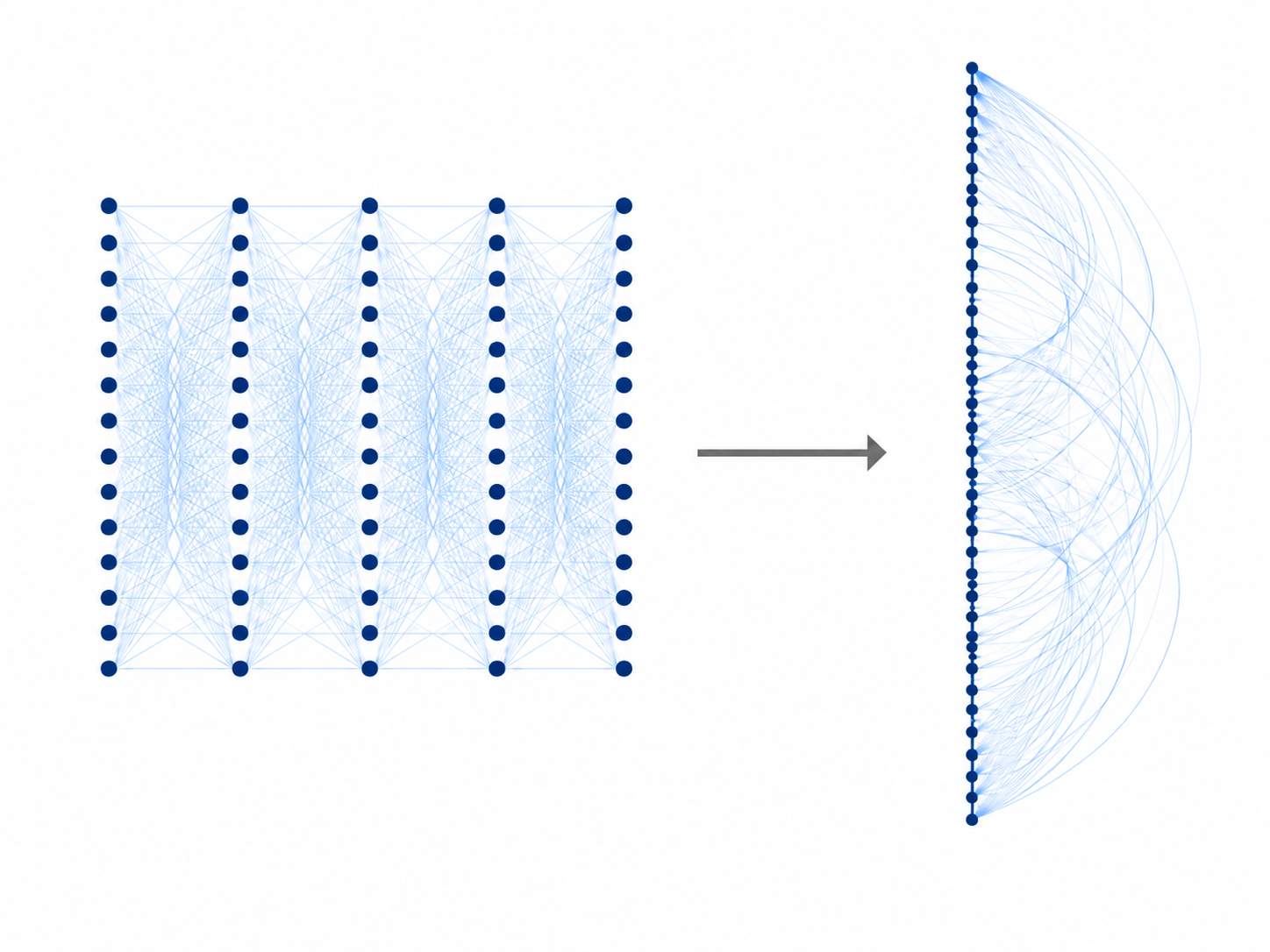}
    \caption{The associated DGM assigns to each particle $i \in \set{1,\dots,N}$ a label in the unit interval $I$ with the weights it originally had.}
    \label{fig:newimage}
\end{figure}
Now that the interactions in the finite particle system and in its corresponding limiting process can be described with a common notion, we require a definition of closeness between them.

\begin{definition}[DGM Metric, cf.\ \cite{kuehn2022vlasov,kuehn2026mean}] \label{def:DGMmetric}
For $\eta,\nu\in\calB(I,\calM_+(I))$, define the \textbf{uniform bounded Lipschitz metric}
\begin{equation*}
  d_\infty(\eta,\nu)
  \coloneqq
  \sup_{\alpha\in I}
  \underbrace{
    \sup_{\phi\in\mathrm{BL}_1(I)}
    \left|
      \int_I \phi(\beta)\,\eta^\alpha(\d\beta)
      -
      \int_I \phi(\beta)\,\nu^\alpha(\d\beta)
    \right|
  }_{=: \, d_{\mathrm{BL},I}\!\left(\eta^\alpha,\nu^\alpha\right)}.
\end{equation*}
\end{definition}
Figure~\ref{fig:graphonconvergence} illustrates DGM convergence in $d_\infty$, with the red line indicating the fiber at a fixed label.
\begin{figure}[H]
    \centering
    \includegraphics[width=0.4\textwidth]{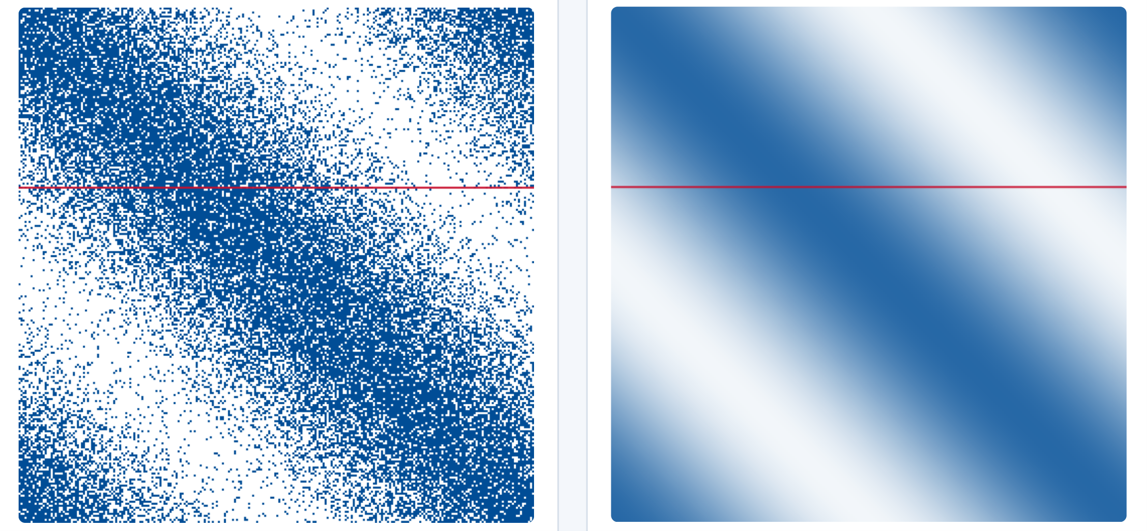}
    \caption{DGM convergence of some $\eta_{A^N}$ (left) to $\eta$ (right) in $d_{\infty}$. The red line slices at one particular fiber.}
    \label{fig:graphonconvergence}
\end{figure}
The following notion is required for one of the measure-theoretic assumptions of our main result (cf. \nameref{H7}). It is an extension of the product $\sigma$-field and the product measure with just enough additional information to make the required properties of the noise family possible (cf. Remark \ref{rmk:whyextfub}). For this realization, the label probability space is also enlarged (cf.\ \cite{sun2009individual}): we write $(I,\mathcal I^e,\lambda^e)$ for an extension of the Lebesgue unit interval whose restriction to $\mathcal I=\calB(I)$ is $\lambda$. The DGMs, the law families in Def. \ref{def:Ninfty}, and their averaged laws keep their Borel meaning. In particular, integrals of Borel functions with respect to $\lambda^e$ agree with those with respect to $\lambda$.

\begin{definition}[Fubini Extension and Essential Pairwise Independence, \cite{sun2006exact}, Def. 2.2 and \cite{bayraktar2025graphon}, Section 2.3]\label{def:fubiniextension}
Let $(I,\mathcal I^e,\lambda^e)$ and $(\Omega,\mathcal F,\mathbb P)$ be probability spaces. A probability space
\begin{equation*}
  (I\times \Omega,\mathcal W,\mathbb Q)
\end{equation*}
is called a \textbf{Fubini extension} of the product space $ (I\times\Omega,\mathcal I^e\otimes\mathcal F,\lambda^e\otimes\mathbb P)$, if the following hold:
\begin{itemize}
\item [(i)] \textbf{(Extension)} $\mathcal I^e\otimes\mathcal F\subseteq \mathcal W$ and $\mathbb Q\vert_{\mathcal I^e\otimes\mathcal F} =\lambda^e\otimes\mathbb P;$

\item[(ii)] \textbf{(Fubini)} for every $g\in L^1(I\times\Omega,\mathcal W,\mathbb Q)$, there exists a $\mathbb Q$-version of $g$,\footnote{A $\mathbb Q$-version of a function $g$ is a function $\tilde g$ such that $\tilde g = g$ $\mathbb Q\text{-a.e. on } I\times\Omega$.} still denoted by $g$, such that
      \begin{equation*}
        g_\omega\coloneqq g(\cdot,\omega)
        \quad\text{is $\mathcal I^e$-measurable for $\mathbb P$-a.e. }\omega \in \Omega,
      \end{equation*}
      \begin{equation*}
        g_\alpha\coloneqq g(\alpha,\cdot)
        \quad\text{is $\mathcal F$-measurable for $\lambda^e$-a.e. }\alpha \in I,
      \end{equation*}
both of these sections are integrable, and the Fubini identities hold:
      \begin{equation*}
        \int_{I\times\Omega} g(\alpha,\omega)\,\mathbb Q(\d\alpha,\d\omega)
        =
        \int_I\Bigl(\int_\Omega g_\alpha(\omega)\,\mathbb P(\d\omega)\Bigr)\lambda^e(\d\alpha)  =
        \int_\Omega\Bigl(\int_I g_\omega(\alpha)\,\lambda^e(\d\alpha)\Bigr)\mathbb P(\d\omega).
      \end{equation*}
\end{itemize}
Furthermore, a family of random variables $(W_\alpha)_{\alpha\in I}$ with values in a Polish space is called \textbf{essentially pairwise independent}, if for $\lambda^e$-a.e. $\alpha\in I$, the random variable $W_\alpha$ is independent of $W_\beta$ for $\lambda^e$-a.e. $\beta\in I$. In other words, there exists a measurable set \(I_{0}\subseteq I\) with \(\lambda^e(I_{0})=1\) such that, for every \(\alpha\in I_{0}\), there exists a measurable set \(I_{\alpha}\subseteq I\) with \(\lambda^e(I_{\alpha})=1\) for which \(W_{\alpha}\) is independent of \(W_{\beta}\) for every \(\beta\in I_{\alpha}\). A Fubini extension is called \textbf{rich}, if it is large enough to allow for jointly measurable, essentially pairwise independent families with prescribed measurable marginals on Polish spaces.
\end{definition}
\end{subsection}
\end{section}

%% file: Main_Results.tex
\begin{section}{Main Results}\label{sec:main-results}

\begin{subsection}{Well-Posedness of the Particle System}
Throughout this section, $(S(t))_{t\ge0}$ denotes the quasi-contractive $C_0$-semigroup on $H$ generated by the operator $L$ of the particle system \eqref{eq:particle-system} (cf. \cite[Sections 1.1 and 1.2]{pazy2012semigroups}), and $\omega\ge0$ is the constant in the quasi-contractive bound \eqref{eq:semigroup-bound} assumed in \nameref{H3}. All semigroup estimates below use this bound with prefactor one in the given Hilbert space norm. We are now ready to define what it means to be a solution to the particle system (\ref{eq:particle-system}):

\begin{definition}[Mild Representation of the Particle System]
We say that $\{u_i^N(t)\}_{i=1}^N$ is a \textbf{mild solution} of the particle system \eqref{eq:particle-system} if, for every $i=1,\dots,N$ and $t\in[0,T]$,
\begin{equation}\label{eq:mild-particle}
  \begin{aligned}
    u_i^N(t) &= S(t)\,u_{i,0}^N
      + \int_0^t S(t-s)\left[
          \frac{1}{N}\sum_{j=1}^N A_{ij}^N\,g(u_i^N(s),u_j^N(s))
        \right]\d s \\
      &\quad + \int_0^t S(t-s)\left[
          \frac{1}{N}\sum_{j=1}^N \hat A_{ij}^N\,h(u_i^N(s),u_j^N(s))
        \right]\d W^Q_i(s)
  \end{aligned}
  \end{equation}
holds almost surely.
\end{definition}

All particle processes are defined on a filtered probability space satisfying the usual conditions. The noises are independent generalized $Q$-Wiener processes with respect to this filtration. In order to make sense of the above equation, we need to make some assumptions on the interactions, the semigroup, the graph conditions, and the initial conditions:

\begin{description}
\item[(\textbf{H1})\label{H1}] \textbf{Initial Data.} The initial conditions $\{u_{i,0}^N\}_{i=1}^N$ are $\mathcal F_0$-measurable and i.i.d.\ with law $\bar\mu_0\in\mathcal{P}( H)$ and have finite second moments, i.e.
  \begin{equation*}
    \E\norm{u_{i,0}^N}_ H^2 = \int_{ H} \|x\|_{ H}^2\, \bar\mu_0(\d x) < \infty.
  \end{equation*}
\item[(\textbf{H2})\label{H2}] \textbf{Graph Condition.} The adjacency matrices satisfy
      \begin{equation*}
      \alpha_A
        \coloneqq
        \sup_{N\ge1}\sup_{1\le i\le N}
        \frac1N\sum_{j=1}^N (A_{ij}^N)^2
        <\infty \qquad \text{ and } \qquad \hat\alpha_A
        \coloneqq
        \sup_{N\ge1}\sup_{1\le i\le N}
        \frac1N\sum_{j=1}^N (\hat A_{ij}^N)^2
        <\infty.
  \end{equation*}
  \item[(\textbf{H3})\label{H3}] \textbf{Semigroup.} $L\colon D(L)\subseteq H\to H$ generates a \textbf{quasi-contractive} $C_0$-semigroup $S(t)$ on $H$: there exists $\omega\ge0$ such that
  \begin{equation}\label{eq:semigroup-bound}
    \norm{S(t)}_{\calS_\infty(H)}\le e^{\omega t},\qquad t\ge0,
  \end{equation}
  in the given Hilbert space norm.

  \item[(\textbf{H4})\label{H4}] \textbf{Drift Interaction.} $g\colon H\times H\to H$ is bounded and Lipschitz:
$$B_g \coloneqq \sup_{x,y\in H}\norm{g(x,y)}_ H < \infty,$$
$$\norm{g(x_1,y_1)-g(x_2,y_2)}_ H
      \le L_g\bigl(\norm{x_1-x_2}_ H+\norm{y_1-y_2}_ H\bigr).$$
\item[(\textbf{H5})\label{H5}] \textbf{Noise Interaction.} $h\colon H\times H\to L^{0,Q}_2$ is bounded and Lipschitz:
$$B_h \coloneqq \sup_{x,y\in H}\norm{h(x,y)}_{L^{0,Q}_2} < \infty,$$
$$\norm{h(x_1,y_1)-h(x_2,y_2)}_{L^{0,Q}_2}\le L_h\bigl(\norm{x_1-x_2}_ H+\norm{y_1-y_2}_ H\bigr).$$
\end{description}
\begin{rk}
The boundedness and Lipschitz assumptions ensure well-posedness and provide the estimates needed to compare solutions, as in the coupling argument of Proposition~\ref{prop:coupling}; see also the classical propagation-of-chaos approach in \cite{golse2016dynamics,sznitman2006topics}. These assumptions are not expected to be optimal: singular, one-sided Lipschitz, or locally monotone terms could potentially be treated using quantitative entropy methods \cite{jabin2018quantitative}, modulated-energy estimates \cite{serfaty2020mean}, or compactness arguments \cite{chaintron2022propagation}; for McKean--Vlasov SPDEs with locally monotone coefficients see \cite{hong2024mckean}. Yet, the assumptions we make aim to provide a balance between accessibility of the proofs, applicability/generality of the results, and suitable streamlining of the methods used.

\end{rk}
\begin{example}[Unweighted Graph]
If the graphs are unweighted, in the sense that \(A_{ij}^N,\hat A_{ij}^N\in\{0,1\}\), then, we automatically get \nameref{H2}. Indeed, for every \(N\) and every \(i\),
\begin{equation*}
\frac1N\sum_{j=1}^N (A_{ij}^N)^2
=
\frac1N\sum_{j=1}^N A_{ij}^N
=
\frac{\deg_A(i)}{N}
\le 1,
\end{equation*}
and similarly for \(\hat A^N\).
\end{example}

\begin{example}[Strong Close-Range Interaction Graph]\label{exa:graph2}
Let \(\alpha>\frac12\), and for each \(N\ge1\) define a weighted adjacency matrix by
\begin{equation*}
A_{ij}^N \coloneqq \frac{N^\alpha}{(1+|i-j|)^\alpha},
\qquad 1\le i,j\le N.
\end{equation*}
Then, for every \(i\),
\begin{equation*}
\frac1N\sum_{j=1}^N (A_{ij}^N)^2
=
N^{2\alpha-1}\sum_{j=1}^N \frac{1}{(1+|i-j|)^{2\alpha}} \geq N^{2\alpha-1}.
\end{equation*}
Since \(2\alpha-1>0\), we get that $A^N$ does not satisfy \nameref{H2}. Figure~\ref{fig:graph2} illustrates the strong close-range interactions in Exa.~\ref{exa:graph2}.
\end{example}
\begin{figure}[htbp]
    \centering
    \includegraphics[width=0.25\textwidth]{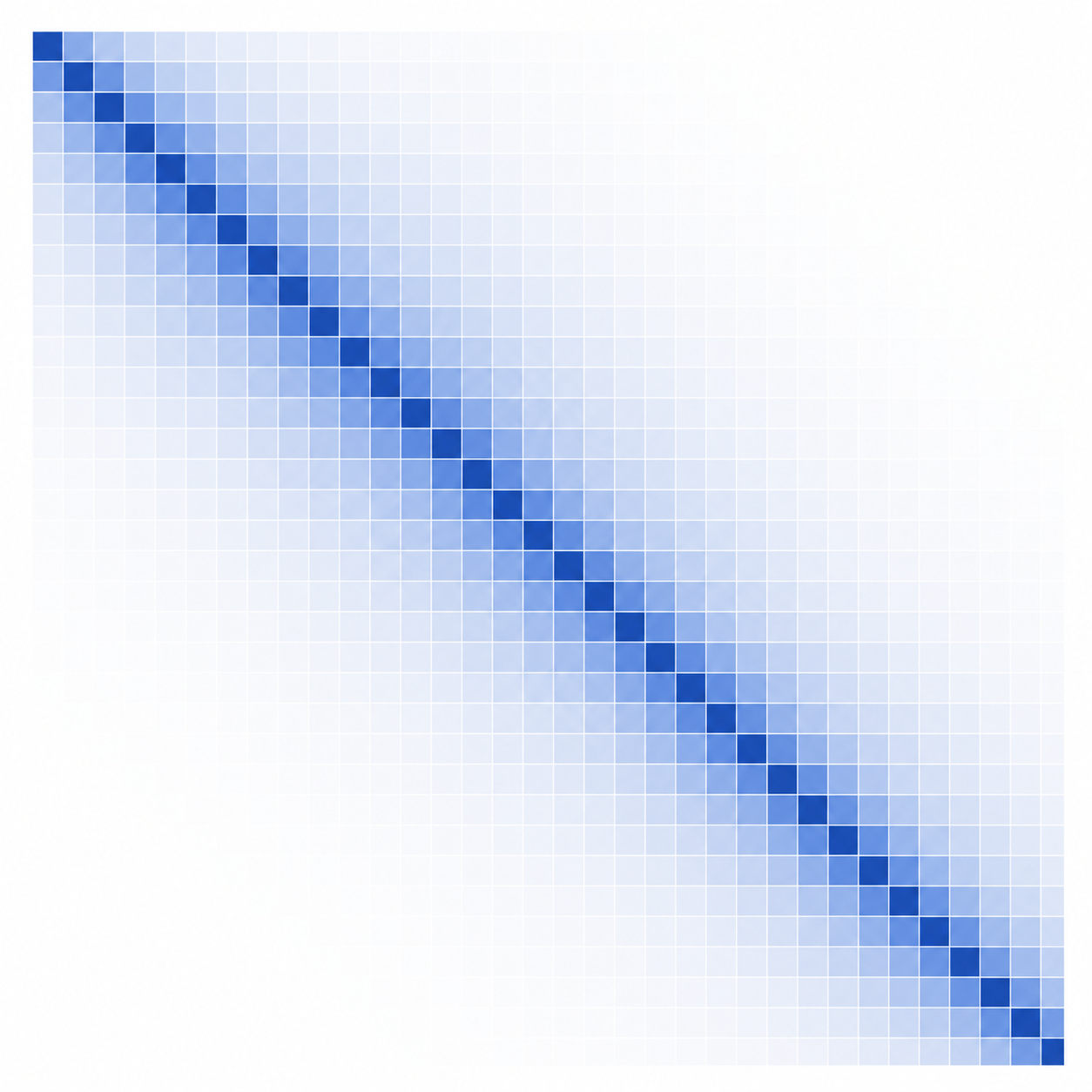}
    \caption{The adjacency matrix from Exa. \ref{exa:graph2} does not satisfy \nameref{H2} since the close-range interactions are too strong, particularly the one at $i = j$.}
    \label{fig:graph2}
\end{figure}

The proof of the well-posedness of (\ref{eq:mild-particle}) follows a standard Banach fixed-point argument. For readability, we have included it in the appendix (cf. Appendix~\ref{App_A}).

\begin{theorem}[Well-Posedness of the Particle System]\label{thm:wp-particle}
Assume \nameref{H1}--\nameref{H5}. Let $H$ and $U$ be separable Hilbert spaces and let $Q$ be a bounded, non-negative, self-adjoint operator on $U$. Then, for every $N\ge 1$ and $T>0$, the particle system
\begin{equation*}
  u_i^N(t) = S(t)\,u_{i,0}^N
  + \int_0^t S(t-s)\,F_i(\mathbf{u}^N(s))\,\d s
  + \int_0^t S(t-s)\,\Sigma_i(\mathbf{u}^N(s))\,\d W^Q_i(s),
  \qquad i=1,\dots,N,
\end{equation*}
where, for $\mathbf{u}=(u_1,\dots,u_N)\in H^N$,
\begin{equation*}
  F_i(\mathbf{u})
  \coloneqq \frac{1}{N}\sum_{j=1}^{N} A_{ij}^N\, g(u_i, u_j),
  \qquad
  \Sigma_i(\mathbf{u})
  \coloneqq \frac{1}{N}\sum_{j=1}^{N} \hat A_{ij}^N\, h(u_i, u_j),
\end{equation*}
admits a unique mild solution, up to modifications, in the space of $H^N$-valued predictable processes $\mathbf{u}^N=(u_1^N,\dots,u_N^N)$ satisfying
\begin{equation*}
  \sup_{t\in[0,T]}\;\frac{1}{N}\sum_{i=1}^{N}\eval\bigl[\|u_i^N(t)\|_H^2\bigr]
  < \infty.
\end{equation*}
Moreover, the solution admits a continuous $H^N$-valued modification, which is unique up to indistinguishability, and one has the a priori bound
\begin{equation}\label{eq:apriori}
  \sup_{t\in[0,T]}\;\frac{1}{N}\sum_{i=1}^{N}\eval\bigl[\|u_i^N(t)\|_H^2\bigr]
  \;\le\;
  3\, e^{2\omega T}\Bigl(
    \int_H\|x\|_H^2\,\bar\mu_0(\d x)
    + B_g^2\,\alpha_A\,T^2
    + B_h^2\,\hat\alpha_A\,T
  \Bigr),
\end{equation}
where $\alpha_A\coloneqq\sup_{N\ge1}\sup_{1\le i\le N}\frac{1}{N}\sum_{j=1}^N(A_{ij}^N)^2$ and $\hat\alpha_A\coloneqq\sup_{N\ge1}\sup_{1\le i\le N}\frac{1}{N}\sum_{j=1}^N(\hat A_{ij}^N)^2$.
\end{theorem}
The same argument applies to $\mathcal F_0$-measurable initial data with finite averaged second moment, without the i.i.d.\ restriction in \nameref{H1}. In \eqref{eq:apriori}, the integral becomes $N^{-1}\sum_{i=1}^N\eval\norm{u_{i,0}^N}_H^2$. This is the form used under \nameref{H8} below. In the next subsection, we introduce the object towards which the particle system \eqref{eq:mild-particle} converges as $N \to \infty$ in a mean-field sense. For large $N$, keeping track of the full state $(u_1^N(t), \dots, u_N^N(t))$ becomes difficult, so that one passes to a limit description which represents, on average, how the particle system behaves. We make this limit precise, show its well-posedness, and prove a mean-field convergence theorem similar to the one in \cite{kuehn2026mean}, adapted to the mild formulation in separable Hilbert spaces.
\end{subsection}

\begin{subsection}{Mean Field Theorem}
    In addition to the assumptions required for well-posedness of the mild solution of the particle system (\ref{eq:mild-particle}), we now need further hypotheses in order for the independent process (cf. Def. \ref{def:indep-process}) to be well-posed and so that (\ref{eq:mild-particle}) does in fact approach this limit in the mean-field sense.

\begin{description}

\item[(\textbf{H6})\phantomsection\label{H6}] \textbf{Bounded DGMs.} $\eta,\hat\eta\in\calB(I,\calM_+(I))$ are DGMs with $m_\eta\coloneqq\sup_{\alpha\in I}\eta^\alpha(I)<\infty$ and $m_{\hat\eta}\coloneqq\sup_{\alpha\in I}\hat\eta^\alpha(I)<\infty$.

\item[(\textbf{H7})\phantomsection\label{H7}] \textbf{Independent Initial Family and Noises on a Rich Fubini Extension.} Let $(I,\mathcal I^e,\lambda^e)$ be an extension of the Borel label probability space $(I,\mathcal I,\lambda)$, as in Def.\ \ref{def:fubiniextension}. There exist a filtered probability space $(\Omega,\mathcal F,\mathbb P,(\mathcal F_t)_{t\ge0})$ satisfying the usual conditions and a rich Fubini extension $(I\times\Omega,\mathcal W,\mathbb Q)$ of
\begin{equation*}
  (I\times\Omega,\mathcal I^e\otimes\mathcal F,\lambda^e\otimes\mathbb P)
\end{equation*}
such that the following properties hold for a fixed choice of the inputs:
\begin{itemize}
\item[(a)] there exist a $\mathcal W$-$\mathcal B(H)$-measurable map $(\alpha,\omega)\mapsto\bar u_{\alpha,0}(\omega)$ whose section is $\mathcal F_0$-measurable for every $\alpha\in I$, and a Borel measurable family $\alpha\mapsto\bar\mu_{\alpha,0}\in\mathcal P_2(H)$ satisfying
\begin{equation*}
  \mathcal L_{\mathbb P}(\bar u_{\alpha,0})=\bar\mu_{\alpha,0}
  \quad\text{for every }\alpha\in I,
  \qquad
  \sup_{\alpha\in I}\int_H\|x\|_H^2\,\bar\mu_{\alpha,0}(\d x)<\infty;
\end{equation*}
\item[(b)] there exists a $\mathcal W$-$\mathcal B(C(\mathbb R_+;U_1))$-measurable map $(\alpha,\omega)\mapsto W_\alpha^Q(\cdot,\omega)$ such that, for every $\alpha\in I$, $W_\alpha^Q$ is a generalized $Q$-Wiener process with respect to the common filtration $(\mathcal F_t)_{t\ge0}$. Here, $U_1$ is the space in Proposition~\ref{prop:larger-space};
\item[(c)] the family $Z_\alpha\coloneqq(\bar u_{\alpha,0},W_\alpha^Q)$ is essentially pairwise independent with respect to $\lambda^e$, and
\begin{equation*}
  \mathcal L_{\mathbb P}(Z_\alpha)
  =\bar\mu_{\alpha,0}\otimes\mathbb W^Q,
  \qquad \alpha\in I,
\end{equation*}
where $\mathbb W^Q$ is the law of the generalized $Q$-Wiener process;
\item[(d)] the chosen countable subfamily $(Z_q)_{q\in D}$ is jointly independent, where
\begin{equation*}
  D\coloneqq\bigcup_{N\ge1}\{i/N:1\le i\le N\}.
\end{equation*}
\end{itemize}

\item[(\textbf{H8})\phantomsection\label{H8}] \textbf{Initial Data Coupling.} The particle initial conditions are $\mathcal F_0$-measurable and satisfy
$$\sup_{N\ge1}\frac1N\sum_{i=1}^N \eval\norm{u_{i,0}^N}_{H}^2<\infty$$
and are asymptotically coupled with the fixed family $(\bar u_{\alpha,0})_{\alpha\in I}$ chosen in \nameref{H7}, in the sense that
      \begin{equation*}
        \frac1N\sum_{i=1}^N
        \eval\norm{u_{i,0}^N-\bar u_{i/N,0}}_{H}^2
        \xrightarrow[N\to\infty]{}0.
      \end{equation*}
\item[(\textbf{H9})\phantomsection\label{H9}] \textbf{Initial and DGM Label-Regularity.} There exist constants $L_0,L_\eta,L_{\hat\eta}\ge 0$ such that for all $\alpha_1,\alpha_2\in I$,
    \begin{align}
      W_2(\bar\mu_{\alpha_1,0},\bar\mu_{\alpha_2,0})
      &\le L_0\,|\alpha_1-\alpha_2|,
      \label{eq:init-label-Lip-prime}
      \\
      d_{\mathrm{BL},I}(\eta^{\alpha_1},\eta^{\alpha_2})
      &\le L_\eta\,|\alpha_1-\alpha_2|,
      \label{eq:eta-label-BL}
      \\
      d_{\mathrm{BL},I}(\hat\eta^{\alpha_1},\hat\eta^{\alpha_2})
      &\le L_{\hat\eta}\,|\alpha_1-\alpha_2|.
      \label{eq:hateta-label-BL}
    \end{align}
\end{description}

\begin{rk}
    The above hypotheses are not optimal for obtaining a mean-field limit. Indeed, though the label regularity \nameref{H9} is stronger than what one needs to show a mean-field limit (cf. e.g. \cite{bayraktar2023graphon} under the continuity condition for graphons), it does provide us with a correspondingly stronger label regularity of the limit process itself (cf. Theorem \ref{prop:label-regularity}). A similar note can be seen in Remark \ref{rmk:analytic-outlook}. Further strengthening \nameref{H3} can give higher time- and space-regularity and suggests a mean-field limit in a stronger path topology.
\end{rk}

\begin{rk}[Independence and Joint Measurability of Continuum-Indexed Random Variables]\label{rmk:whyextfub}
For an uncountable label space $I$, one should not expect to be able to have a \textit{continuum} of \textit{non-trivial,} \textit{independent} random variables which are \textit{jointly measurable} on the product space $(I\times\Omega,\mathcal I\otimes\mathcal F)$. A rich Fubini extension enlarges the product $\sigma$-field to have
\begin{enumerate}
\item all \textit{Fubini-integration arguments} hold for integrable functions,
\item \textit{jointly measurable, continuum-indexed} families with given \textit{non-trivial} marginals, and
\item \textit{essential pairwise independence} of these families,
\end{enumerate}
which is not a trivial matter. We will not delve into the details, but refer the reader to \cite{sun2006exact} for the construction of rich Fubini extensions and to \cite{hammond2006joint} to see why this is not achievable in the product $\sigma$-field.
\end{rk}

\begin{rk}[Discrete vs. Continuous Compatibility]\label{rmk:standing-version}
Essential pairwise independence in \nameref{H7}(c) does not imply joint independence on the countable, null set $D$. We therefore include the grid independence explicitly in \nameref{H7}(d), together with the prescribed laws and Wiener properties at every label. Independent grid inputs can be supplied on a probability-space extension with a compatible filtration, without changing the continuum family almost everywhere. However, this choice must be made before imposing \nameref{H8}: replacing grid initial variables after fixing the particle coupling need not preserve that assumption. All coupling arguments below refer to the same chosen version. Since the Picard iteration in the proof of Lemma \ref{lem:admiss} shows that each solution $\bar u_q$ of \eqref{eq:indep-star}, $q\in D$, is measurable with respect to the completion of $\sigma(Z_q)$, the solutions $(\bar u_q)_{q\in D}$ are jointly independent by \nameref{H7}(d). The enlargement of the label probability space is used for the continuum realization; the DGM kernels and law families remain Borel measurable on $I$.
\end{rk}
Many graph limits are described by so-called graphons \cite{lovasz2006limits,lovasz2012large}. Like DGMs, they model the interaction strength from a particle with label \(\alpha\in I\) to particles with labels \(\beta\in I\), but they do so in the form of a density.
\begin{definition}[Graphon, cf.\ \cite{bayraktar2023graphon}, Section 2]
A \textbf{graphon} is a bounded, symmetric Borel measurable function $W:I\times I\to [0,\infty)$. We allow bounded non-negative weights; the usual $[0,1]$-valued graphons are a special case. Note that every graphon defines a DGM by $\eta^\alpha(\d\beta)\coloneqq W(\alpha,\beta)\,\d\beta$ for $\alpha\in I$, but the converse is not true in general.
\end{definition}

\begin{example}[Label-Regularity Assumption and Graphons]\label{exa:countersandnon}
If \(\eta^\alpha(\d\beta)=W(\alpha,\beta)\,\d\beta\) with \(W\ge0\) bounded and \(\int_0^1 |W(\alpha_1,\beta)-W(\alpha_2,\beta)|\,\d\beta \le C\,|\alpha_1-\alpha_2|\), then,
\begin{equation*}
d_{\mathrm{BL},I}(\eta^{\alpha_1},\eta^{\alpha_2})
\le
\int_0^1 \bigl|W(\alpha_1,\beta)-W(\alpha_2,\beta)\bigr|\,\d\beta
\le C\,|\alpha_1-\alpha_2|,
\end{equation*}
so, the DGM regularity condition in \nameref{H9} holds. Some examples of such graphons can be found in the literature:

\begin{itemize}
    \item[(i)] \textbf{Latent-space network models (cf. \cite{hoff2002latent} and \cite{rastelli2016properties}, Eq. 2.4).} Take
\begin{equation*}
W(\alpha,\beta)=c\,\exp\!\Bigl(-\frac{\norm{z(\alpha)-z(\beta)}^2}{\ell^2}\Bigr),
\end{equation*}
for some Lipschitz \(z:[0,1] \to \R^m\), $c\ge0$, and $\ell>0$.

\item[(ii)] \textbf{Community-structured networks (cf. \cite{airoldi2008mixed}, Section 2).} Let \(p_1,\dots,p_K\) be Lipschitz on $[0,1]$ and satisfy \(p_k\ge0\) and \(\sum_{k=1}^K p_k(\alpha)=1\), and let \(B=(B_{k\ell})_{k,\ell=1}^K\) be symmetric with non-negative entries. Then,
\begin{equation*}
W(\alpha,\beta)=\sum_{k,\ell=1}^K p_k(\alpha)\,B_{k\ell}\,p_\ell(\beta)
\end{equation*}
defines a graphon with Lipschitz fibers, hence, \eqref{eq:eta-label-BL} holds.
\end{itemize}
A counterexample is the \textbf{hard two-block stochastic block model} (cf. \cite{bayraktar2023graphon}, Exa. 2.1, or \cite{holland1983stochastic}, Def. 3) in which the graphon has a jump. Take
\begin{equation*}
W(\alpha,\beta)
=
p_{\mathrm{in}}\,
\mathbf 1_{\{\alpha,\beta\in[0,1/2]\ \text{or}\ \alpha,\beta\in(1/2,1]\}}
+
p_{\mathrm{out}}\,
\mathbf 1_{\{\alpha\in[0,1/2],\,\beta\in(1/2,1]\ \text{or vice versa}\}},
\end{equation*}
with \(p_{\mathrm{in}},p_{\mathrm{out}}\ge 0\) and \(p_{\mathrm{in}}\neq p_{\mathrm{out}}\). Then, note that the fiber \(\eta^\alpha(\d\beta)=W(\alpha,\beta)\,\d\beta\) has a jump discontinuity at \(\alpha=\tfrac12\). Indeed, if \(\alpha_1<\tfrac12<\alpha_2\) both go to \(\tfrac12\), then, \(d_{\mathrm{BL},I}(\eta^{\alpha_1},\eta^{\alpha_2})\) stays bounded away from \(0\), while \(|\alpha_1-\alpha_2|\to0\). Hence, no Lipschitz constant \(L_\eta\) can satisfy \eqref{eq:eta-label-BL}. We will revisit a similar version of this graphon in Exa. \ref{ex:failure-Hstar8-drift} and Exa. \ref{ex:failure-Hstar8-diffusion}. So, although \nameref{H9} allows for a large class of DGMs, it also excludes some which are relevant for applications.
\end{example}

The following is the object towards which we wish to show that the particle system \eqref{eq:mild-particle} converges in a mean-field sense. Its well-posedness will be shown later in Proposition \ref{prop:exist-uniq}. For its finite-dimensional analogue with a bounded Lipschitz drift instead of $L$, see \cite{kuehn2026mean}, Eq. 6.

\begin{definition}
    [Independent Process] \label{def:indep-process}
Let $\mu=(\mu_\alpha)_{\alpha\in I}\in\widetilde{\calN}_\infty$. For each $\alpha\in I$, define
\begin{align}
  b_\mu^\alpha(t,x)
  &\coloneqq
  \int_I\!\int_H g(x,y)\,\mu_{\beta,t}(\d y)\,\eta^\alpha(\d\beta),
  \label{eq:eff-drift-star}\\[1mm]
  \Sigma_\mu^\alpha(t,x)
  &\coloneqq
  \int_I\!\int_H h(x,y)\,\mu_{\beta,t}(\d y)\,\hat\eta^\alpha(\d\beta),
  \label{eq:eff-diff-star}
\end{align}
where $\mu_{\beta,t}\coloneqq(\mathrm{ev}_t)_\#\mu_\beta$. A family of laws $\mu=(\mu_\alpha)_{\alpha\in I}$ is called a \textbf{law-valued solution of the independent process} if, for every $\alpha\in I$, there exists an adapted mild solution $\bar u_\alpha$ of
\begin{align}
  \bar u_\alpha(t)
  &= S(t)\bar u_{\alpha,0}
     + \int_0^t S(t-s)\,b_\mu^\alpha\bigl(s,\bar u_\alpha(s)\bigr)\,\d s
     \nonumber\\
  &\quad
     + \int_0^t S(t-s)\,\Sigma_\mu^\alpha\bigl(s,\bar u_\alpha(s)\bigr)\,
       \d W^Q_\alpha(s),
  \label{eq:indep-star}
\end{align}
such that
\begin{equation}\label{eq:lawindepprocess}
    \mu_\alpha=\calL(\bar u_\alpha(\cdot))\in\calP(\mathcal X_T).
\end{equation}
\end{definition}

The main goal of this section is to show the following mean-field limit theorem:

\begin{theorem}
    [Mean-Field Limit on DGMs in Hilbert Space] \label{thm:mfl}
Assume \nameref{H2}--\nameref{H9}. Let $\mu=(\mu_\alpha)_{\alpha\in I}\in\widetilde{\calN}_\infty$ be the unique law-valued solution of the independent process as defined in \eqref{eq:lawindepprocess}. Let $\{A^N\}_{N\ge1}$ and $\{\hat A^N\}_{N\ge1}$ be adjacency matrices such that their associated DGMs satisfy $d_\infty(\eta_{A^N},\eta)\to0$ and $d_\infty(\eta_{\hat A^N},\hat\eta)\to0$ as $N\to\infty$. For the particle system (\ref{eq:mild-particle}) driven, for each $i=1,\dots,N$, by the noise $W^Q_{i/N}$ of \nameref{H7}, we set the empirical path-measure
\begin{equation*}
  \widehat\mu^N\coloneqq\frac1N\sum_{i=1}^N \delta_{u_i^N(\cdot)}
  \in\calP(\mathcal X_T),
\end{equation*}
and for the limit law, we average \eqref{eq:lawindepprocess} over the continuum,
\begin{equation*}
  \bar\mu\coloneqq\int_I \mu_\alpha\,\d \alpha
  \in\calP(\mathcal X_T).
\end{equation*}
Then, $\widehat\mu^N$ converges weakly in probability to $\bar\mu$ in $\calP(\mathcal X_T)$. In other words, for every bounded Lipschitz function $\Phi\colon \mathcal X_T\to\R,$ one has
\begin{equation*}
  \left|
    \int_{\mathcal X_T}\Phi(x)\,\widehat\mu^N(\d x)
    -
    \int_{\mathcal X_T}\Phi(x)\,\bar\mu(\d x)
  \right|
  \xrightarrow{\;\P\;}0.
\end{equation*}
\end{theorem}

\begin{rk}[Where the Heterogeneity Is Kept]\label{rmk:heterogeneity}
The empirical measure $\widehat\mu^N$ is invariant under permutations of the particles and therefore does not keep track of which particle carries which label. Its limit can thus only be the label-averaged law $\bar\mu$, and in this sense Theorem~\ref{thm:mfl} on its own does lose the label information. The heterogeneity is nevertheless present at every other level of the theory. First, $\bar\mu$ is a mixture of the laws $\mu_\alpha$, which differ from label to label and are coupled to each other through the fibers $\eta^\alpha$ and $\hat\eta^\alpha$ in \eqref{eq:eff-drift-star} and \eqref{eq:eff-diff-star}. In general, neither $\bar\mu$ nor its time marginals solve a closed equation, whereas the family $(\mu_{\alpha,t})_{\alpha\in I}$ does, namely the Fokker--Planck system of Theorem~\ref{thm:weak-kolmogorov-cyl-core}. Second, the convergence is proved label by label: Proposition~\ref{prop:coupling} compares the particle $u_i^N$ with the independent process at its own label $i/N$. Third, the label-resolved information can be recovered from the particle system by weighting the particles with a function of their labels, which is the content of Theorem~\ref{thm:weighted-mfl}.
\end{rk}

\begin{rk}[Partitioned Mean-Field Limit]
Suppose that the adjacency matrices and the corresponding DGM limits admit a block decomposition, in the sense that there exists a finite partition $(J_k)_{k=1}^M$ of the unit interval, with $\lambda(J_k)>0$ for all $k$, such that particles with labels in $J_k$ only interact with particles with labels in that same subinterval. Then, assuming \nameref{H2}--\nameref{H9} on each block, we get a mean-field limit on every $J_k$. Set
\begin{equation*}
\mathcal I_k^N
\coloneqq
\left\{
i\in\set{1,\ldots,N}:\frac{i}{N}\in J_k
\right\},
\qquad
N_k^N\coloneqq\left|\mathcal I_k^N\right|.
\end{equation*}
Then, the $k$-th empirical measure
\begin{equation*}
\widehat\mu_k^N
\coloneqq
\frac{1}{N_k^N}
\sum_{i\in\mathcal I_k^N}
\delta_{u_i^N(\cdot)}
\end{equation*}
converges weakly in probability to the $k$-th averaged limit law
\begin{equation*}
\bar\mu_k
\coloneqq
\frac{1}{\lambda(J_k)}
\int_{J_k}\mu_\alpha\,\d \alpha.
\end{equation*}
Moreover, the averaged limiting law can be written as a weighted average
\begin{equation*}
\sum_{k=1}^M\lambda(J_k)\bar\mu_k = \sum_{k = 1}^M \int_{J_k}\mu_\alpha\,\d \alpha = \int_{I}\mu_\alpha\,\d \alpha = \bar\mu.
\end{equation*}
\end{rk}

For the proof of the following corollary, one composes a bounded Lipschitz test function $\varphi: H \to \R$ with the evaluation map at time $t$, i.e. sets $x \mapsto \Phi_t(x)\coloneqq\varphi(x(t))$, and then uses Theorem \ref{thm:mfl} to conclude. Indeed, since evaluation maps are Lipschitz from \((\mathcal X_T,\|\cdot\|_{*,T})\) to \(H\), the function \(\Phi_t\) is again bounded and Lipschitz on path space.

\begin{corollary}
    \label{cor:fixed-time}
Under the assumptions of Theorem \ref{thm:mfl}, for every $t\in[0,T]$,
\begin{equation*}
  \widehat\mu_t^N\coloneqq\frac1N\sum_{i=1}^N \delta_{u_i^N(t)}
\end{equation*}
converges weakly in probability in $\calP(H)$ to
\begin{equation*}
  \bar\mu_t\coloneqq\int_I \mu_{\alpha,t}\,\d \alpha,
  \qquad
  \mu_{\alpha,t}\coloneqq(\mathrm{ev}_t)_\#\mu_\alpha.
\end{equation*}
\end{corollary}
\begin{rk}[Mean-Field Limits in Stronger Topologies] \label{rmk:analytic-outlook}
We could ask what happens if one strengthens \nameref{H3} by assuming that the semigroup $(S(t))_{t\ge0}$ generated by $L$ is \textbf{analytic} and exponentially stable, hence $0\in\rho(L)$ (cf. \cite{pazy2012semigroups}{, Section 2.5} and \cite{hairer2009introduction}{, Section 5.3}), in addition to the quasi-contractive bound. In that case, the fractional powers $(-L)^\gamma$, $\gamma\ge0$, are well-defined (cf. \cite{pazy2012semigroups}{, Section 2.6}), and they induce the \textbf{fractional-domain spaces} $H_\gamma\coloneqq D((-L)^\gamma)$ with norm $\norm{x}_{H_\gamma}\coloneqq\norm{(-L)^\gamma x}_{H}$, for which one has the \textbf{smoothing estimate} (cf. \cite{hairer2009introduction}{, Section 5.4, particularly Proposition 5.40})
\begin{equation*}
  \norm{(-L)^\gamma S(t)}_{\calS_{\infty}(H)}
  \le
  C_\gamma\, t^{-\gamma},
  \qquad t\in(0,T].
\end{equation*}
Plugging this estimate into the mild representations \eqref{eq:mild-particle} and \eqref{eq:indep-star}, we get that both the particle system and the independent process gain spatial regularity for all positive times. Indeed, the term $S(t)u_0$ lies in $H_\gamma$ for every $t>0$ even when $u_0$ only belongs to $H$, the drift convolution can take on the singularity $s \mapsto s^{-\gamma}$ from the smoothing estimate for $\gamma \in [0, 1)$ in the sense that it is integrable, and the stochastic convolution is taken care of as well, given that $\gamma\in[0,\tfrac12)$ (cf. \cite{da2014stochastic}{, Chapter 4}), because of the It\^o isometry, which requires instead the \textit{square}-integrability of $s\mapsto s^{-\gamma}$ near $s=0$. We therefore see that we gain \textit{almost half} a degree in spatial regularity and that the limiting factor is actually the smoothness of the noise. Furthermore, the same interplay between space- and time-regularity seen in \cite{hairer2009introduction}, Theorem 6.17, holds in our setting as well.\\

For a mean-field theorem, what one needs is an estimate for $\mathbb E\,\sup_{t\in[\tau,T]}\norm{\cdot}_{H_\gamma}^2$ for every $\tau\in(0,T]$. Since our coefficients are uniformly bounded, such an estimate can be derived using the \textbf{factorization method} of \cite{daprato1987regularity} (cf. also \cite{hairer2009introduction}{, Theorem 6.10 and Remark 6.11}) with which one can show that the trajectories admit $H_\gamma$-valued continuous versions on $[\tau,T]$, and even on $[0,T]$ whenever the initial data also have uniform $H_\gamma$-moments.\\

Finally, a mean-field limit in this stronger topology would require the initial law condition of \nameref{H9} in terms of the fractional-domain norms, together with corresponding stability estimates for differences of stochastic convolutions in the $H_\gamma$ path norm. The integrability of $s\mapsto s^{-\gamma}$ alone does not give these supremum estimates, so we leave this extension for further work.
\end{rk}
\end{subsection}

\begin{subsection}{Label Regularity}
The following estimate is a regularity property of the limiting law-valued process in the label variable. In words, it states that the label regularity of the initial conditions and that of the DGMs in \nameref{H9} propagate to all finite times. Besides being of independent interest, this regularity is the result which makes it possible to compare the particle with index $i$ with the independent process at the label $i/N$ in our framework. Indeed, the DGM metric $d_\infty$ of Def.~\ref{def:DGMmetric} only tests the fibers against bounded Lipschitz functions of the label, so that the error made by replacing $\eta_{A^N}$ with $\eta$ can be bounded only if the laws $\mu_\beta$ are Lipschitz continuous in $\beta$ (cf.\ \eqref{align:help}). The same regularity turns the average over the grid labels $i/N$ into a Riemann sum for the integral over $I$ (cf.\ the third term in the proof of Theorems~\ref{thm:mfl} and~\ref{thm:weighted-mfl}). In Section \ref{sec:discussion}, we will discuss the sharpness of the regularity assumptions in \nameref{H9} with respect to the conclusions of Theorem \ref{prop:label-regularity}. The result is similar to the last statement in \cite{kuehn2026mean}, Proposition 10, though our proof is organized as a Gr\"onwall argument for the label modulus $D_t$, that is, the smallest Lipschitz constant of $\alpha\mapsto\mu_\alpha$ with respect to $W_{2,t}$ (cf. Subsection \ref{app:label-reg}). The difficulty is that such an argument would require $D_t<\infty$, which is not known a priori, since Proposition~\ref{prop:exist-uniq} only gives measurability of $\alpha\mapsto\mu_\alpha$. We resolve this by first proving the estimate for the Picard iterates, uniformly in the iteration index.

Other similar results and approaches in the graphon literature include \cite{coppini2025nonlinear}, Proposition 3.2 (proof in App. A.3) and \cite{bayraktar2023graphon}, Theorem 2.1 (b). Here, we use that the law-valued solution of the independent process is the limit of the iterates $F^n(\nu_0)$ of an arbitrary family $\nu_0\in\widetilde{\calN}_\infty$, where $F$ maps a family of laws $\nu$ to the family of laws of the solutions of \eqref{eq:indep-star} with coefficients $b_\nu^\alpha$ and $\Sigma_\nu^\alpha$ (cf. Lemma~\ref{lem:admiss} and the proof of Proposition~\ref{prop:exist-uniq}).

\begin{theorem}[Label Regularity] \label{prop:label-regularity}
Assume \nameref{H3}--\nameref{H7} and \nameref{H9}. Let $\mu=(\mu_\alpha)_{\alpha\in I}\in\widetilde{\calN}_\infty$ be a law-valued solution of \eqref{eq:indep-star}. Then, there exists a constant
\begin{equation*}
  C_L
  =
  C_L\bigl(
    \omega,T,L_g,L_h,B_g,B_h,m_\eta,m_{\hat\eta},L_0,L_\eta,L_{\hat\eta}
  \bigr)
  <\infty
\end{equation*}
such that for all $t \in [0, T]$ we have
\begin{equation*}
  W_{2,t}(\mu_{\alpha_1},\mu_{\alpha_2})
  \le
  C_L\,|\alpha_1-\alpha_2|,
  \qquad
  \alpha_1,\alpha_2\in I.
\end{equation*}
In particular, $W_{2,T}(\mu_{\alpha_1},\mu_{\alpha_2}) \le C_L\,|\alpha_1-\alpha_2|$ for all $\alpha_1,\alpha_2\in I$.
\end{theorem}
The proof is carried out in Subsection \ref{app:label-reg}. The Lipschitz scale in \nameref{H9} is the natural one for the argument. Indeed, the fibers $\eta^{\alpha_1}$ and $\eta^{\alpha_2}$ are compared in $d_{\mathrm{BL},I}$, that is, against Lipschitz functions of the label, and the function they are tested against, $\beta\mapsto\int_Hg(x,y)\,\mu_{\beta,s}(\d y)$, is a Lipschitz function with a constant proportional to the label modulus of the law family itself. The estimate for the label modulus therefore closes on itself (cf.\ \eqref{eq:B-label-est} and \eqref{eq:pairwise-Dt-bound}), and the factor $\delta^2=|\alpha_1-\alpha_2|^2$ comes directly from \nameref{H9}.\\

More generally, weaker continuity or measurability assumptions may still allow for mean-field convergence, but typically with weaker regularity of the limiting family $\alpha\mapsto\mu_\alpha$; see \cite{kuehn2026mean}, Theorem~3 and Proposition~9, \cite{bayraktar2023graphon}, Condition~2.2, and \cite{bayraktar2025graphon}. At the unlabeled level, one may instead obtain empirical-measure limits \cite{sznitman2006topics,golse2016dynamics} or graphop limits \cite{backhausz2022action,gkogkas2022graphop}. Thus, the label regularity of the independent process is ultimately constrained by that of the DGMs and the initial data. The sharpness of \nameref{H9} with respect to Theorem~\ref{prop:label-regularity} is discussed below.
\end{subsection}

\begin{subsection}{Coupling Estimate}
The proof idea of Proposition \ref{prop:coupling} is already in the title. Indeed, one \textit{couples} the particle system \eqref{eq:mild-particle} and the independent process \eqref{eq:indep-star} using the same noise and derives an upper bound on the error term
\begin{equation*}
  e_i(t)\coloneqq u_i^N(t)-\bar u_{i/N}(t).
\end{equation*}
The reason for using the same noise is that the stochastic integrals in the two mild formulations can then be subtracted, so that $e_i$ solves an equation whose coefficients are differences of the interaction terms, and this equation can be closed with the Lipschitz assumptions. This kind of coupling goes back to the classical propagation-of-chaos argument \cite{sznitman2006topics}. Comparing \nameref{H8} to the claim of Proposition \ref{prop:coupling} reveals that this is another instance of a propagation result similar to Theorem \ref{prop:label-regularity}, but now for the compatibility between the particle system and the independent process instead of the label regularity. We adapt the corresponding proof from \cite{kuehn2026mean} to our infinite-dimensional setting with quasi-contractive $C_0$-semigroups, though we differ in certain aspects; for instance, we make use of the label regularity theorem (Theorem \ref{prop:label-regularity}) for the control of the DGM approximation terms in order to control the bounded-Lipschitz norm (see Def. \ref{def:DGMmetric}) from the Lipschitz side, cf. \eqref{align:help}.

\begin{proposition}[Coupling Estimate] \label{prop:coupling}
Assume \nameref{H2}--\nameref{H9}. Let $\mu=(\mu_\alpha)_{\alpha\in I}$ be the unique law-valued solution of the independent process. Couple the particle system and the independent process by using, for each $i=1,\dots,N$, the same noise $W^Q_{i/N}$ for $u_i^N$ and $\bar u_{i/N}$ solving \eqref{eq:mild-particle} and \eqref{eq:indep-star}, respectively. If $d_\infty(\eta_{A^N},\eta)\to0$ and $d_\infty(\eta_{\hat A^N},\hat\eta)\to0$, then,
\begin{equation*}
  \frac1N\sum_{i=1}^N
  \eval\norm{u_i^N-\bar u_{i/N}}_{*,T}^2
  \le
  C\Bigl(
    E_0^N
    +\frac1N
    +d_\infty(\eta_{A^N},\eta)^2
    +d_\infty(\eta_{\hat A^N},\hat\eta)^2
  \Bigr)
  \xrightarrow[N\to\infty]{}0,
\end{equation*}
where $E_0^N\coloneqq\frac1N\sum_{i=1}^N\eval\norm{u_{i,0}^N-\bar u_{i/N,0}}_{H}^2$ and the constant $C<\infty$ is independent of $N$.
\end{proposition}
The proof is carried out in Subsection~\ref{app:coupling}. The term $E_0^N$ is the error made from the initial data, $1/N$ is the fluctuation error made when the interaction with the other particles is replaced by an interaction with their laws (a law of large numbers for independent, but not identically distributed paths), and the last two terms are the errors made when the finite graphs are replaced by their limits. In particular, the mean-square distance between the particle system and the independent processes is of order $1/N$ as soon as the initial data and the graphs converge at least at this rate, which is the rate of the classical exchangeable case \cite{sznitman2006topics}. We emphasize that \nameref{H2} is essential to the argument, as it provides the bounds needed to close the Gr\"onwall estimate, and therefore represents a  limitation of the present proof strategy. Likewise, \nameref{H8} provides the initial coupling between the particle system and the limiting family, which Proposition~\ref{prop:coupling} shows to propagate over finite time intervals. Without such an initial coupling, one may still obtain weaker forms of convergence for averaged empirical measures, but not, in general, the pathwise or Wasserstein estimates established here. The graph condition also restricts the possible limiting fibers. Indeed, for fixed $\alpha$ and its row $i=i_N(\alpha)$, given by $\alpha\in I_i^N$, define $a_N^\alpha(\beta)\coloneqq\sum_{j=1}^N A_{ij}^N\mathbf1_{I_j^N}(\beta)$. Then, $\norm{a_N^\alpha}_{L^2(I)}^2\le\alpha_A$, while
\begin{equation*}
 d_{\mathrm{BL},I}\bigl(a_N^\alpha\lambda,\eta_{A^N}^\alpha\bigr)\le\frac{\sqrt{\alpha_A}}{N}.
\end{equation*}
Weak compactness in $L^2(I)$ and uniqueness of the measure limit therefore give $\eta^\alpha=a^\alpha\lambda$, with $\norm{a^\alpha}_{L^2(I)}\le\sqrt{\alpha_A}$; the same argument applies to $\hat\eta$. Thus, under \nameref{H2}, the mean-field theorem allows directed, possibly unbounded densities, but excludes singular limiting fibers. The independent-process and label-regularity results, which do not assume \nameref{H2}, keep the more general DGM setting.

\end{subsection}

\begin{subsection}{General Mean-Field Theorem}\label{sec:weighted-mfl}
The empirical measure in Theorem \ref{thm:mfl} averages over all labels with equal weights. To keep information about the labels, we assign the particle with label $i/N$ the weight $\varphi(i/N)$, where $\varphi\in C(I)$ is a continuous function on the label space. The coupling estimate and label regularity above also yield convergence of these weighted averages, without any additional assumption on the particle system. Equivalently, \eqref{eq:weighted-mfl-tests} below states that the joint empirical measure of labels and paths, $\frac1N\sum_{i=1}^N\delta_{(i/N,\,u_i^N(\cdot))}$ on $I\times\mathcal X_T$, converges to the measure $\mu_\alpha(\d x)\,\d\alpha$ when tested against products $\varphi(\alpha)\Phi(x)$. The particle system determines the whole family $(\mu_\alpha)_{\alpha\in I}$, and not only its average $\bar\mu$ (cf.\ Remark \ref{rmk:heterogeneity}). The family $(\mu_\alpha)_{\alpha\in I}$ plays the role of the fibered measures which solve the Vlasov equation on DGMs in the deterministic setting \cite{kuehn2022vlasov}.

\begin{definition}[Label-Weighted Path Measures]\label{def:weighted-mfl-measures}
For a real-valued function $\varphi\in C(I)$, define the finite signed Borel measures on $\mathcal X_T$
\begin{equation}\label{eq:weighted-mfl-measures}
  \widehat\mu_\varphi^N
  \coloneqq\frac1N\sum_{i=1}^N\varphi(i/N)\delta_{u_i^N(\cdot)},
  \qquad
  \bar\mu_\varphi
  \coloneqq\int_I\varphi(\alpha)\mu_\alpha\,\d \alpha,
\end{equation}
where
\begin{equation*}
  \bar\mu_\varphi(B)
  \coloneqq\int_I\varphi(\alpha)\mu_\alpha(B)\,\d \alpha,
  \qquad B\in\mathcal B(\mathcal X_T).
\end{equation*}
It is well-defined by the measurability of the law family and the boundedness of $\varphi$.
\end{definition}

\begin{theorem}[General Mean-Field Theorem]\label{thm:weighted-mfl}
Under the assumptions of Theorem \ref{thm:mfl}, for every real-valued $\varphi\in C(I)$ and every bounded Lipschitz function $\Phi\colon\mathcal X_T\to\R$,
\begin{equation}\label{eq:weighted-mfl-tests}
  \frac1N\sum_{i=1}^N\varphi(i/N)\Phi\bigl(u_i^N(\cdot)\bigr)
  \xrightarrow{\;\P\;}
  \int_I\varphi(\alpha)\int_{\mathcal X_T}\Phi(x)\,\mu_\alpha(\d x)\,\d \alpha.
\end{equation}
Thus, $\widehat\mu_\varphi^N$ converges weakly in probability to $\bar\mu_\varphi$, in the bounded-Lipschitz test sense of Theorem \ref{thm:mfl}.
\end{theorem}
Theorems \ref{thm:mfl} and \ref{thm:weighted-mfl} are proved together in Subsection \ref{subsec:proof-main}, using a single coupling, fluctuation, and quadrature decomposition. The bound \eqref{eq:weighted-mfl-bound} estimates the expected error by the coupling error of Proposition~\ref{prop:coupling}, a fluctuation term of order $N^{-1/2}$, and the modulus of continuity of $\varphi$ at scale $1/N$.

\begin{rk}[Targeting a Single Label]\label{rmk:single-label}
Theorem~\ref{thm:weighted-mfl} allows us to recover the law at a single label from the particle system. Indeed, let $\alpha_0\in I$ and $\varepsilon>0$, and let $\varphi_\varepsilon\in C(I)$ be non-negative, supported in $[\alpha_0-\varepsilon,\alpha_0+\varepsilon]\cap I$, and such that $\int_I\varphi_\varepsilon(\alpha)\,\d\alpha=1$. Then, for every bounded Lipschitz function $\Phi\colon\mathcal X_T\to\R$, Theorem~\ref{prop:label-regularity} gives
\begin{equation*}
  \left|
    \int_{\mathcal X_T}\Phi(x)\,\bar\mu_{\varphi_\varepsilon}(\d x)
    -\int_{\mathcal X_T}\Phi(x)\,\mu_{\alpha_0}(\d x)
  \right|
  \le\mathrm{Lip}(\Phi)\int_I\varphi_\varepsilon(\alpha)\,W_{2,T}(\mu_\alpha,\mu_{\alpha_0})\,\d\alpha
  \le\mathrm{Lip}(\Phi)\,C_L\,\varepsilon.
\end{equation*}
Hence, the empirical average over the particles with labels in a small window around $\alpha_0$ approximates the law $\mu_{\alpha_0}$ at this label, and not only the averaged law $\bar\mu$.
\end{rk}

\begin{figure}[htbp]
    \centering
    \includegraphics[width=\textwidth]{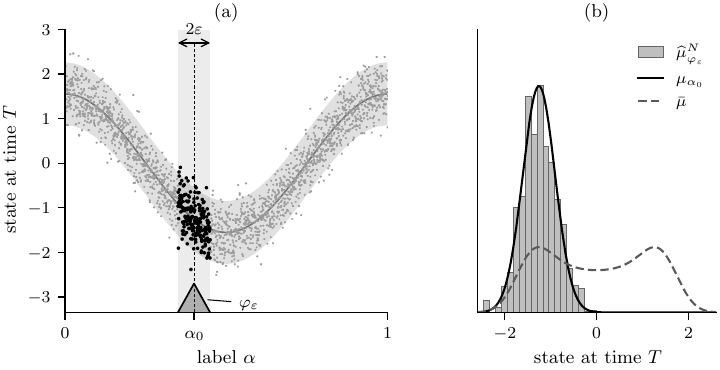}
    \caption{Targeting the label $\alpha_0=0.4$ with $H=\R$, $N=2000$ and $\varepsilon=0.05$. (a) States $u_i^N(T)$ against the label $i/N$. The band shows the mean $\pm2$ standard deviations of the time-$T$ marginal of $\mu_\alpha$, the particles with labels in $[\alpha_0-\varepsilon,\alpha_0+\varepsilon]$ are black, and the tent function $\varphi_\varepsilon$ is drawn at the bottom. (b) Time-$T$ marginal of $\widehat\mu^N_{\varphi_\varepsilon}$ (histogram) against those of $\mu_{\alpha_0}$ (solid) and of the averaged law $\bar\mu$ (dashed). The weighted empirical average recovers the law at $\alpha_0$.}
    \label{fig:single-label}
\end{figure}

In Remark~\ref{rmk:single-label}, the width $\varepsilon$ of the window stays fixed while $N\to\infty$, so that an error of order $\varepsilon$ remains. To recover the law $\mu_{\alpha_0}$ itself, the window has to shrink. We therefore ask in which sense $\bar\mu_{\varphi_\varepsilon}$ converges to $\mu_{\alpha_0}$ as $\varepsilon\to0$, and how fast the window may shrink as $N$ grows.

\begin{theorem}[Convergence at a Single Label]\label{cor:single-label}
Let the assumptions of Theorem~\ref{thm:mfl} hold, let $C_L$ be the constant of Theorem~\ref{prop:label-regularity}, and let $\alpha_0\in I$. For every $\varepsilon\in(0,1]$, let $\varphi_\varepsilon\in C(I)$ be as in Remark~\ref{rmk:single-label}, that is, non-negative, supported in $[\alpha_0-\varepsilon,\alpha_0+\varepsilon]\cap I$, and such that $\int_I\varphi_\varepsilon(\alpha)\,\d\alpha=1$. Then, the following statements hold.
\begin{itemize}
\item[(i)] \textbf{Shrinking Window.} For every $\varepsilon\in(0,1]$, we have $\bar\mu_{\varphi_\varepsilon}\in\calP_2(\mathcal X_T)$ and
\begin{equation}\label{eq:single-label-W2}
  W_{2,T}(\bar\mu_{\varphi_\varepsilon},\mu_{\alpha_0})
  \le
  \left(\int_I\varphi_\varepsilon(\alpha)\,W_{2,T}(\mu_\alpha,\mu_{\alpha_0})^2\,\d\alpha\right)^{1/2}
  \le C_L\,\varepsilon.
\end{equation}
In particular, $\bar\mu_{\varphi_\varepsilon}\to\mu_{\alpha_0}$ in $\bigl(\calP_2(\mathcal X_T),W_{2,T}\bigr)$ as $\varepsilon\to0$.
\item[(ii)] \textbf{Shrinking Window and Growing System.} Assume in addition that there exists a constant $K<\infty$ such that $\norm{\varphi_\varepsilon}_\infty\le K/\varepsilon$ and $\mathrm{Lip}(\varphi_\varepsilon)\le K/\varepsilon^2$ for every $\varepsilon\in(0,1]$, and let
\begin{equation*}
  \theta_N\coloneqq E_0^N+\frac1N+d_\infty(\eta_{A^N},\eta)^2+d_\infty(\eta_{\hat A^N},\hat\eta)^2
\end{equation*}
be the error term of the coupling estimate (Proposition~\ref{prop:coupling}). Then, there exists a constant $C<\infty$, which only depends on $K$, $C_L$, and the constant $C$ in the coupling estimate, such that for every bounded Lipschitz function $\Phi\colon\mathcal X_T\to\R$, every $N\ge1$, and every $\varepsilon\in(0,1]$ with $N\varepsilon\ge1$,
\begin{equation}\label{eq:single-label-bound}
  \eval\left|
    \int_{\mathcal X_T}\Phi(x)\,\widehat\mu^N_{\varphi_\varepsilon}(\d x)
    -\int_{\mathcal X_T}\Phi(x)\,\mu_{\alpha_0}(\d x)
  \right|
  \le C\bigl(\norm{\Phi}_\infty+\mathrm{Lip}(\Phi)\bigr)
  \left(\varepsilon+\sqrt{\frac{\theta_N}{\varepsilon}}\right).
\end{equation}
\end{itemize}
Consequently, under the assumptions of (ii), for every bounded Lipschitz function $\Phi\colon\mathcal X_T\to\R$,
\begin{equation}\label{eq:single-label-iterated}
  \lim_{\varepsilon\to0}\,\limsup_{N\to\infty}\,
  \eval\left|
    \int_{\mathcal X_T}\Phi(x)\,\widehat\mu^N_{\varphi_\varepsilon}(\d x)
    -\int_{\mathcal X_T}\Phi(x)\,\mu_{\alpha_0}(\d x)
  \right|=0,
\end{equation}
and for every sequence $(r_N)_{N\ge1}\subseteq(0,1]$ with $r_N\to0$ and $\theta_N/r_N\to0$ as $N\to\infty$,
\begin{equation}\label{eq:single-label-joint}
  \int_{\mathcal X_T}\Phi(x)\,\widehat\mu^N_{\varphi_{r_N}}(\d x)
  \xrightarrow[N\to\infty]{}
  \int_{\mathcal X_T}\Phi(x)\,\mu_{\alpha_0}(\d x)
  \qquad\text{in }L^1(\P).
\end{equation}
In particular, $\widehat\mu^N_{\varphi_{r_N}}$ converges weakly in probability to $\mu_{\alpha_0}$, in the bounded-Lipschitz test sense of Theorem~\ref{thm:mfl}.
\end{theorem}

The proof is given in Subsection~\ref{subsec:proof-main}. A smaller window decreases the first term in \eqref{eq:single-label-bound}, which comes from the label regularity, and increases the second one, since fewer particles have labels in the window. For $\theta_N\le1$, the choice $r_N=\theta_N^{1/3}$ gives both terms the same order. The error is then at most of order $N^{-1/3}$ if $E_0^N$ and the squared graph distances are of order $1/N$. The assumptions on the windows in (ii) are satisfied, for instance, by the normalized triangular windows $\varphi_\varepsilon(\alpha)=c_\varepsilon\max\{1-|\alpha-\alpha_0|/\varepsilon,0\}$ with $K=2$. As in Corollary~\ref{cor:fixed-time}, the bound \eqref{eq:single-label-bound} also holds for the time marginals at every $t\in[0,T]$, with limit $\mu_{\alpha_0,t}$.

\end{subsection}

\begin{subsection}{Fokker--Planck Equation}
    We now identify the time marginals of the law-valued solution of the independent process as a solution to a weak Fokker--Planck equation on \(H\) over the cylindrical test core $\mathfrak T$ (cf. Def. \ref{def:cyl-core}), which, as we shall see in Proposition \ref{prop:cyl-core-law-determining}, is a law-determining set. This is the infinite-dimensional, label-dependent counterpart of the nonlinear Fokker--Planck equation which describes mean-field limits at the level of laws in finite dimensions (cf.\ \cite{kuehn2026mean}, and \cite{kuehn2022vlasov} for the Vlasov equation on DGMs in the deterministic case). A mild solution does not take values in $D(L)$ in general, so that the generator cannot be applied to the solution, and It\^o's formula is not available for general smooth functions on $H$, which is why we restrict to the domain of the adjoint of the generator. For $\phi\in\mathfrak T$, the unbounded operator is moved to the test function, and the term $\langle x,L^*D\phi(x)\rangle_H$ is well-defined for every $x\in H$.

\begin{definition}[Cylindrical Test Core, cf.\ \cite{long2000kolmogorov}, Remark 3.1] \label{def:cyl-core}
Let
\begin{equation*}
  \mathfrak T
  \coloneqq
  \bigcup_{m\ge1}
  \left\{
    \phi:H\to\R:
    \phi(x)
    =
    \varphi\bigl(\langle x,\xi_1\rangle_H,\dots,\langle x,\xi_m\rangle_H\bigr),
    \ \xi_1,\dots,\xi_m\in D(L^*),
    \ \varphi\in C_b^2(\R^m)
  \right\}.
\end{equation*}
For $\phi\in\mathfrak T$ of the above form, define
\begin{equation}\label{eq:derivative1}
    D\phi(x)
  =
  \sum_{i=1}^m
  \partial_i\varphi\bigl(\langle x,\xi_1\rangle_H,\dots,\langle x,\xi_m\rangle_H\bigr)\,\xi_i,
\end{equation}
and
\begin{equation}\label{eq:derivative2}
     D^2\phi(x)
  =
  \sum_{i,j=1}^m
  \partial_{ij}\varphi\bigl(\langle x,\xi_1\rangle_H,\dots,\langle x,\xi_m\rangle_H\bigr)\,
  \xi_i\otimes\xi_j.
\end{equation}
Here, $\xi_i\otimes\xi_j$ denotes the operator $z\mapsto\langle z,\xi_j\rangle_H\,\xi_i$ on $H$. Then, $D\phi(x)\in D(L^*)$ and $D^2\phi(x)$ is finite-rank for every $x\in H$.
\end{definition}
The following proposition shows that the set $\mathfrak T$ is large enough to distinguish between two measures on $H$. It is a special case of \cite{da2014stochastic}, Proposition 2.5, since $D(L^*)$ is dense in $H$.

\begin{proposition}[Cylindrical Core Is Law-Determining] \label{prop:cyl-core-law-determining}
Let $\nu_1,\nu_2\in\calP(H)$. Assume that
\begin{equation*}
  \int_H \phi(x)\,\nu_1(\d x)
  =
  \int_H \phi(x)\,\nu_2(\d x),
  \qquad
  \forall\,\phi\in\mathfrak T.
\end{equation*}
Then, $\nu_1=\nu_2$.
\end{proposition}
To show the next statement, particularly the first step, we may refer to \cite{da2014stochastic}, Theorem 6.5, stating that mild, square-integrable solutions are also weak ones. We instead choose to show this explicitly in the spirit of \cite{hairer2009introduction}, Proposition 6.7, so as to highlight some of the strategies often employed to show a weak representation from a mild one.
\begin{theorem}[Weak Nonlinear Fokker--Planck Equation on $\mathfrak T$] \label{thm:weak-kolmogorov-cyl-core}
Assume \nameref{H3}--\nameref{H7} and let $\mu=(\mu_\alpha)_{\alpha\in I}\in\widetilde{\calN}_\infty$ be a law-valued solution of \eqref{eq:indep-star}. Take $\alpha\in I$, and let $\bar u_\alpha$ be an adapted mild solution of \eqref{eq:indep-star} with $\calL(\bar u_\alpha(\cdot))=\mu_\alpha$. Then, for every $\phi\in\mathfrak T$ and every $t\in[0,T]$,
\begin{align}
  \int_H \phi(x)\,\mu_{\alpha,t}(\d x)
  &=
  \int_H \phi(x)\,\mu_{\alpha,0}(\d x)
  +\int_0^t\int_H \langle x,L^*D\phi(x)\rangle_H\,\mu_{\alpha,s}(\d x)\,\d s\nonumber\\
  &\quad
  +\int_0^t\int_H \langle D\phi(x),b_\mu^\alpha(s,x)\rangle_H\,\mu_{\alpha,s}(\d x)\,\d s\nonumber\\
  &\quad
  +\frac12\int_0^t\int_H
  \Tr\!\Bigl(
    \Sigma_\mu^\alpha(s,x)\bigl(\Sigma_\mu^\alpha(s,x)\bigr)^*D^2\phi(x)
  \Bigr)\,\mu_{\alpha,s}(\d x)\,\d s,
  \label{eq:weak-kolmogorov-cyl-core}
\end{align}
where $\mu_{\alpha,s}\coloneqq(\mathrm{ev}_s)_\#\mu_\alpha$.
\end{theorem}

\begin{rk}[Scope of the Fokker--Planck Equation]\label{rmk:fpe-scope}
Equation \eqref{eq:weak-kolmogorov-cyl-core} is a system indexed by the labels: the equation for $\mu_{\alpha,\cdot}$ involves the marginals $\mu_{\beta,\cdot}$ at all other labels through the fibers $\eta^\alpha$ and $\hat\eta^\alpha$, and this is how the network enters the limiting equation. In the homogeneous case $\eta^\alpha=\hat\eta^\alpha=\lambda$ with label-independent initial laws, the Picard iterates of a label-independent family are label-independent, so that $\mu_\alpha$ does not depend on $\alpha$ by Proposition~\ref{prop:exist-uniq}, and \eqref{eq:weak-kolmogorov-cyl-core} reduces to the nonlinear Fokker--Planck equation of a McKean--Vlasov stochastic evolution equation on $H$. We only show that the marginals of the independent process solve \eqref{eq:weak-kolmogorov-cyl-core}. Whether they are the unique solution is a separate question, which is delicate in infinite dimensions already for linear Fokker--Planck--Kolmogorov equations (cf.\ \cite{bogachev2013analytic}), and which we do not address here.
\end{rk}

\end{subsection}
\end{section}

%% file: Discussion.tex
\begin{section}{Sharpness of the Label-Regularity Assumptions}\label{sec:discussion}
The following examples show the sharpness of the three assumptions in \nameref{H9} with respect to the conclusion of the label regularity theorem (Theorem \ref{prop:label-regularity}). We begin with one where the initial condition regularity \eqref{eq:init-label-Lip-prime} is not met, then continue by breaking each of the two DGM conditions \eqref{eq:eta-label-BL} and \eqref{eq:hateta-label-BL} one at a time, in the setting of a jump discontinuity. We end with a family of examples having any prescribed Hölder exponent strictly smaller than one, but not satisfying \eqref{eq:eta-label-BL}. In order to keep calculations as simple as possible, we take examples which essentially live in one dimension. Throughout, the initial conditions and noises are realized as in \nameref{H7}.

\begin{example}[Non-Lipschitz Initial Condition]
Let \(H=L^2(0,1)\), take \(L=\Delta_D\) with Dirichlet boundary conditions, and let \((S(t))_{t\ge0}\) be the associated heat semigroup. Assume that the terms $g, h, \eta, \hat{\eta}$ are zero. Take a unit vector \(e_1\in H\) and set
\begin{equation*}
\bar\mu_{\alpha,0}\coloneqq\delta_{\sqrt{\alpha}e_1},
\qquad \alpha\in[0,1].
\end{equation*}
Then, the independent process at label \(\alpha\) is
\begin{equation*}
\bar u_\alpha(t)
=
S(t)\sqrt{\alpha}e_1.
\end{equation*}
The assumptions \nameref{H3}--\nameref{H7} and the two DGM conditions in \nameref{H9} are satisfied. However,
\begin{equation*}
W_2(\bar\mu_{\alpha,0},\bar\mu_{0,0})
=
W_2(\delta_{\sqrt{\alpha}e_1},\delta_0)
= \|\sqrt{\alpha} e_1-0\|_H =
\sqrt{\alpha},
\end{equation*}
so that no constant \(L_0<\infty\) can satisfy $W_2(\bar\mu_{\alpha,0},\bar\mu_{0,0}) \le L_0|\alpha-0|$ for $\alpha \in (0, 1]$, because this would yield a contradiction for small enough $\alpha>0$.

Now, let \(\mu_\alpha\coloneqq\mathcal L(\bar u_\alpha)\) be the law of the independent process. Since $\sqrt{\alpha} = W_2(\bar\mu_{\alpha,0},\bar\mu_{0,0}) = W_{2, 0}(\mu_\alpha,\mu_0) \le W_{2,T}(\mu_\alpha,\mu_0)$, we have
\begin{equation*}
W_{2,T}(\mu_\alpha,\mu_0)
\ge
\sqrt{\alpha},
\end{equation*}
so that the conclusion of Theorem \ref{prop:label-regularity} cannot hold without \eqref{eq:init-label-Lip-prime}.   
\end{example}

\begin{example}[Non-Lipschitz DGM: Jump Discontinuity in Deterministic DGM] \label{ex:failure-Hstar8-drift}
Again, let \(H=L^2(0,1)\), take \(L=\Delta_D\) with Dirichlet boundary conditions, and let \((S(t))_{t\ge0}\) be the associated heat semigroup. We now take \(e_1(x)=\sqrt 2\sin(\pi x)\), so that
\begin{equation}\label{eq:eigequation}
    \Delta_D e_1=-\pi^2 e_1.
\end{equation}
Let \(a\in(0,1)\setminus\{\frac12\}\) and \(p_{\rm in},p_{\rm out}\ge 0\) with \(p_{\rm in}\neq p_{\rm out}\). Set $I_1=[0,a]$, $ I_2=(a,1]$, and define the hard two-block DGM density similarly to Exa. \ref{exa:countersandnon}, but now the blocks have different widths,
\begin{equation*}
    W(\alpha,\beta)
    \coloneqq
    p_{\rm in}\mathbf 1_{\{\alpha,\beta\in I_1\}\cup\{\alpha,\beta\in I_2\}}
    +
    p_{\rm out}\mathbf 1_{\{\alpha\in I_1,\beta\in I_2\}\cup\{\alpha\in I_2,\beta\in I_1\}}.
\end{equation*}
Figure~\ref{fig:graphon} illustrates this two-block density with unequal block widths.
\begin{figure}[H]
    \centering
    \includegraphics[width=0.37\textwidth]{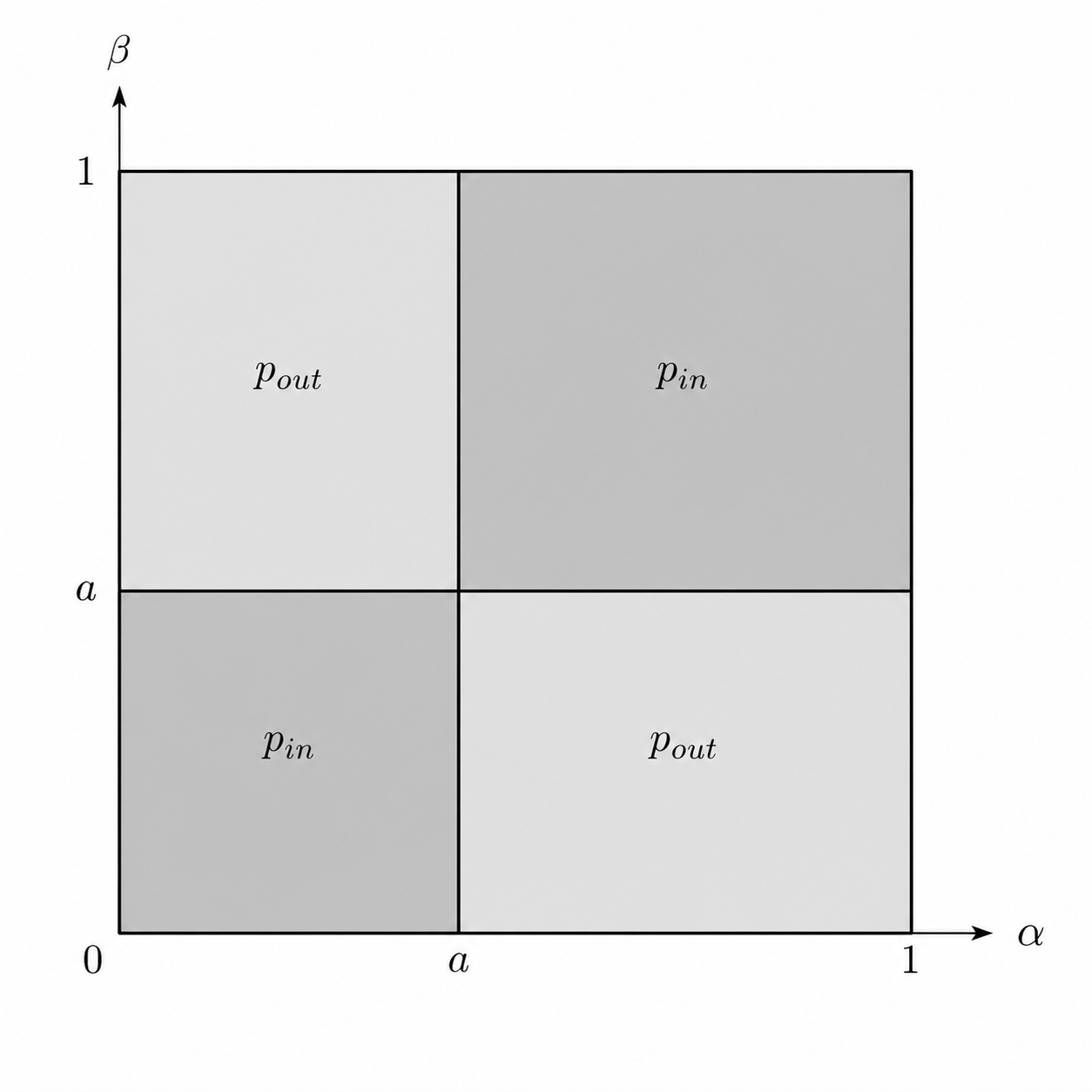}
    \caption{Hard two-block DGM density with unequal block widths and heights.}
    \label{fig:graphon}
\end{figure}
Let $\eta^\alpha(\d \beta)\coloneqq W(\alpha,\beta)\,\d \beta$ and $\hat\eta^\alpha= 0$. Take $\bar\mu_{\alpha,0}=\delta_0$ and define $ g=e_1$ and $h =0$. Then, \nameref{H3}--\nameref{H7} and all conditions in \nameref{H9} except for \eqref{eq:eta-label-BL} are satisfied. Indeed, if \(\alpha_1<a<\alpha_2\), then
\begin{equation*}
    \eta^{\alpha_1}(\d \beta)-\eta^{\alpha_2}(\d \beta)
    =
    (p_{\rm in}-p_{\rm out})
    \bigl(\mathbf 1_{I_1}(\beta)-\mathbf 1_{I_2}(\beta)\bigr)\,\d \beta.
\end{equation*}
Testing against \(\varphi= 1\) gives
\begin{equation*}
    d_{\mathrm{BL},I}(\eta^{\alpha_1},\eta^{\alpha_2})
    \ge
    \left|
        \int_I 1\,(\eta^{\alpha_1}-\eta^{\alpha_2})(\d \beta)
    \right|
    =
    |p_{\rm in}-p_{\rm out}|\,|2a-1|>0.
\end{equation*}
Letting \(\alpha_1\uparrow a\) and \(\alpha_2\downarrow a\), we have $|\alpha_1-\alpha_2|\to 0$ while the left-hand side stays bounded from below by a strictly positive constant. Thus, \eqref{eq:eta-label-BL} does not hold. Now, for the corresponding independent process, since \(g= e_1\),
\begin{equation*}
    b^\alpha_\mu(t,x)
    =
    \int_I\int_H e_1\,\mu_{\beta,t}(\d y)\,\eta^\alpha(\d \beta)
    =
    m(\alpha)e_1,
\end{equation*}
where
\begin{equation*}
    m(\alpha)\coloneqq\eta^\alpha(I)
    =
    \begin{cases}
        a p_{\rm in}+(1-a)p_{\rm out}, & \alpha\in I_1,\\[1mm]
        a p_{\rm out}+(1-a)p_{\rm in}, & \alpha\in I_2.
    \end{cases}
\end{equation*}
Because \(\hat\eta=0\) and \(h=0\), the independent process only has the drift part,
\begin{equation*}
    \bar u_\alpha(t)
    =
    \int_0^t S(t-s)m(\alpha)e_1\,\d s,
\end{equation*}
and using the eigenvalue equation \eqref{eq:eigequation}, we have \(S(r)e_1=e^{-\pi^2 r}e_1\), so that we can get an explicit form of the independent process
\begin{equation*}
    \bar u_\alpha(t)
    =
    m(\alpha)\frac{1-e^{-\pi^2 t}}{\pi^2}e_1.
\end{equation*}
Therefore, $ \mu_\alpha = \delta_{\bar u_\alpha(\cdot)} \in \mathcal P(\calX_T).$ For \(\alpha_1<a<\alpha_2\),
\begin{equation*}
\begin{aligned}
    W_{2,T}(\mu_{\alpha_1},\mu_{\alpha_2})
    &=
    \|\bar u_{\alpha_1}-\bar u_{\alpha_2}\|_{*,T}
    \\[1mm]
    &=
    |m(\alpha_1)-m(\alpha_2)|
    \sup_{0\le t\le T}
    \frac{1-e^{-\pi^2 t}}{\pi^2}
    \|e_1\|_H
    \\[1mm]
    &=
    |p_{\rm in}-p_{\rm out}|\,|2a-1|\,
    \frac{1-e^{-\pi^2 T}}{\pi^2} > 0,
\end{aligned}
\end{equation*}
which is strictly positive and independent of the distance \(|\alpha_1-\alpha_2|\). Hence,
\begin{equation*}
    \frac{W_{2,T}(\mu_{\alpha_1},\mu_{\alpha_2})}
         {|\alpha_1-\alpha_2|}
    \to \infty
    \qquad
    \text{as } \alpha_1\uparrow a,\ \alpha_2\downarrow a,
\end{equation*}
and therefore, the conclusion of Theorem \ref{prop:label-regularity} cannot hold without \eqref{eq:eta-label-BL}. \label{exa:h8lackssecond}
\end{example}

\begin{example}[Non-Lipschitz DGM: Jump Discontinuity in Stochastic DGM] \label{ex:failure-Hstar8-diffusion}
We take the same setting as in the previous example, except we now swap the roles of the deterministic and stochastic DGMs and take $g = 0$ and $h = G$ for some non-zero \(G\in L_2^{0,Q}\), where $W_{\alpha}^Q$, $\alpha \in I$, is the family of generalized $Q$-Wiener processes of \nameref{H7}. Then, \nameref{H3}--\nameref{H7} and all conditions in \nameref{H9} except for \eqref{eq:hateta-label-BL} are satisfied for the same reason as in the previous example. Similarly to Exa. \ref{ex:failure-Hstar8-drift}, the independent process can be written as
\begin{equation*}
    \bar u_\alpha(t)
    =
    \hat m(\alpha)
    \int_0^t S(t-s)G\,\d W^Q_\alpha(s),
\end{equation*}
where
\begin{equation*}
    \hat m(\alpha)\coloneqq\hat\eta^\alpha(I)
    =
    \begin{cases}
        a p_{\rm in}+(1-a)p_{\rm out}, & \alpha\in I_1,\\[1mm]
        a p_{\rm out}+(1-a)p_{\rm in}, & \alpha\in I_2.
    \end{cases}
\end{equation*}
Choose \(t_0\in(0,T]\) and \(\ell\in H\) with \(\|\ell\|_H=1\) such that the (scaled) variance is strictly positive,
\begin{equation*}
    \sigma_{t_0}^2
    \coloneqq
    \int_0^{t_0}
    \|G^*S(t_0-s)^*\ell\|_{U_0}^2\,\d s
    >0.
\end{equation*}
Here, $G^*\colon H\to U_0$ is the Hilbert space adjoint of $G$. Such $t_0$ and $\ell$ exist since \(G\neq0\). The idea now is to consider the independent process projected onto the direction $\ell$ at time $t_0$. For this, we define the projection-evaluation map
\begin{equation*}
    \Phi:\calX_T\to \mathbb R,
    \qquad
    \Phi(x)\coloneqq\langle x(t_0),\ell\rangle_H .
\end{equation*}
Since \(\|\ell\|_H=1\), this map is \(1\)-Lipschitz with respect to the supremum norm. Moreover, for \(\alpha_i\in I_i\), \(i=1,2\), the two pushforward laws of the independent process at label $\alpha_i$ are one-dimensional centered Gaussian laws
\begin{equation*}
    \Phi_\#\mu_{\alpha_1}
    =
    \mathcal N(0,\hat m(\alpha_1)^2\sigma_{t_0}^2),
    \qquad
    \Phi_\#\mu_{\alpha_2}
    =
    \mathcal N(0,\hat m(\alpha_2)^2\sigma_{t_0}^2).
\end{equation*}
Indeed, by definition of the pushforward measure, $\Phi_\#\mu_\alpha = \Law\bigl(\Phi(\bar u_\alpha)\bigr) = \Law\bigl(\langle \bar u_\alpha(t_0),\ell\rangle_H\bigr)$. Using the explicit representation of \(\bar u_\alpha\) from above, we have
\begin{equation*}
    \langle \bar u_\alpha(t_0),\ell\rangle_H
    =
    \hat m(\alpha)
    \int_0^{t_0}
        \left\langle
            G^*S(t_0-s)^*\ell,
            \d W^Q_\alpha(s)
        \right\rangle_{U_0} .
\end{equation*}
The above is a centered Gaussian random variable with variance
\begin{equation*}
    \hat m(\alpha)^2
    \int_0^{t_0}
    \|G^*S(t_0-s)^*\ell\|_{U_0}^2\,\d s
    =
    \hat m(\alpha)^2\sigma_{t_0}^2.
\end{equation*}
Thus, $\Phi_\#\mu_\alpha = \mathcal N(0,\hat m(\alpha)^2\sigma_{t_0}^2)$. Now, since the Wasserstein distance does not increase under \(1\)-Lipschitz pushforwards,\footnote{Indeed, every coupling of \(\mu_{\alpha_1}\) and \(\mu_{\alpha_2}\) is pushed forward by \((\Phi,\Phi)\) to a coupling of \(\Phi_\#\mu_{\alpha_1}\) and \(\Phi_\#\mu_{\alpha_2}\), and the transport cost cannot increase because $|\Phi(x)-\Phi(y)|\le \|x-y\|_{*, T}$.} we get for $\alpha_1 < a < \alpha_2$
\begin{equation*}
\begin{aligned}
    W_{2,T}(\mu_{\alpha_1},\mu_{\alpha_2})
    &\ge
    W_2\!\left(
        \Phi_\#\mu_{\alpha_1},
        \Phi_\#\mu_{\alpha_2}
    \right)
    \\[1mm]
    &=
    W_2\!\left(
        \mathcal N(0,\hat m(\alpha_1)^2\sigma_{t_0}^2),
        \mathcal N(0,\hat m(\alpha_2)^2\sigma_{t_0}^2)
    \right)
    \\[1mm]
    &=
    |\hat m(\alpha_1)-\hat m(\alpha_2)|\,\sigma_{t_0}
    \\[1mm]
    &=
    |p_{\rm in}-p_{\rm out}|\,|2a-1|\,\sigma_{t_0} > 0,
\end{aligned}
\end{equation*}
where we used $W_2(\mathcal N(0,s_1^2),\mathcal N(0,s_2^2))=|s_1-s_2|$ for $s_1,s_2\ge0$. Indeed, Cauchy--Schwarz gives $\mathbb E|X-Y|^2\ge(s_1-s_2)^2$ for every coupling, and equality is attained by $X=s_1Z$, $Y=s_2Z$ with $Z\sim\mathcal N(0,1)$. This lower bound is strictly positive, independent of our choice of labels, even as $|\alpha_2-\alpha_1| \to 0$. Hence, the conclusion of Theorem \ref{prop:label-regularity} cannot hold without \eqref{eq:hateta-label-BL}.
\end{example}

\begin{example}[Hölder but Non-Lipschitz Deterministic DGM] \label{ex:holder-DGM-not-Lipschitz}
Consider the same setting as in Exa. \ref{ex:failure-Hstar8-drift}, except now, we take some \(\gamma\in(0,1)\) and define a DGM by
\begin{equation*}
    \eta^\alpha(\d \beta)\coloneqq\alpha^\gamma\,\d \beta,
    \qquad \alpha\in I=[0,1].
\end{equation*}
The assumptions \nameref{H3}--\nameref{H7} and all conditions in \nameref{H9} except for \eqref{eq:eta-label-BL} are satisfied. We first check the regularity of the DGM. For \(\alpha_1,\alpha_2\in I\),
\begin{equation*}
    \eta^{\alpha_1}(\d \beta)-\eta^{\alpha_2}(\d \beta)
    =
    \bigl(\alpha_1^\gamma-\alpha_2^\gamma\bigr)\,\d \beta.
\end{equation*}
Hence,
\begin{equation*}
    d_{\mathrm{BL},I}(\eta^{\alpha_1},\eta^{\alpha_2})
    =
    |\alpha_1^\gamma-\alpha_2^\gamma|.
\end{equation*}
Indeed, the upper bound follows from
\begin{equation*}
    \left|
    \int_I \varphi(\beta)\,
    (\eta^{\alpha_1}-\eta^{\alpha_2})(\d \beta)
    \right|
    \le
    |\alpha_1^\gamma-\alpha_2^\gamma|
\end{equation*}
for every \(\varphi\in\mathrm{BL}_1(I)\), and equality is attained with \(\varphi= 1\). Now, since \(r\mapsto r^\gamma\) is \(\gamma\)-Hölder continuous on \([0,1]\), we have
\begin{equation*}
    d_{\mathrm{BL},I}(\eta^{\alpha_1},\eta^{\alpha_2}) = |\alpha_1^\gamma-\alpha_2^\gamma|
    \le
    |\alpha_1-\alpha_2|^\gamma,
    \qquad \alpha_1,\alpha_2\in I.
\end{equation*}
Thus, the DGM is $\gamma$-Hölder continuous. However, it is not Lipschitz and thus \eqref{eq:eta-label-BL} does not hold. Indeed, taking \(\alpha_1=\alpha \in (0,1]\) and \(\alpha_2=0\), we get
\begin{equation*}
    \frac{
        d_{\mathrm{BL},I}(\eta^\alpha,\eta^0)
    }{
        |\alpha-0|
    }
    =
    \frac{\alpha^\gamma}{\alpha}
    =
    \alpha^{\gamma-1}
    \to\infty
    \qquad\text{as }\alpha\downarrow0.
\end{equation*}
Now, the independent process has the mild representation
\begin{equation*}
    \bar u_\alpha(t)
    =
    \int_0^t
    S(t-s)
    \left(
        \int_I\int_H g(\bar u_\alpha(s),y)\,\mu_{\beta,s}(\d y)\,\eta^\alpha(\d \beta)
    \right)
    \d s.
\end{equation*}
As in Exa. \ref{exa:h8lackssecond}, since \(g= e_1\), we get
\begin{equation*}
    \bar u_\alpha(t)
    =
    \alpha^\gamma
    \frac{1-e^{-\pi^2 t}}{\pi^2}
    e_1,
    \qquad t\in[0,T].
\end{equation*}
Consequently, $\mu_\alpha=\delta_{\bar u_\alpha(\cdot)} \in\mathcal P(\calX_T)$, and for \(\alpha_1,\alpha_2\in I\),
\begin{equation*}
\begin{aligned}
    W_{2,T}(\mu_{\alpha_1},\mu_{\alpha_2})
    &=
    \|\bar u_{\alpha_1}-\bar u_{\alpha_2}\|_{*, T}
    \\[1mm]
    &=
    |\alpha_1^\gamma-\alpha_2^\gamma|
    \sup_{0\le t\le T}
    \frac{1-e^{-\pi^2 t}}{\pi^2}\|e_1\|_H
    \\[1mm]
    &=
    |\alpha_1^\gamma-\alpha_2^\gamma|
    \frac{1-e^{-\pi^2 T}}{\pi^2}.
\end{aligned}
\end{equation*}
Taking again \(\alpha_1=\alpha \in (0,1]\) and \(\alpha_2=0\), we get
\begin{equation*}
    \frac{
        W_{2,T}(\mu_\alpha,\mu_0)
    }{
        |\alpha-0|
    }
    =
    \frac{1-e^{-\pi^2 T}}{\pi^2}
    \alpha^{\gamma-1}
    \to\infty
    \qquad\text{as }\alpha\downarrow0.
\end{equation*}
Hence, the conclusion of Theorem \ref{prop:label-regularity} cannot hold without \eqref{eq:eta-label-BL}, even when the Hölder exponent $\gamma$ is chosen arbitrarily close to one. Swapping the roles of the DGMs and using the projection argument of Exa. \ref{ex:failure-Hstar8-diffusion} yields the analogous conclusion for \eqref{eq:hateta-label-BL}.
\end{example}

In this section, we saw that each of the three conditions in \nameref{H9} are necessary for the conclusion of the label regularity theorem (Thm.~\ref{prop:label-regularity}), and in Example~\ref{ex:holder-DGM-not-Lipschitz}, we observed that even the label regularity of the limit is precisely that of the DGM. For the mean-field limit, this is important because our proofs use the constant $C_L$ quantitatively, in the DGM approximation term \eqref{align:help} of the coupling estimate and in the Riemann sum in the proof of Theorem~\ref{thm:weighted-mfl}. However, it is important to note that the examples do not exclude a possible mean-field limit result under weaker label regularity, for instance for DGMs which satisfy \nameref{H9} only on the blocks of a finite partition of $I$, as in Exa.~\ref{ex:failure-Hstar8-drift} and Example~\ref{ex:failure-Hstar8-diffusion}. Such an extension would require a blockwise version of \eqref{align:help}, and we do not pursue it here.

\end{section}

%% file: Proofs_Main_Results.tex
\begin{section}{Proofs of the Main Results}\label{sec:proofs}
\begin{subsection}{Proof of the Label-Regularity Theorem}\label{app:label-reg}
We give here the proof of the label regularity theorem (Theorem \ref{prop:label-regularity}). The idea is to compare the independent process at two labels $\alpha_1$ and $\alpha_2$ by realizing it on a common probability space, with the same noise and with initial data which are as close as their laws allow, and to estimate the difference of the two paths. The difference of the coefficients splits into two parts. The first one compares the same fiber at two different states and is bounded with help of the Lipschitz assumptions and Gr\"onwall's lemma. The second one compares the two fibers $\eta^{\alpha_1}$ and $\eta^{\alpha_2}$ at the same state. It is bounded thanks to \nameref{H9}. We then apply the resulting inequality to the Picard iterates of the independent process together with Gr\"onwall's lemma in order to close the proof.

\begin{proof}{(Theorem \ref{prop:label-regularity})}
Set $C_g\coloneqq B_g + L_g$, and $C_h\coloneqq B_h + L_h$ (cf. proof of Proposition \ref{prop:exist-uniq}). For $t\in[0,T]$, define the label modulus
\begin{equation*}
  D_t
  \coloneqq
  \sup_{\alpha_1\neq \alpha_2}
  \frac{W_{2,t}(\mu_{\alpha_1},\mu_{\alpha_2})}{|\alpha_1-\alpha_2|}
  \in [0,\infty].
\end{equation*}
We want to show that
\begin{equation}
  D_t^2
  \le
  A_0 + A_1 \int_0^t D_s^2\,\d s,
  \qquad t\in[0,T],
  \label{eq:Dt-Volterra}
\end{equation}
for some constants $A_0,A_1<\infty$. If $D_t$ were known to be finite, the conclusion would follow from Gr\"onwall's lemma. A priori, however, we only know that $\alpha\mapsto\mu_\alpha$ is measurable, so that $D_t=\infty$ is possible, in which case \eqref{eq:Dt-Volterra} would be void. Steps 1 to 5 below derive \eqref{eq:Dt-Volterra}, and Step 6 uses this inequality along the Picard iterates, where finiteness  of the continuity modulus is available at every iterate. We conclude by taking the limit of this iteration on both sides.

\medskip\noindent \textbf{Step 1: Go to Mild Representation via Couplings.} Let $\alpha_1,\alpha_2\in I$ with $\delta\coloneqq|\alpha_1-\alpha_2|>0$, and take $\varepsilon>0$. Since $W_{2,t}$ is an infimum over couplings, every pair of processes with laws $\mu_{\alpha_1}$ and $\mu_{\alpha_2}$ gives an upper bound, and we are free to choose a pair. The processes $\bar u_{\alpha_1}$ and $\bar u_{\alpha_2}$ of \nameref{H7} are not suitable. Indeed, \nameref{H7}(c) only gives us that their inputs are independent for a.e.\ pair of labels, so that their difference does not get arbitrarily small. We therefore construct a new pair on an auxiliary probability space, driven by one and the same noise.
 By Proposition \ref{prop:exist-uniq}, the laws $\mu_{\alpha_1}$ and $\mu_{\alpha_2}$ of the independent process \eqref{eq:indep-star} are well-defined. Let $\pi_0\in\mathcal P(H\times H)$ be an $\varepsilon$-optimal coupling of the corresponding initial conditions $\bar\mu_{\alpha_1,0}$ and $\bar\mu_{\alpha_2,0}$ in $W_2$, i.e.\
\begin{equation*}
  \int_{H\times H}\|x-y\|_H^2\,\pi_0(\d x,\d y)
  \le
  W_2(\bar\mu_{\alpha_1,0},\bar\mu_{\alpha_2,0})^2+\varepsilon.
\end{equation*}
Such a coupling exists by definition of $W_2$ as an infimum. On an auxiliary filtered probability space satisfying the usual conditions, let $(u_1^0,u_2^0)$ be $\mathcal F_0$-measurable $H$-valued random variables with joint law $\pi_0$, and let $W^Q$ be a generalized $Q$-Wiener process with respect to this filtration, independent of this pair. For $i=1,2$, let $u_i$ be the unique adapted mild solution of
\begin{equation*}
  u_i(t)
  =
  S(t)u_i^0
  +\int_0^t S(t-s)\,b_\mu^{\alpha_i}(s,u_i(s))\,\d s
  +\int_0^t S(t-s)\,\Sigma_\mu^{\alpha_i}(s,u_i(s))\,\d W^Q(s),
  \qquad t\in[0,T].
\end{equation*}
The law of a mild solution only depends on the joint law of its initial datum and its noise, because the solution is the limit of Picard iterates, which are measurable functionals of this pair (cf. proof of Lemma \ref{lem:admiss}). Since $(u_i^0,W^Q)$ has law $\bar\mu_{\alpha_i,0}\otimes\mathbb W^Q$, we have $\mathcal L(u_i)=\mu_{\alpha_i}$ on $\calX_T$ for $i = 1, 2$. Thus, $(u_1,u_2)$ is a coupling of $\mu_{\alpha_1}$ and $\mu_{\alpha_2}$ on $\mathcal X_T$, and by the minimality of the Wasserstein distance over couplings,
\begin{equation}
  W_{2,t}(\mu_{\alpha_1},\mu_{\alpha_2})^2
  \le
  \eval\|u_1-u_2\|_{*,t}^2,
  \qquad t\in[0,T].
  \label{eq:W2t-coupling-bound}
\end{equation}
Define $\Delta(t)\coloneqq u_1(t)-u_2(t)$, which, using the mild formulation, satisfies
\begin{equation}
\label{eq:Delta-mild-label}
  \Delta(t)
  =
  S(t)\Delta(0)
  +\int_0^t S(t-s)B(s)\,\d s
  +\int_0^t S(t-s)\Xi(s)\,\d W^Q(s),
\end{equation}
where $ B(s) \coloneqq b_\mu^{\alpha_1}(s,u_1(s))-b_\mu^{\alpha_2}(s,u_2(s))$ and $\Xi(s) \coloneqq \Sigma_\mu^{\alpha_1}(s,u_1(s))-\Sigma_\mu^{\alpha_2}(s,u_2(s))$. Further, we can rewrite the $\varepsilon$-coupling expression above as
\begin{equation}
  \eval\|\Delta(0)\|_H^2
  =
  \int_{H\times H}\|x-y\|_H^2\,\pi_0(\d x,\d y)
  \le
  W_2(\bar\mu_{\alpha_1,0},\bar\mu_{\alpha_2,0})^2+\varepsilon.
  \label{eq:initial-coupling-bound}
\end{equation}
\medskip\noindent \textbf{Step 2: Drift Term.} For $x\in H$ and $s\in[0,T]$, define
\begin{equation*}
  G_{x,s}(\beta)
  \coloneqq
  \int_H g(x,y)\,\mu_{\beta,s}(\d y),
  \qquad
  \beta\in I.
\end{equation*}
Then, $b_\mu^\alpha(s,x)=\int_I G_{x,s}(\beta)\,\eta^\alpha(\d\beta)$. With the triangle inequality,
\begin{equation*}
  \|B(s)\|_H \le \left\| \int_I \bigl(G_{u_1(s),s}(\beta)-G_{u_2(s),s}(\beta)\bigr)\,\eta^{\alpha_1}(\d\beta) \right\|_H + \left\| \int_I G_{u_2(s),s}(\beta)\,(\eta^{\alpha_1}-\eta^{\alpha_2})(\d\beta) \right\|_H.
\end{equation*}
By \nameref{H4}, $\|G_{x_1,s}(\beta)-G_{x_2,s}(\beta)\|_H \le L_g \|x_1-x_2\|_H$, hence, the first term can be bounded from above by
\begin{equation*}
  \left\|
    \int_I \bigl(G_{u_1(s),s}(\beta)-G_{u_2(s),s}(\beta)\bigr)\,\eta^{\alpha_1}(\d\beta)
  \right\|_H
  \le
  L_g m_\eta \|\Delta(s)\|_H.
\end{equation*}
The assumption \nameref{H9} comes in this second term. Since $d_{\mathrm{BL},I}$ is defined through real-valued test functions, whereas $G_{x,s}$ is $H$-valued, we use $\|v\|_H=\sup_{\|\xi\|_H\le1}\langle v,\xi\rangle_H$. Indeed, take some $\xi\in H$ with $\|\xi\|_H\le 1$ and consider
\begin{equation*}
  \varphi_{x,s,\xi}(\beta)
  \coloneqq
  \langle G_{x,s}(\beta),\xi\rangle_H
  =
  \int_H \langle g(x,y),\xi\rangle_H\,\mu_{\beta,s}(\d y).
\end{equation*}
By \nameref{H4}, we have $\|\varphi_{x,s,\xi}\|_\infty \le B_g.$ Moreover, the map $y\mapsto \langle g(x,y),\xi\rangle_H$ is bounded and Lipschitz on $H$ with
\begin{equation*}
  \Bigl\|\langle g(x,\cdot),\xi\rangle_H\Bigr\|_\infty \le B_g,
  \qquad
  \mathrm{Lip}\!\Bigl(\langle g(x,\cdot),\xi\rangle_H\Bigr)\le L_g.
\end{equation*}
Therefore, for $\beta_1,\beta_2\in I$, by Def. \ref{def:dBL-H} and Remark \ref{rmk:dBL-W2},
\begin{equation*}
  |\varphi_{x,s,\xi}(\beta_1)-\varphi_{x,s,\xi}(\beta_2)|
  \le
  C_g\,W_{2,s}(\mu_{\beta_1},\mu_{\beta_2})
  \le
  C_g\,D_s\,|\beta_1-\beta_2|,
\end{equation*}
with $C_g$ as defined at the beginning of the proof. Hence, combining the two estimates from above, $\|\varphi_{x,s,\xi}\|_{\mathrm{BL}(I)} \le B_g + C_g D_s.$ Taking the supremum over $\|\xi\|_H\le 1$ and then using \nameref{H9}, we conclude
\begin{equation*}
  \left\|
    \int_I G_{x,s}(\beta)\,(\eta^{\alpha_1}-\eta^{\alpha_2})(\d\beta)
  \right\|_H
  \le
  (B_g+C_gD_s)\,d_{\mathrm{BL},I}(\eta^{\alpha_1},\eta^{\alpha_2}) \le L_\eta(B_g+C_gD_s)\,\delta.
\end{equation*}
Combining the two estimates,
\begin{equation}
\label{eq:B-label-est}
  \|B(s)\|_H
  \le
  L_g m_\eta \|\Delta(s)\|_H
  +
  L_\eta(B_g+C_gD_s)\,\delta.
\end{equation}
\medskip\noindent \textbf{Step 3: Stochastic Term.} Define for $x\in H$ and $s\in[0,T]$
\begin{equation*}
  H_{x,s}(\beta)
  \coloneqq
  \int_H h(x,y)\,\mu_{\beta,s}(\d y)
  \in L_2^{0,Q},
  \qquad
  \beta\in I.
\end{equation*}
Then, $\Sigma_\mu^\alpha(s,x)=\int_I H_{x,s}(\beta)\,\hat\eta^\alpha(\d\beta).$ Since $L_2^{0,Q}$ is itself a separable Hilbert space (Def.~\ref{def:L02}), the argument of Step 2 applies, with $\xi$ replaced by an operator $\Psi\in L_2^{0,Q}$ of norm at most one and \nameref{H4} replaced by \nameref{H5}. We get
\begin{equation}
\label{eq:Xi-label-est}
  \|\Xi(s)\|_{L_2^{0,Q}}
  \le
  L_h m_{\hat\eta}\|\Delta(s)\|_H
  +
  L_{\hat\eta}(B_h+C_hD_s)\,\delta.
\end{equation}
\medskip\noindent \textbf{Step 4: Mild Estimate.} From \eqref{eq:Delta-mild-label}, for every $r\in[0,t]$,
\begin{equation*}
  \Delta(r)
  =
  S(r)\Delta(0)
  +
  \int_0^r S(r-s)B(s)\,\d s
  +
  \int_0^r S(r-s)\Xi(s)\,\d W^Q(s).
\end{equation*}
Taking the supremum over $r\in[0,t]$, using $\|S(r)\|_{\calS_\infty(H)}\le e^{\omega T}$, and $(a+b+c)^2\le 3a^2+3b^2+3c^2$, we get
\begin{align*}
  \|\Delta\|_{*,t}^2
  &\le 3 e^{2\omega T}\|\Delta(0)\|_H^2
  + 3 e^{2 \omega T}\left(\int_0^t \|B(s)\|_H\,\d s\right)^2 \\
  &\quad + 3\sup_{0\le r\le t} \left\| \int_0^r S(r-s)\Xi(s)\,\d W^Q(s) \right\|_H^2.
\end{align*}
By Cauchy--Schwarz,
\begin{equation*}
  \left(\int_0^t \|B(s)\|_H\,\d s\right)^2
  \le
  t\int_0^t \|B(s)\|_H^2\,\d s
  \le
  T\int_0^t \|B(s)\|_H^2\,\d s.
\end{equation*}
Moreover, by the stochastic-convolution maximal estimate \eqref{eq:stoch-conv-max} (here, the quasi-contractivity in \nameref{H3} is needed), using $t\le T$,
\begin{equation*}
  \mathbb E\Biggl[
    \sup_{0\le r\le t}
    \left\|
      \int_0^r S(r-s)\Xi(s)\,\d W^Q(s)
    \right\|_H^2
  \Biggr]
  \le
  4\, e^{2\omega T}
  \int_0^t \mathbb E\|\Xi(s)\|_{L_2^{0,Q}}^2\,\d s.
\end{equation*}
Hence, with $ C_1\coloneqq3 e^{2\omega T} (T \lor 4)$, we get
\begin{align}
  \mathbb E\|\Delta\|_{*,t}^2
  &\le
  C_1\,\mathbb E\|\Delta(0)\|_H^2
  +
  C_1\int_0^t \mathbb E\|B(s)\|_H^2\,\d s
  +
  C_1\int_0^t \mathbb E\|\Xi(s)\|_{L_2^{0,Q}}^2\,\d s.
  \label{eq:Delta-master-est}
\end{align}
Using \eqref{eq:B-label-est}, \eqref{eq:Xi-label-est}, and $(a+b)^2\le 2a^2+2b^2$, we see that we can bound the integrands of the last two integrals as
\begin{align*}
  \mathbb E\|B(s)\|_H^2
  &\le
  2L_g^2 m_\eta^2\,\mathbb E\|\Delta(s)\|_H^2
  +
  2L_\eta^2(B_g+C_gD_s)^2\,\delta^2,
  \\
  \mathbb E\|\Xi(s)\|_{L_2^{0,Q}}^2
  &\le
  2L_h^2 m_{\hat\eta}^2\,\mathbb E\|\Delta(s)\|_H^2
  +
  2L_{\hat\eta}^2(B_h+C_hD_s)^2\,\delta^2.
\end{align*}
Since $\|\Delta(s)\|_H^2\le \|\Delta\|_{*,s}^2$, it follows that
\begin{align*}
  \mathbb E\|\Delta\|_{*,t}^2
  &\le C_1\,\mathbb E\|\Delta(0)\|_H^2
  + C_2\int_0^t \mathbb E\|\Delta\|_{*,s}^2\,\d s \\
  &\quad + C_1\delta^2 \int_0^t \Bigl( 2L_\eta^2(B_g+C_gD_s)^2 + 2L_{\hat\eta}^2(B_h+C_hD_s)^2 \Bigr)\,\d s,
\end{align*}
where $C_2\coloneqq2C_1\bigl(L_g^2m_\eta^2+L_h^2m_{\hat\eta}^2\bigr)$. Now set $ C_*\coloneqq4\Bigl( L_\eta^2(B_g^2+C_g^2) + L_{\hat\eta}^2(B_h^2+C_h^2) \Bigr)$. By $(a+b)^2\le 2a^2+2b^2$,
\begin{align*}
2L_\eta^2
(B_g+C_gD_s)^2
&\le
4L_\eta^2
(B_g^2+C_g^2D_s^2),\\
2L_{\hat\eta}^2
(B_h+C_hD_s)^2
&\le
4L_{\hat\eta}^2
(B_h^2+C_h^2D_s^2),
\end{align*}
and by expanding the terms and using \(C_g^2+B_g^2D_s^2\ge 0\) and \(C_h^2+B_h^2D_s^2\ge 0\), respectively,
\begin{align*}
B_g^2+C_g^2D_s^2
&\le
(B_g^2+C_g^2)
(1+D_s^2),\\
B_h^2+C_h^2D_s^2
&\le
(B_h^2+C_h^2)
(1+D_s^2).
\end{align*}
Then, the last integrand can be bounded from above as
\begin{equation*}
  2L_\eta^2(B_g+C_gD_s)^2
  +
  2L_{\hat\eta}^2(B_h+C_hD_s)^2
  \le
  C_*(1+D_s^2).
\end{equation*}
Therefore,
\begin{equation*}
  \mathbb E\|\Delta\|_{*,t}^2
  \le
  C_1\,\mathbb E\|\Delta(0)\|_H^2
  +
  C_2\int_0^t \mathbb E\|\Delta\|_{*,s}^2\,\d s
  +
  C_1C_*\delta^2
  \left(
    t+\int_0^t D_s^2\,\d s
  \right).
\end{equation*}
Since $t\le T$, we can get an upper estimate for the last parenthesis above as
\begin{equation*}
  t+\int_0^t D_s^2\,\d s
  \le
  (T\vee 1)
  \left(
    1+\int_0^t D_s^2\,\d s
  \right),
\end{equation*}
so that by setting $C_3\coloneqq C_1C_*(T\vee 1)$, we have
\begin{equation}
\label{eq:Delta-final-est}
  \mathbb E\|\Delta\|_{*,t}^2
  \le
  C_1\,\mathbb E\|\Delta(0)\|_H^2
  +
  C_2\int_0^t \mathbb E\|\Delta\|_{*,s}^2\,\d s
  +
  C_3\,\delta^2
  \left(
    1+\int_0^t D_s^2\,\d s
  \right).
\end{equation}
\medskip\noindent \textbf{Step 5: Return to Wasserstein.} Applying Gr\"onwall's lemma to \eqref{eq:Delta-final-est} gives
\begin{equation*}
  \mathbb E\|\Delta\|_{*,t}^2
  \le
  \Bigl(
    C_1\,\mathbb E\|\Delta(0)\|_H^2
    +
    C_3\delta^2
    \bigl(1+\!\int_0^t D_s^2\,\d s\bigr)
  \Bigr)e^{C_2 t}.
\end{equation*}
Since $\mathcal L(u_i)=\mu_{\alpha_i}$, letting $\varepsilon\downarrow0$ and using \nameref{H9} to bound $W_2(\bar\mu_{\alpha_1,0},\bar\mu_{\alpha_2,0})^2\le L_0^2\delta^2$, we get
\begin{equation}
  W_{2,t}(\mu_{\alpha_1},\mu_{\alpha_2})^2
  \le
  \delta^2
  \Bigl[
    A_0 + A_1\!\int_0^t D_s^2\,\d s
  \Bigr],
  \qquad t\in[0,T],
  \label{eq:pairwise-Dt-bound}
\end{equation}
where $ A_0\coloneqq e^{C_2T}(C_1L_0^2+C_3)$ and $A_1\coloneqq e^{C_2T}C_3$. Dividing by $\delta^2$ and taking the supremum in $(\alpha_1,\alpha_2)$ for $\alpha_1 \neq \alpha_2$ gives
\begin{equation}
  D_t^2
  \le
  A_0 + A_1\!\int_0^t D_s^2\,\d s,
  \qquad t\in[0,T].
  \label{eq:Volterra-raw}
\end{equation}
\medskip\noindent \textbf{Step 6: Picard Bootstrap.} Observe that \eqref{eq:Volterra-raw} is vacuous if $\int_0^t D_s^2\,\d s=\infty$. We show this is not the case by going back to the Picard iterates (cf. proof of Proposition \ref{prop:exist-uniq}). Indeed, the continuity modulus $D_s$ on the right-hand side of \eqref{eq:pairwise-Dt-bound} is that of the family which has the coefficients $b_\mu^{\alpha}$ and $\Sigma_\mu^{\alpha}$, whereas the left-hand side is about the laws of the resulting solutions. Applied to one step of the iteration, the same calculations therefore bound the continuity modulus of $F(\nu)$ by that of $\nu$. Furthermore, we take some $\nu_0\in\widetilde{\calN}_\infty$ with $\alpha \mapsto (\nu_0)_\alpha$ constant (e.g.\ $(\nu_0)_\alpha=\delta_{\mathbf 0}$ for every $\alpha$). Let $F$ be as in Lemma \ref{lem:admiss} and
\begin{equation*}
  \mu^{(n)}\coloneqq F^n(\nu_0)\in\widetilde{\calN}_\infty,\qquad n\ge0.
\end{equation*}
Set
\begin{equation*}
  D^{(n)}_t
  \coloneqq
  \sup_{\alpha_1\neq\alpha_2}
  \frac{W_{2,t}(\mu^{(n)}_{\alpha_1},\mu^{(n)}_{\alpha_2})}{|\alpha_1-\alpha_2|}
  \in[0,\infty],
  \qquad t\in[0,T].
\end{equation*}
Since $\nu_0$ does not depend on $\alpha$, we have $D^{(0)}_t= 0$. Repeating the above steps with the Picard map $F$ evaluated at $\mu^{(n)}$ instead of at $\mu$, and with the solutions $(u_1,u_2)$ satisfying $\mathcal L(u_i)=F(\mu^{(n)})_{\alpha_i}=\mu^{(n+1)}_{\alpha_i}$, we get instead of \eqref{eq:pairwise-Dt-bound}\footnote{Note that \eqref{eq:pairwise-Dt-bound} is already acting on the fixed-point of $F$, whereas \eqref{eq:newpairwise-Dt-bound} is on the level of the iterates.}
\begin{equation}\label{eq:newpairwise-Dt-bound}  W_{2,t}\bigl(\mu^{(n+1)}_{\alpha_1},\mu^{(n+1)}_{\alpha_2}\bigr)^2
  \le
  \delta^2
  \Bigl[
    A_0 + A_1\!\int_0^t (D^{(n)}_s)^2\,\d s
  \Bigr].
\end{equation}
Note that the constants $A_0$ and $A_1$ are the same as those above, since they only depend on $T$ and the constants of \nameref{H3}--\nameref{H6}, \nameref{H7}, and \nameref{H9}, not on $n$. Similarly to above, dividing by $\delta^2$ and taking the supremum over $\alpha_1\neq\alpha_2$,
\begin{equation}
  (D^{(n+1)}_t)^2
  \le
  A_0 + A_1\!\int_0^t (D^{(n)}_s)^2\,\d s,
  \qquad n\ge0,\ t\in[0,T].
  \label{eq:picard-recursion}
\end{equation}
We now show by induction on $n$ that
\begin{equation}
  (D^{(n)}_t)^2 \le A_0\sum_{k=0}^{n-1}\frac{(A_1 t)^k}{k!},
  \qquad n\ge1,\ t\in[0,T].
  \label{eq:picard-induction}
\end{equation}
For $n=1$, from \eqref{eq:picard-recursion} and $D^{(0)}=0$ we get $(D^{(1)}_t)^2\le A_0$, which is \eqref{eq:picard-induction} with $n=1$. Assuming \eqref{eq:picard-induction} for $n$, we calculate
\begin{equation*}
  (D^{(n+1)}_t)^2
  \le
  A_0 + A_1\!\int_0^t A_0\sum_{k=0}^{n-1}\frac{(A_1 s)^k}{k!}\,\d s
  =
  A_0\Bigl(1+\sum_{k=0}^{n-1}\frac{(A_1 t)^{k+1}}{(k+1)!}\Bigr)
  =
  A_0\sum_{k=0}^{n}\frac{(A_1 t)^k}{k!},
\end{equation*}
which is \eqref{eq:picard-induction} with $n+1$. In particular, we can bound the right-hand side uniformly in $n$ by an exponential
\begin{equation}
  D^{(n)}_t
  \le
  \sqrt{A_0}\,e^{A_1 T/2}
  =:
  C_L,
  \qquad n\ge0,\ t\in[0,T].
  \label{eq:uniform-CL}
\end{equation}
Finally, as seen in the proof of Proposition \ref{prop:exist-uniq}, $\mu^{(n)}\to\mu$ in $\bigl(\widetilde{\calN}_\infty,W_{2,T}^{\widetilde{\calN}_\infty,\infty}\bigr)$ as $n\to\infty$. In particular, for every $\alpha\in I$ and every $t\in[0,T]$, $W_{2,t}(\mu^{(n)}_\alpha,\mu_\alpha)\le W_{2,T}(\mu^{(n)}_\alpha,\mu_\alpha)\to0$. By the inverse triangle inequality for pseudometrics,
\begin{equation*}
  \bigl|
    W_{2,t}(\mu^{(n)}_{\alpha_1},\mu^{(n)}_{\alpha_2})
    -
    W_{2,t}(\mu_{\alpha_1},\mu_{\alpha_2})
  \bigr|
  \le
  W_{2,t}(\mu^{(n)}_{\alpha_1},\mu_{\alpha_1})
  +
  W_{2,t}(\mu^{(n)}_{\alpha_2},\mu_{\alpha_2})
  \xrightarrow[n\to\infty]{}0,
\end{equation*}
so that $W_{2,t}(\mu^{(n)}_{\alpha_1},\mu^{(n)}_{\alpha_2})\to W_{2,t}(\mu_{\alpha_1},\mu_{\alpha_2})$ as $n \to \infty$. Combining this with \eqref{eq:uniform-CL}, which gives $W_{2,t}(\mu^{(n)}_{\alpha_1},\mu^{(n)}_{\alpha_2})\le C_L|\alpha_1-\alpha_2|$ for every $n$, we conclude that for any $t \in [0,T]$
\begin{equation*}
  W_{2,t}(\mu_{\alpha_1},\mu_{\alpha_2})
  \le
  C_L\,|\alpha_1-\alpha_2|,
  \qquad \alpha_1,\alpha_2\in I.\qedhere
\end{equation*}
\end{proof}
\end{subsection}

\begin{subsection}{Proof of the Coupling Estimate}\label{app:coupling}
    \begin{proof}{(Proposition \ref{prop:coupling})}
    Set $e_i(t)\coloneqq u_i^N(t)-\bar u_{i/N}(t)$. Subtracting the two mild formulations gives
\begin{equation*}\label{eq:coupling-diff-star}
  e_i(t)
  =
  S(t)\bigl(u_{i,0}^N-\bar u_{i/N,0}\bigr)
  +
  \int_0^t S(t-s)G_i(s)\,\d s
  +
  \int_0^t S(t-s)H_i(s)\,\d W^Q_{i/N}(s),
\end{equation*}
where
\begin{align*}
  G_i(s)
  &\coloneqq
  \frac1N\sum_{j=1}^N A_{ij}^N g\bigl(u_i^N(s),u_j^N(s)\bigr)
  -
  \int_I\! \int_H g\bigl(\bar u_{i/N}(s),y\bigr)\,
  \mu_{\beta,s}(\d y)\,\eta^{i/N}(\d\beta),\\
  H_i(s)
  &\coloneqq
  \frac1N\sum_{j=1}^N \hat A_{ij}^N h\bigl(u_i^N(s),u_j^N(s)\bigr)
  -
  \int_I\! \int_H h\bigl(\bar u_{i/N}(s),y\bigr)\,
  \mu_{\beta,s}(\d y)\,\hat\eta^{i/N}(\d\beta).
\end{align*}
\begin{lemma}
    \label{lemma:superbounds}
There exist constants $C_0,C_1,C_2<\infty$ independent of $N$ such that, for every $t\in[0,T]$,
\begin{equation}
  \begin{aligned}
  \frac1N\sum_{i=1}^N \eval\Bigl[\sup_{0\le r\le t}\norm{e_i(r)}_{H}^2\Bigr]
  &\le C_0 E_0^N + C_1\int_0^t \frac1N\sum_{i=1}^N \eval\norm{G_i(s)}_{H}^2\,\d s \\
  &\quad + C_2\int_0^t \frac1N\sum_{i=1}^N \eval\norm{H_i(s)}_{L_2^{0,Q}}^2\,\d s,
  \end{aligned}
  \label{eq:coupling-top-star}
\end{equation}
where
\begin{equation*}
  E_0^N
  \coloneqq
  \frac1N\sum_{i=1}^N \eval\norm{u_{i,0}^N-\bar u_{i/N,0}}_{H}^2.
\end{equation*}
\end{lemma}

\begin{proof}
    For each $i\in\{1,\dots,N\}$, set $\delta_i\coloneqq u_{i,0}^N-\bar u_{i/N,0}$ as the difference of the initial conditions, and define
\begin{equation*}
  D_i(r)\coloneqq\int_0^r S(r-s)G_i(s)\,\d s,
  \qquad
  M_i(r)\coloneqq\int_0^r S(r-s)H_i(s)\,\d W^Q_{i/N}(s),
  \qquad r\in[0,t].
\end{equation*}
Then, the difference in the mild representations can be written as $e_i(r)=S(r)\delta_i+D_i(r)+M_i(r)$ for $r \in [0,t]$. We first note that all terms are well-defined. Indeed, by the boundedness of $g$ and $h$ from \nameref{H4} and \nameref{H5}, the boundedness of the DGM fibers from \nameref{H6}, and \nameref{H2}, one has for every $s\in[0,T]$,
\begin{align*}
  \norm{G_i(s)}_H
  &\le
  \frac1N\sum_{j=1}^N |A_{ij}^N|\,\norm{g(u_i^N(s),u_j^N(s))}_H
  +
  \int_I\!\int_H \norm{g(\bar u_{i/N}(s),y)}_H\,\mu_{\beta,s}(\d y)\,\eta^{i/N}(\d\beta) \\
  &\le
  B_g \frac1N\sum_{j=1}^N |A_{ij}^N| + B_g m_\eta \\
  &\le
  B_g \Bigl(\frac1N\sum_{j=1}^N (A_{ij}^N)^2\Bigr)^{1/2} + B_g m_\eta
  \le
  B_g\alpha_A^{1/2}+B_gm_\eta,
\end{align*}
and similarly $ \norm{H_i(s)}_{L_2^{0,Q}} \leq B_h\hat\alpha_A^{1/2}+B_hm_{\hat\eta}$. We estimate the three terms in the decomposition of $e_i$.

\medskip \noindent \textbf{Step 1: Initial Condition.} For every $r\in[0,t]$, we have $\norm{S(r)\delta_i}_H \le e^{\omega T} \norm{\delta_i}_H$, hence, $\sup_{0\le r\le t}\norm{S(r)\delta_i}_H^2 \le  e^{2\omega T}\norm{\delta_i}_H^2$. Taking expectations gives
\begin{equation}\label{eq:init-est-coupling}
  \eval\Bigl[\sup_{0\le r\le t}\norm{S(r)\delta_i}_H^2\Bigr]
  \le
   e^{2\omega T} \eval\norm{\delta_i}_H^2.
\end{equation}
\medskip \noindent \textbf{Step 2: Drift Term.} For every $r\in[0,t]$,
\begin{align*}
  \norm{D_i(r)}_H
  &=
  \Bigl\|
    \int_0^r S(r-s)G_i(s)\,\d s
  \Bigr\|_H \\
  &\le
  \int_0^r \norm{S(r-s)}_{\mathcal S_{\infty}(H)}\,\norm{G_i(s)}_H\,\d s \\
  &\le
  e^{\omega T}\int_0^r \norm{G_i(s)}_H\,\d s.
\end{align*}
Therefore, taking the supremum on both sides yields
\begin{equation*}
\sup_{0\le r\le t}\norm{D_i(r)}_H \le e^{\omega T}\int_0^t \norm{G_i(s)}_H\,\d s.
\end{equation*}
Squaring and applying Cauchy--Schwarz in time,
\begin{equation*}
  \sup_{0\le r\le t}\norm{D_i(r)}_H^2
  \le
   e^{2\omega T}\Bigl(\int_0^t \norm{G_i(s)}_H\,\d s\Bigr)^2
  \le
   e^{2\omega T}\,t\int_0^t \norm{G_i(s)}_H^2\,\d s.
\end{equation*}
Taking expectations and using Fubini,
\begin{equation}\label{eq:driftconv-est-coupling}
  \eval\Bigl[\sup_{0\le r\le t}\norm{D_i(r)}_H^2\Bigr]
  \le
   e^{2\omega T}\,t\int_0^t \eval\norm{G_i(s)}_H^2\,\d s.
\end{equation}
\medskip \noindent \textbf{Step 3: Stochastic Term.} By the stochastic-convolution maximal estimate \eqref{eq:stoch-conv-max}, using $t\le T$,
\begin{equation}\label{eq:stochconv-est-coupling}
  \eval\Bigl[\sup_{0\le r\le t}\norm{M_i(r)}_H^2\Bigr]
  \le
  4  e^{2 \omega T} \int_0^t \eval\norm{H_i(s)}_{L_2^{0,Q}}^2\,\d s.
\end{equation}
\medskip \noindent \textbf{Step 4: Combine.} By $(a+b+c)^2\le 3a^2+3b^2+3c^2$,
\begin{equation*}
  \sup_{0\le r\le t}\norm{e_i(r)}_H^2
  \le
  3\sup_{0\le r\le t}\norm{S(r)\delta_i}_H^2
  +
  3\sup_{0\le r\le t}\norm{D_i(r)}_H^2
  +
  3\sup_{0\le r\le t}\norm{M_i(r)}_H^2.
\end{equation*}
Taking expectations and using \eqref{eq:init-est-coupling}, \eqref{eq:driftconv-est-coupling}, and \eqref{eq:stochconv-est-coupling}, we get
\begin{align*}
  \eval\Bigl[\sup_{0\le r\le t}\norm{e_i(r)}_H^2\Bigr]
  &\le
  3 e^{2\omega T}\,\eval\norm{\delta_i}_H^2 \\
  &\quad +
  3 e^{2\omega T}\,t\int_0^t \eval\norm{G_i(s)}_H^2\,\d s \\
  &\quad +
  12  e^{2 \omega T}\int_0^t \eval\norm{H_i(s)}_{L_2^{0,Q}}^2\,\d s.
\end{align*}
Averaging over $i=1,\dots,N$ and using $t \leq T$,
\begin{align*}
  \frac1N\sum_{i=1}^N \eval\Bigl[\sup_{0\le r\le t}\norm{e_i(r)}_H^2\Bigr]
  &\le
  3 e^{2\omega T}\,
  \frac1N\sum_{i=1}^N \eval\norm{u_{i,0}^N-\bar u_{i/N,0}}_H^2 \\
  &\quad
  +
  3 e^{2\omega T}\,T
  \int_0^t \frac1N\sum_{i=1}^N \eval\norm{G_i(s)}_H^2\,\d s \\
  &\quad +
  12  e^{2 \omega T}
  \int_0^t \frac1N\sum_{i=1}^N \eval\norm{H_i(s)}_{L_2^{0,Q}}^2\,\d s.\qedhere
\end{align*}
\end{proof}
We return to the proof of Proposition~\ref{prop:coupling}. By \nameref{H8}, $E_0^N\to0$, so that it remains to estimate the two integrals in \eqref{eq:coupling-top-star}. We decompose
\begin{equation*}
  G_i=E_{g1,i}+E_{g2,i}+E_{g3,i},
  \qquad
  H_i=E_{h1,i}+E_{h2,i}+E_{h3,i},
\end{equation*}
with
\begin{align*}
  E_{g1,i}(s)
  &\coloneqq
  \frac1N\sum_{j=1}^N A_{ij}^N
  \Bigl[
    g\bigl(u_i^N(s),u_j^N(s)\bigr)
    -
   g\bigl(\bar u_{i/N}(s),\bar u_{j/N}(s)\bigr)
  \Bigr],\\
  E_{g2,i}(s)
  &\coloneqq
  \frac1N\sum_{j=1}^N A_{ij}^N
  \Bigl[
       g\bigl(\bar u_{i/N}(s),\bar u_{j/N}(s)\bigr)
    -
    K_{i,s}^g(j/N)
  \Bigr],\\
  E_{g3,i}(s)
  &\coloneqq
  \frac1N\sum_{j=1}^N A_{ij}^N K_{i,s}^g(j/N)
  -
  \int_I K_{i,s}^g(\beta)\,\eta^{i/N}(\d\beta),
\end{align*}
where
\begin{equation*}
  K_{i,s}^g(\beta)
  \coloneqq
  \int_H g\bigl(\bar u_{i/N}(s),y\bigr)\,\mu_{\beta,s}(\d y) \in H.
\end{equation*}
The expression $K_{i,s}^g(\beta)$ is the mean interaction felt by the independent process at the label $i/N$ from an independent particle at the label $\beta$. Moreover, $E_{g1,i}$ is the error made by replacing the particles by the independent process inside the interaction, $E_{g2,i}$ is the error made by replacing the average over the independent processes by an integral against their laws, and $E_{g3,i}$ is the error made by replacing the finite graph by its limit.

The terms $E_{h1,i},E_{h2,i},E_{h3,i}$ are defined analogously with $h$.

\medskip\noindent \textbf{Step 1: Lipschitz Terms.} Using the Lipschitz property \nameref{H4} of $g$ and Cauchy--Schwarz,
\begin{align*}
  \norm{E_{g1,i}(s)}_{H}^2
  &\le
  \Bigl(\frac1N\sum_{j=1}^N (A_{ij}^N)^2\Bigr)
  \Bigl(
    \frac1N\sum_{j=1}^N
    L_g^2\bigl(\norm{e_i(s)}_{H}+\norm{e_j(s)}_{H}\bigr)^2
  \Bigr)\\
  &\le
  2L_g^2 \alpha_A
  \left(
    \norm{e_i(s)}_{H}^2
    +
    \frac1N\sum_{j=1}^N \norm{e_j(s)}_{H}^2
  \right).
\end{align*}
Averaging in $i$ gives
\begin{equation*}
  \frac1N\sum_{i=1}^N \eval\norm{E_{g1,i}(s)}_{H}^2
  \le
  4L_g^2\alpha_A\cdot
  \frac1N\sum_{i=1}^N \eval\norm{e_i(s)}_{H}^2.
\end{equation*}
Similarly, but with \nameref{H5},
\begin{equation*}
  \frac1N\sum_{i=1}^N \eval\norm{E_{h1,i}(s)}_{L_2^{0,Q}}^2
  \le
  4L_h^2\hat\alpha_A\cdot
  \frac1N\sum_{i=1}^N \eval\norm{e_i(s)}_{H}^2.
\end{equation*}
\medskip\noindent \textbf{Step 2: Sampling Terms.} We write $Z_{ij}(s)\coloneqq A_{ij}^N( g(\bar u_{i/N}(s),\bar u_{j/N}(s)) - K_{i,s}^g(j/N) )$. If \(j\neq i\), then, \(\bar u_{j/N}(s)\) is independent of \(\bar u_{i/N}(s)\) (cf. Remark \ref{rmk:standing-version}) and has law \(\mu_{j/N,s}\), so,
\begin{equation*}
\mathbb E\!\left[g(\bar u_{i/N}(s),\bar u_{j/N}(s)) \mid \bar u_{i/N}(s)\right]
=
K_{i,s}^g(j/N),
\end{equation*}
in other words, for $i \neq j$, we have $\mathbb E\!\left[ Z_{ij}(s)\mid \bar u_{i/N}(s)\right]=0$ and the family \(\{Z_{ij}(s)\}_{j\neq i}\) is conditionally independent given \(\bar u_{i/N}(s)\). Moreover, $Z_{ii}(s)$ is measurable with respect to $\bar u_{i/N}(s)$, so its cross terms with $Z_{ij}(s)$ for $j\neq i$ also have conditional expectation zero. Thus, thanks to \nameref{H7}(d), all cross terms vanish when expanding the expected square of $E_{g2,i}(s)$. By \nameref{H4}, $\|Z_{ij}(s)\|_H\le 2B_g|A_{ij}^N|$ for every $j$, including $j=i$. Together with \nameref{H2}, this gives
\begin{equation*}
  \mathbb E\|E_{g2,i}(s)\|_H^2
  =
  \frac1{N^2}\sum_{j=1}^N\mathbb E\|Z_{ij}(s)\|_H^2
  \le
  \frac{4B_g^2}{N^2}\sum_{j=1}^N (A_{ij}^N)^2
  \le
  \frac{4B_g^2\alpha_A}{N}.
\end{equation*}
This is a law of large numbers for independent but not identically distributed summands. Furthermore, note taht the row-wise $\ell^2$ bound in \nameref{H2} is what makes the variance of order $1/N$.

Averaging over \(i\) yields
\begin{equation*}
\frac1N\sum_{i=1}^N \mathbb E \|E_{g2,i}(s)\|_H^2 \le \frac{4B_g^2\alpha_A}{N}.
\end{equation*}
Similarly, but now instead with \nameref{H5}, we get
\begin{equation*}
\frac1N\sum_{i=1}^N \mathbb E \|E_{h2,i}(s)\|_{L^{0, Q}_2}^2 \le \frac{4B_h^2\hat{\alpha}_A}{N}.
\end{equation*}
\medskip\noindent \textbf{Step 3: DGM Approximation Terms.} By boundedness \nameref{H4} of $g$,
\begin{equation}\label{eq:DGMapp1}
    \sup_{\beta\in I}\norm{K_{i,s}^g(\beta)}_{H}\le B_g.
\end{equation}
Moreover, for $\beta_1,\beta_2\in I$ we get using the definition of Hilbert space norms through dual action, the bounds discussed in Remark \ref{rmk:dBL-W2}, and the label regularity theorem (Theorem \ref{prop:label-regularity})
\begin{align}\label{align:help}
  \norm{K_{i,s}^g(\beta_1)-K_{i,s}^g(\beta_2)}_{H}
  &=
  \sup_{\norm{\xi}_{H}\le1}
  \left|
    \int_H \sp{g(\bar u_{i/N}(s),y)}{\xi}_H\,
    (\mu_{\beta_1,s}-\mu_{\beta_2,s})(\d y)
  \right|\nonumber\\
  &\le
  C_g\,d_{\text{BL}}(\mu_{\beta_1,s},\mu_{\beta_2,s})\nonumber\\
  &\le
  C_g\,W_2(\mu_{\beta_1,s},\mu_{\beta_2,s})\nonumber\\
  &\le
  C_g\,W_{2,T}(\mu_{\beta_1},\mu_{\beta_2})\nonumber\\
  &\le
  C_g C_L\,|\beta_1-\beta_2|.
\end{align}
Thus, for every $\xi\in H$ with $\norm{\xi}_{H}\le1$, the mapping $ \beta\mapsto \sp{K_{i,s}^g(\beta)}{\xi}_H$ belongs to $\text{BL}(I)$ with
\begin{equation}\label{eq:helpyhelp}
    \norm{\sp{K_{i,s}^g(\cdot)}{\xi}_H}_{\infty} \stackrel{\eqref{eq:DGMapp1}}{\leq } B_g,
  \qquad
  \text{Lip}\!\left(\sp{K_{i,s}^g(\cdot)}{\xi}_H\right)\stackrel{\eqref{align:help}}{\leq} C_g C_L.
\end{equation}
For \(i \in \set{1,\dots,N}\), since \(i/N\in I_i^N\), Def. \ref{def:DGM} gives $ \eta_{A^N}^{\,i/N} = \frac1N\sum_{j=1}^N A_{ij}^N\,\delta_{j/N}$. Hence, the discrete term can be rewritten as an integral with respect to this DGM,
\begin{equation*}
  \frac1N\sum_{j=1}^N A_{ij}^N K_{i,s}^g(j/N)
  =
  \int_I K_{i,s}^g(\beta)\,\eta_{A^N}^{\,i/N}(\d\beta),
\end{equation*}
so that we can write the DGM approximation term in one integral using linearity of measures
\begin{equation*}
  E_{g3,i}(s)
  =
  \int_I K_{i,s}^g(\beta)\,
  \bigl(\eta_{A^N}^{\,i/N}-\eta^{i/N}\bigr)(\d\beta).
\end{equation*}
By \eqref{eq:helpyhelp}, Def. \ref{def:DGMmetric}, and the integral representation above, we have $ \left| \sp{E_{g3,i}(s)}{\xi}_H \right| \leq \bigl(B_g+C_gC_L\bigr)\,d_\infty(\eta_{A^N},\eta)$. Taking the supremum over all \(\xi\in H\) in the unit ball, we get
\begin{equation*}
  \|E_{g3,i}(s)\|_H
  \le
  \bigl(B_g+C_gC_L\bigr)\,d_\infty(\eta_{A^N},\eta).
\end{equation*}
Similarly,
\begin{equation*}
  \norm{E_{h3,i}(s)}_{L_2^{0,Q}}
  \le
  (B_h+C_hC_L)\,d_\infty(\eta_{\hat A^N},\hat\eta).
\end{equation*}
\medskip\noindent\begin{minipage}{\linewidth}
\noindent\textbf{Step 4: Combine.} Finally, plugging the above three steps into \eqref{eq:coupling-top-star}, and using $ \norm{e_i(s)}_{H}^2 \le \sup_{0\le q\le s}\norm{e_i(q)}_{H}^2$, we get constants $\widetilde C_1,\widetilde C_2<\infty$ independent of $N$ such that
\begin{align*}
  \frac1N\sum_{i=1}^N
  \eval\Bigl[\sup_{0\le r\le t}\norm{e_i(r)}_{H}^2\Bigr]
  &\le
  \widetilde C_1\int_0^t
  \frac1N\sum_{i=1}^N
  \eval\Bigl[\sup_{0\le q\le s}\norm{e_i(q)}_{H}^2\Bigr]\,\d s\\
  &\quad
  +
  \widetilde C_2
  \Biggl(
    E_0^N
    +\frac1N
    +d_\infty(\eta_{A^N},\eta)^2
    +d_\infty(\eta_{\hat A^N},\hat\eta)^2
  \Biggr).
\end{align*}
\end{minipage}\par
\noindent Applying Gr\"onwall's lemma and then taking $t = T$ gives
\begin{equation*}
  \frac1N\sum_{i=1}^N \eval\norm{u_i^N-\bar u_{i/N}}_{*,T}^2
  \le
  \widetilde C_2 e^{\widetilde C_1T}
  \Biggl(
    E_0^N
    +\frac1N
    +d_\infty(\eta_{A^N},\eta)^2
    +d_\infty(\eta_{\hat A^N},\hat\eta)^2
  \Biggr).
\end{equation*}
The constant outside the parenthesis is finite, the first term inside the parenthesis goes to zero by \nameref{H8}, the second one is $1/N\to0$, and the third and fourth ones go to zero by the assumptions in the proposition.
\end{proof}
\end{subsection}

\begin{subsection}{Proof of the Mean-Field Theorems}\label{subsec:proof-main}
We prove the weighted result and recover the unweighted theorem by taking $\varphi\equiv1$, so that the coupling, fluctuation, and quadrature argument is needed only once. The first one compares the particles with the independent processes at their labels and is bounded by Proposition~\ref{prop:coupling}. The second one is the fluctuation of an average of independent paths around its mean. The third is the error of a Riemann sum for the function $\alpha\mapsto\varphi(\alpha)\int_{\mathcal X_T}\Phi\,\d\mu_\alpha$ on the grid of labels $i/N$.

\begin{proof}{(Theorems \ref{thm:mfl} and \ref{thm:weighted-mfl})}
Let $\varphi\in C(I)$ be real-valued and let $\Phi\colon\mathcal X_T\to\R$ be bounded and Lipschitz. Set
\begin{equation*}
  f_\Phi(\alpha)\coloneqq\int_{\mathcal X_T}\Phi(x)\,\mu_\alpha(\d x).
\end{equation*}
Adding and subtracting the weighted average of $\Phi$ evaluated at the comparison paths $\bar u_{i/N}$ of Proposition \ref{prop:coupling} and its expectation gives
\begin{equation*}
  \left|\int\Phi\,d\widehat\mu_\varphi^N
             -\int\Phi\,d\bar\mu_\varphi\right|
  \le R_1^N+R_2^N+R_3^N,
\end{equation*}
where
\begin{align*}
  R_1^N&\coloneqq\frac1N\sum_{i=1}^N|\varphi(i/N)|
    \left|\Phi(u_i^N)-\Phi(\bar u_{i/N})\right|,\\
  R_2^N&\coloneqq\left|\frac1N\sum_{i=1}^N\varphi(i/N)
    \bigl(\Phi(\bar u_{i/N})-f_\Phi(i/N)\bigr)\right|,\\
  R_3^N&\coloneqq\left|\frac1N\sum_{i=1}^N\varphi(i/N)f_\Phi(i/N)
    -\int_I\varphi(\alpha)f_\Phi(\alpha)\,d\alpha\right|.
\end{align*}
Here, the arguments of $\Phi$ are the full paths. All three terms are integrable because $\varphi$ and $\Phi$ are bounded.

\medskip\noindent\textbf{First Term: Coupling.} Set $M_\varphi\coloneqq\norm{\varphi}_\infty$, $L_\Phi\coloneqq\operatorname{Lip}(\Phi)$, and
\begin{equation*}
  \varepsilon_N\coloneqq\frac1N\sum_{i=1}^N
     \eval\norm{u_i^N-\bar u_{i/N}}_{*,T}^2.
\end{equation*}
The Lipschitz property of $\Phi$ and Cauchy--Schwarz give
\begin{equation*}
  \eval R_1^N
  \le\frac{M_\varphi L_\Phi}{N}\sum_{i=1}^N
       \eval\norm{u_i^N-\bar u_{i/N}}_{*,T}
  \le M_\varphi L_\Phi\sqrt{\varepsilon_N}.
\end{equation*}
By Proposition \ref{prop:coupling}, $\varepsilon_N\to0$.

\medskip\noindent\textbf{Second Term: Independent Fluctuation.} Set $M_\Phi\coloneqq\norm{\Phi}_\infty$. The comparison paths are independent (cf. Remark \ref{rmk:standing-version}), so the summands inside the absolute value defining $R_2^N$ are independent and centered. Hence,
\begin{equation*}
  \eval\bigl[(R_2^N)^2\bigr]
  =\frac1{N^2}\sum_{i=1}^N\varphi(i/N)^2
       \operatorname{Var}\!\left(\Phi(\bar u_{i/N})\right)
  \le\frac{M_\varphi^2M_\Phi^2}{N},
\end{equation*}
and therefore $\eval R_2^N\le M_\varphi M_\Phi/\sqrt N$.

\medskip\noindent\textbf{Third Term: Weighted Riemann Sum.} Let $C_L$ be the constant from Theorem \ref{prop:label-regularity}. That theorem and the coupling definition of $W_{2,T}$ imply
\begin{equation*}
  |f_\Phi(\alpha)-f_\Phi(\beta)|
  \le L_\Phi W_{2,T}(\mu_\alpha,\mu_\beta)
  \le L_\Phi C_L|\alpha-\beta|,
  \qquad \alpha,\beta\in I.
\end{equation*}
Also, $\norm{f_\Phi}_\infty\le M_\Phi$. For $\alpha\in((i-1)/N,i/N]$,
\begin{align*}
  |\varphi(i/N)f_\Phi(i/N)-\varphi(\alpha)f_\Phi(\alpha)|
  &\le M_\Phi|\varphi(i/N)-\varphi(\alpha)|\\
  &\quad+M_\varphi L_\Phi C_L|i/N-\alpha|.
\end{align*}
Define the modulus of continuity of $\varphi$ by
\begin{equation*}
  \omega_\varphi(r)\coloneqq
  \sup_{\substack{\alpha,\beta\in I\\|\alpha-\beta|\le r}}
  |\varphi(\alpha)-\varphi(\beta)|.
\end{equation*}
Integrating over the cells and summing gives
\begin{equation*}
  R_3^N\le M_\Phi\omega_\varphi(1/N)
             +\frac{M_\varphi L_\Phi C_L}{2N}.
\end{equation*}
Combining the three estimates gives
\begin{equation}\label{eq:weighted-mfl-bound}
\begin{aligned}
  \eval\left|\int\Phi\,\d\widehat\mu_\varphi^N
                   -\int\Phi\,\d\bar\mu_\varphi\right|
  \le{}&M_\varphi L_\Phi\sqrt{\varepsilon_N}
       +\frac{M_\varphi M_\Phi}{\sqrt N}\\
       &+M_\Phi\omega_\varphi(1/N)
       +\frac{M_\varphi L_\Phi C_L}{2N}.
\end{aligned}
\end{equation}
Every term tends to zero, since $\varphi$ is uniformly continuous on $I$. The scalar error therefore converges to zero in $L^1$ and, by Markov's inequality, in probability. Note that from this bound, we see how each assumption come into play: the initial coupling and the graph convergence in $\varepsilon_N$, the independence on the grid in the term of order $N^{-1/2}$, the continuity of the weight in the modulus $\omega_\varphi(1/N)$, and the initial label regularity in the last term. This proves Theorem \ref{thm:weighted-mfl}. Choosing $\varphi\equiv1$ proves Theorem \ref{thm:mfl}.
\end{proof}

\begin{proof}{(Corollary \ref{cor:fixed-time})}
Let $t\in[0,T]$ and let $\varphi\colon H\to\R$ be bounded and Lipschitz. Define $x \mapsto \Phi_t(x)\coloneqq\varphi\bigl(x(t)\bigr)$ on $\calX_T$. Then, $|\Phi_t(x)| = \bigl|\varphi(x(t))\bigr| \le \|\varphi\|_{\infty}$ and
\begin{equation*}
  |\Phi_t(x)-\Phi_t(y)|
  \le
  \text{Lip}(\varphi)\,\norm{x(t)-y(t)}_{H}
  \le
  \text{Lip}(\varphi)\,\norm{x-y}_{*,T},
\end{equation*}
so, $\Phi_t$ is bounded and Lipschitz on $\mathcal X_T$. Applying Theorem \ref{thm:mfl} to $\Phi_t$ gives
\begin{equation*}
  \int_H \varphi(z)\,\widehat\mu_t^N(\d z)
  =
  \int_{\mathcal X_T}\Phi_t(x)\,\widehat\mu^N(\d x)
  \xrightarrow{\;\P\;}
  \int_{\mathcal X_T}\Phi_t(x)\,\bar\mu(\d x)
  =
  \int_H \varphi(z)\,\bar\mu_t(\d z).
\end{equation*}
Hence, $\widehat\mu_t^N$ converges weakly in probability to $\bar\mu_t$.
\end{proof}

\begin{proof}{(Theorem \ref{cor:single-label})}
We derive (i) using the Kantorovich duality. For (ii), we repeat the coupling and fluctuation estimates from the proof of Theorem~\ref{thm:weighted-mfl} with two changes. First, we use that only the particles with labels in the window contribute, so that the height of $\varphi_\varepsilon$ enters through its square root. Second, we compare with $\mu_{\alpha_0}$ directly instead of with $\bar\mu_{\varphi_\varepsilon}$, since every label in the window is at distance at most $\varepsilon$ from $\alpha_0$, and no Riemann sum for the laws is needed.

\medskip\noindent\textbf{Part (i): Convexity.} Since $\varphi_\varepsilon\ge0$ has integral one, $\bar\mu_{\varphi_\varepsilon}$ is a probability measure on $\mathcal X_T$, and by Def.~\ref{def:Ninfty},
\begin{equation*}
  \int_{\mathcal X_T}\norm{x}_{*,T}^2\,\bar\mu_{\varphi_\varepsilon}(\d x)
  =\int_I\varphi_\varepsilon(\alpha)\int_{\mathcal X_T}\norm{x}_{*,T}^2\,\mu_\alpha(\d x)\,\d\alpha
  \le\sup_{\alpha\in I}\int_{\mathcal X_T}\norm{x}_{*,T}^2\,\mu_\alpha(\d x)<\infty,
\end{equation*}
so that $\bar\mu_{\varphi_\varepsilon}\in\calP_2(\mathcal X_T)$. Let $\zeta,\chi\colon\mathcal X_T\to\R$ be bounded and continuous with $\zeta(x)+\chi(y)\le\norm{x-y}_{*,T}^2$ for all $x,y\in\mathcal X_T$. Integrating this inequality against an arbitrary coupling of $\mu_\alpha$ and $\mu_{\alpha_0}$ and taking the infimum over all couplings, we get, for every $\alpha\in I$,
\begin{equation*}
  \int_{\mathcal X_T}\zeta(x)\,\mu_\alpha(\d x)
  +\int_{\mathcal X_T}\chi(y)\,\mu_{\alpha_0}(\d y)
  \le W_{2,T}(\mu_\alpha,\mu_{\alpha_0})^2.
\end{equation*}
By the label regularity theorem (Theorem~\ref{prop:label-regularity}), the right-hand side is continuous in $\alpha$. Multiplying by $\varphi_\varepsilon(\alpha)$ and integrating over $I$ gives
\begin{equation*}
  \int_{\mathcal X_T}\zeta(x)\,\bar\mu_{\varphi_\varepsilon}(\d x)
  +\int_{\mathcal X_T}\chi(y)\,\mu_{\alpha_0}(\d y)
  \le\int_I\varphi_\varepsilon(\alpha)\,W_{2,T}(\mu_\alpha,\mu_{\alpha_0})^2\,\d\alpha.
\end{equation*}
Since $\mathcal X_T$ is Polish, the supremum of the left-hand side over all such pairs $(\zeta,\chi)$ is $W_{2,T}(\bar\mu_{\varphi_\varepsilon},\mu_{\alpha_0})^2$ by the Kantorovich duality (cf.\ \cite{villani2009optimal}, Theorem 5.10 (i)). This is the first inequality in \eqref{eq:single-label-W2}. The second one follows from Theorem~\ref{prop:label-regularity}, since $|\alpha-\alpha_0|\le\varepsilon$ on the support of $\varphi_\varepsilon$.

\medskip\noindent\textbf{Part (ii): Decomposition.} Let $N\varepsilon\ge1$, and let $\Phi$, $M_\Phi=\norm{\Phi}_\infty$, $L_\Phi=\operatorname{Lip}(\Phi)$, and $f_\Phi$ be as in the proof of Theorem~\ref{thm:weighted-mfl}. Denote by
\begin{equation*}
  m_N\coloneqq\widehat\mu^N_{\varphi_\varepsilon}(\mathcal X_T)=\frac1N\sum_{i=1}^N\varphi_\varepsilon(i/N)
\end{equation*}
the total mass of the weighted empirical measure, which is deterministic but in general different from one. Adding and subtracting the corresponding terms, we get
\begin{equation*}
  \int_{\mathcal X_T}\Phi(x)\,\widehat\mu^N_{\varphi_\varepsilon}(\d x)
  -\int_{\mathcal X_T}\Phi(x)\,\mu_{\alpha_0}(\d x)
  =V_1^N+V_2^N+V_3^N+V_4^N,
\end{equation*}
where
\begin{align*}
  V_1^N&\coloneqq\frac1N\sum_{i=1}^N\varphi_\varepsilon(i/N)
    \bigl(\Phi(u_i^N)-\Phi(\bar u_{i/N})\bigr),\\
  V_2^N&\coloneqq\frac1N\sum_{i=1}^N\varphi_\varepsilon(i/N)
    \bigl(\Phi(\bar u_{i/N})-f_\Phi(i/N)\bigr),\\
  V_3^N&\coloneqq\frac1N\sum_{i=1}^N\varphi_\varepsilon(i/N)
    \bigl(f_\Phi(i/N)-f_\Phi(\alpha_0)\bigr),\\
  V_4^N&\coloneqq(m_N-1)\,f_\Phi(\alpha_0).
\end{align*}
We first count the particles in the window. The labels $i/N$ with $|i/N-\alpha_0|\le\varepsilon$ correspond to integers in an interval of length $2N\varepsilon$, so that there are at most $2N\varepsilon+1\le3N\varepsilon$ of them. With $\norm{\varphi_\varepsilon}_\infty\le K/\varepsilon$, we get
\begin{equation}\label{eq:window-weights}
  m_N\le3K,
  \qquad
  \frac1N\sum_{i=1}^N\varphi_\varepsilon(i/N)^2
  \le\norm{\varphi_\varepsilon}_\infty\,m_N
  \le\frac{3K^2}{\varepsilon}.
\end{equation}
\medskip\noindent\textbf{Coupling and Fluctuation.} Let $C'$ be the constant of Proposition~\ref{prop:coupling}, so that
\begin{equation*}
  \frac1N\sum_{i=1}^N\eval\norm{u_i^N-\bar u_{i/N}}_{*,T}^2\le C'\theta_N.
\end{equation*}
The Lipschitz property of $\Phi$, Cauchy--Schwarz, and \eqref{eq:window-weights} give
\begin{equation*}
  \eval|V_1^N|
  \le L_\Phi\left(\frac1N\sum_{i=1}^N\varphi_\varepsilon(i/N)^2\right)^{1/2}
  \left(\frac1N\sum_{i=1}^N\eval\norm{u_i^N-\bar u_{i/N}}_{*,T}^2\right)^{1/2}
  \le L_\Phi K\sqrt{3C'}\,\sqrt{\frac{\theta_N}{\varepsilon}}.
\end{equation*}
The summands of $V_2^N$ are independent and centered (cf.\ Remark~\ref{rmk:standing-version}), and their variances are at most $\varphi_\varepsilon(i/N)^2M_\Phi^2$. Hence, by \eqref{eq:window-weights} and $1/N\le\theta_N$,
\begin{equation*}
  \eval|V_2^N|
  \le\left(\frac1{N^2}\sum_{i=1}^N\varphi_\varepsilon(i/N)^2
    \operatorname{Var}\bigl(\Phi(\bar u_{i/N})\bigr)\right)^{1/2}
  \le M_\Phi\sqrt{\frac{3K^2}{N\varepsilon}}
  \le M_\Phi K\sqrt3\,\sqrt{\frac{\theta_N}{\varepsilon}}.
\end{equation*}
\medskip\noindent\textbf{Window and Total Mass.} If $\varphi_\varepsilon(i/N)\ne0$, then, $|i/N-\alpha_0|\le\varepsilon$. By Theorem~\ref{prop:label-regularity}, $|f_\Phi(\alpha)-f_\Phi(\beta)|\le L_\Phi C_L|\alpha-\beta|$ for all $\alpha,\beta\in I$, so that
\begin{equation*}
  |V_3^N|\le m_N\,L_\Phi C_L\,\varepsilon\le3K L_\Phi C_L\,\varepsilon.
\end{equation*}
For $V_4^N$, we compare the sum $m_N$ with the integral $\int_I\varphi_\varepsilon(\alpha)\,\d\alpha=1$ on the cells $I_i^N$ of Def.~\ref{def:DGM}. The difference $|\varphi_\varepsilon(i/N)-\varphi_\varepsilon(\alpha)|$ for $\alpha\in I_i^N$ is at most $\mathrm{Lip}(\varphi_\varepsilon)/N\le K/(\varepsilon^2N)$, and it vanishes on every cell which does not intersect the window. The remaining cells lie in $[\alpha_0-\varepsilon-1/N,\alpha_0+\varepsilon+1/N]$ and thus have total length at most $2\varepsilon+2/N\le4\varepsilon$. Therefore,
\begin{equation*}
  |m_N-1|
  \le\sum_{i=1}^N\int_{I_i^N}|\varphi_\varepsilon(i/N)-\varphi_\varepsilon(\alpha)|\,\d\alpha
  \le\frac{4K}{N\varepsilon}
  \le4K\sqrt{\frac{\theta_N}{\varepsilon}},
\end{equation*}
where we used $1/(N\varepsilon)\le1$ and $1/N\le\theta_N$ in the last step. Since $|f_\Phi(\alpha_0)|\le M_\Phi$, this bounds $|V_4^N|$ by $4KM_\Phi\sqrt{\theta_N/\varepsilon}$. Adding the four estimates gives \eqref{eq:single-label-bound} with
\begin{equation}
  C\coloneqq K(\sqrt{3C'}+3C_L+6)
  \label{eq:key}
\end{equation}
which only depends on $K$ and on the constants of Theorem~\ref{prop:label-regularity} and Proposition~\ref{prop:coupling}.

By the coupling estimate (Proposition~\ref{prop:coupling}), $\theta_N\to0$. Letting first $N\to\infty$ in \eqref{eq:single-label-bound} for fixed $\varepsilon$, the upper limit of the left-hand side is at most $C(M_\Phi+L_\Phi)\varepsilon$, which proves \eqref{eq:single-label-iterated}. 

If $r_N\to0$ and $\theta_N/r_N\to0$, then, $1/(Nr_N)\le\theta_N/r_N\to0$, so that $Nr_N\ge1$ for all sufficiently large $N$. Thus, \eqref{eq:single-label-bound} with $\varepsilon=r_N$ gives \eqref{eq:single-label-joint}, and Markov's inequality gives the convergence in probability. For $r_N=\theta_N^{1/3}$ with $\theta_N\le1$, we have $Nr_N\ge N^{2/3}\ge1$, and both terms in \eqref{eq:single-label-bound} are equal to $\theta_N^{1/3}$.

\medskip\noindent\textbf{Triangular Windows.} It remains to verify that the triangular windows mentioned after Corollary~\ref{cor:single-label} satisfy the assumptions in (ii). For $\varepsilon\in(0,1]$ and $\alpha\in I$, let $\varphi_\varepsilon(\alpha)\coloneqq c_\varepsilon\max\{1-|\alpha-\alpha_0|/\varepsilon,0\}$, where the normalizing constant $c_\varepsilon>0$ is determined by $\int_I\varphi_\varepsilon(\alpha)\,\d\alpha=1$, that is,
\begin{equation*}
  \frac1{c_\varepsilon}
  =\int_I\max\Bigl\{1-\frac{|\alpha-\alpha_0|}{\varepsilon},0\Bigr\}\,\d\alpha.
\end{equation*}
The height of $\varphi_\varepsilon$ is $c_\varepsilon$ and its slope is at most $c_\varepsilon/\varepsilon$ in absolute value, so that we need a lower bound on this integral which is uniform in $\alpha_0$. If the window lies inside $I$, the integral is equal to $\varepsilon$. Near the boundary of $I$, however, a part of the triangle is cut off, and for $\alpha_0\in\{0,1\}$ only one half of it is left. To treat all positions of $\alpha_0$ at once, we split the integral at $\alpha_0$ and substitute $s=|\alpha-\alpha_0|$ on both sides. For $a\in[0,1]$, let $G(a)\coloneqq\int_0^a\max\{1-s/\varepsilon,0\}\,\d s$ be the area under one side of the triangle of height one up to the distance $a$ from its peak. The parts of $I$ to the left and to the right of $\alpha_0$ have lengths $\alpha_0$ and $1-\alpha_0$, and thus contribute $G(\alpha_0)$ and $G(1-\alpha_0)$. Since the integrand of $G$ is non-increasing, $G$ is concave with $G(0)=0$, and hence subadditive. With $\varepsilon\le1$, we therefore have
\begin{equation*}
  \frac1{c_\varepsilon}
  =G(\alpha_0)+G(1-\alpha_0)
  \ge G(1)
  =\frac{\varepsilon}{2}.
\end{equation*}
Hence, $\norm{\varphi_\varepsilon}_\infty\le c_\varepsilon\le2/\varepsilon$ and $\mathrm{Lip}(\varphi_\varepsilon)\le c_\varepsilon/\varepsilon\le2/\varepsilon^2$, so that the assumptions in (ii) hold with $K=2$ for every $\alpha_0\in I$.
\end{proof}

\begin{proof}{(Corollary \ref{cor:fixed-time})}
Let $t\in[0,T]$ and let $\varphi\colon H\to\R$ be bounded and Lipschitz. Define $x \mapsto \Phi_t(x)\coloneqq\varphi\bigl(x(t)\bigr)$ on $\calX_T$. Then, $|\Phi_t(x)| = \bigl|\varphi(x(t))\bigr| \le \|\varphi\|_{\infty}$ and
\begin{equation*}
  |\Phi_t(x)-\Phi_t(y)|
  \le
  \text{Lip}(\varphi)\,\norm{x(t)-y(t)}_{H}
  \le
  \text{Lip}(\varphi)\,\norm{x-y}_{*,T},
\end{equation*}
so, $\Phi_t$ is bounded and Lipschitz on $\mathcal X_T$. Applying Theorem \ref{thm:mfl} to $\Phi_t$ gives
\begin{equation*}
  \int_H \varphi(z)\,\widehat\mu_t^N(\d z)
  =
  \int_{\mathcal X_T}\Phi_t(x)\,\widehat\mu^N(\d x)
  \xrightarrow{\;\P\;}
  \int_{\mathcal X_T}\Phi_t(x)\,\bar\mu(\d x)
  =
  \int_H \varphi(z)\,\bar\mu_t(\d z).
\end{equation*}
Hence, $\widehat\mu_t^N$ converges weakly in probability to $\bar\mu_t$.
\end{proof}
\end{subsection}
\begin{subsection}{Proof of the Fokker--Planck Equation}
\begin{proof}{(Theorem \ref{thm:weak-kolmogorov-cyl-core})}
    Take $\alpha\in I$, and let $\bar u_\alpha$ be the mild solution to \eqref{eq:indep-star} with law $\mu_\alpha$. In order to keep notation brief, we set $X(t)\coloneqq\bar u_\alpha(t)$, $b(t)\coloneqq b_\mu^\alpha\bigl(t,X(t)\bigr)$, and $\Sigma(t)\coloneqq\Sigma_\mu^\alpha\bigl(t,X(t)\bigr)$. Then, we can write $X$ as
\begin{equation}
  X(t)
  =
  S(t)\bar u_{\alpha,0}
  +\int_0^t S(t-s)b(s)\,\d s
  +\int_0^t S(t-s)\Sigma(s)\,\d W_\alpha^Q(s),
  \qquad t\in[0,T].
  \label{eq:proof-mild-X}
\end{equation}
Since $\mu\in\widetilde{\calN}_\infty$ and $\calL(X(\cdot))=\mu_\alpha$, we have $\mathbb E\Bigl[\sup_{0\le r\le T}\|X(r)\|_H^2\Bigr]<\infty$. Together with the semigroup bound \eqref{eq:semigroup-bound} and the boundedness of $b_\mu^\alpha$ and $\Sigma_\mu^\alpha$, this ensures the integrability required for the deterministic and stochastic Fubini arguments below (cf. \cite{da2014stochastic}{, Theorem 4.33}).

\medskip\noindent \textbf{Step 1: Weak Coordinate Equations.} Let $\phi\in\mathfrak T$ with $\phi(x)=\varphi\bigl(\langle x,\xi_1\rangle_H,\dots,\langle x,\xi_m\rangle_H\bigr)$, let $i\in\{1,\dots,m\}$ and define $Y_i(t)\coloneqq\langle X(t),\xi_i\rangle_H$ for $t \in [0, T]$. We claim that
\begin{equation}
  Y_i(t)
  =
  Y_i(0)
  +
  \int_0^t
  \Bigl(
    \langle X(r),L^*\xi_i\rangle_H
    +
    \langle b(r),\xi_i\rangle_H
  \Bigr)\,\d r
  +
  M_i(t),
  \label{eq:weak-coordinate}
\end{equation}
where $ M_i(t) \coloneqq \int_0^t \bigl\langle \Sigma(r)^*\xi_i,\d W_\alpha^Q(r)\bigr\rangle_{U_0}$. Indeed, projecting \eqref{eq:proof-mild-X} onto $\xi_i$ gives
\begin{equation}
  Y_i(t) = \langle S(t)\bar u_{\alpha,0},\xi_i\rangle_H + \int_0^t \langle S(t-s)b(s),\xi_i\rangle_H\,\d s + \int_0^t \bigl\langle S(t-s)\Sigma(s)\,\d W_\alpha^Q(s),\xi_i\bigr\rangle_H.
  \label{eq:paired-mild}
\end{equation}
Since $H$ is a Hilbert space, the adjoint semigroup $(S(t)^*)_{t\ge0}$ is strongly continuous with generator $L^*$. For $\xi_i\in D(L^*)$, the fundamental theorem of calculus for this semigroup gives the identity (see \cite{hairer2009introduction}{, proof of Proposition 5.15})
\begin{equation}\label{eq:hairerhelp}
    S(t)^*\xi_i
  =
  \xi_i+\int_0^t S(r)^*L^*\xi_i\,\d r.
\end{equation}
Hence, we can rewrite the first term in \eqref{eq:paired-mild} as
\begin{equation}
  \langle S(t)\bar u_{\alpha,0},\xi_i\rangle_H
  =
  \langle \bar u_{\alpha,0},\xi_i\rangle_H
  +
  \int_0^t \langle S(r)\bar u_{\alpha,0},L^*\xi_i\rangle_H\,\d r.
  \label{eq:initial-term-expand}
\end{equation}
For the second term in \eqref{eq:paired-mild}, we see again using \eqref{eq:hairerhelp} and deterministic Fubini that
\begin{align}
  \int_0^t \langle S(t-s)b(s),\xi_i\rangle_H\,\d s
  &=
  \int_0^t \langle b(s),\xi_i\rangle_H\,\d s +
  \int_0^t\int_s^t
  \langle S(r-s)b(s),L^*\xi_i\rangle_H\,\d r\,\d s
  \nonumber\\
  &=
  \int_0^t \langle b(s),\xi_i\rangle_H\,\d s
  +
  \int_0^t\int_0^r
  \langle S(r-s)b(s),L^*\xi_i\rangle_H\,\d s\,\d r.
  \label{eq:drift-term-expand}
\end{align}
Similarly, for the stochastic term in \eqref{eq:paired-mild}, we get using stochastic Fubini
\begin{align}
  \int_0^t \bigl\langle S(t-s)\Sigma(s)\,\d W_\alpha^Q(s),\xi_i\bigr\rangle_H
  &=
  \int_0^t \bigl\langle \Sigma(s)^*\xi_i,\d W_\alpha^Q(s)\bigr\rangle_{U_0}
  \nonumber\\
  &\quad +
  \int_0^t
  \left\langle
    \int_s^t\Sigma(s)^*S(r-s)^*L^*\xi_i\,\d r,
    dW_\alpha^Q(s)
  \right\rangle_{U_0}
  \nonumber\\
  &=
  M_i(t)
  +
  \int_0^t\int_0^r
  \bigl\langle
    S(r-s)\Sigma(s)\,\d W_\alpha^Q(s),
    L^*\xi_i
  \bigr\rangle_H\,\d r.
  \label{eq:stochastic-term-expand}
\end{align}
Plugging \eqref{eq:initial-term-expand}, \eqref{eq:drift-term-expand}, and \eqref{eq:stochastic-term-expand} into \eqref{eq:paired-mild}, we get
\begin{align*}
  Y_i(t)
  &=
  Y_i(0)
  +
  \int_0^t \langle b(r),\xi_i\rangle_H\,\d r
  +
  M_i(t) \\
  &\quad
  +
  \int_0^t
  \Biggl\langle
    \underbrace{
      S(r)\bar u_{\alpha,0}
      +\int_0^r S(r-s)b(s)\,\d s
      +\int_0^r S(r-s)\Sigma(s)\,\d W_\alpha^Q(s)
    }_{=\,X(r)\text{ by \eqref{eq:proof-mild-X}}},
    L^*\xi_i
  \Biggr\rangle_H\,\d r,
\end{align*}
proving \eqref{eq:weak-coordinate}.

\medskip\noindent \textbf{Step 2: Quadratic Covariations.} For $i,j\in\{1,\dots,m\}$, the martingale parts are $M_i$ and $M_j$, and the rest vanishes in the quadratic covariation, so
\begin{equation*}
  [Y_i,Y_j]_t=[M_i,M_j]_t
  =
  \int_0^t
  \Bigl\langle
    \Sigma(r)^*\xi_i,\Sigma(r)^*\xi_j
  \Bigr\rangle_{U_0}\,\d r.
\end{equation*}
Both sides of \eqref{eq:weak-coordinate} are continuous in $t$, so it holds almost surely for all $t\in[0,T]$ simultaneously. Hence, the $\mathbb R^m$-valued process $ Y(t)\coloneqq\bigl(Y_1(t),\dots,Y_m(t)\bigr)$ is a continuous semimartingale.

\medskip\noindent \textbf{Step 3: Finite-Dimensional It\^o Formula.} By construction, $\phi(X(t)) = \varphi\bigl(Y(t)\bigr)$, so, applying the classical It\^o formula in $\mathbb R^m$ (cf. \cite{shreve1991brownian}, Section 3.3.A) yields
\begin{align}
  \phi(X(t))
  &=
  \phi(X(0))
  +
  \sum_{i=1}^m
  \int_0^t
  \partial_i\varphi\bigl(Y(r)\bigr)\,\d Y_i(r)
  \nonumber\\
  &\quad
  +
  \frac12
  \sum_{i,j=1}^m
  \int_0^t
  \partial_{ij}\varphi\bigl(Y(r)\bigr)\,d[Y_i,Y_j]_r.
  \label{eq:ito-fd}
\end{align}
Using \eqref{eq:weak-coordinate} as well as \eqref{eq:derivative1}, \eqref{eq:derivative2}, and Step 2 in \eqref{eq:ito-fd}, together with $\langle\Sigma^*\xi_i,\Sigma^*\xi_j\rangle_{U_0}=\operatorname{Tr}\bigl(\Sigma\Sigma^*(\xi_i\otimes\xi_j)\bigr)$ for $\Sigma\in L_2^{0,Q}$, we get

\begin{align}
  \phi(X(t))
  &=
  \phi(X(0))
  +
  \int_0^t \langle X(r),L^*D\phi(X(r))\rangle_H\,\d r
  +
  \int_0^t \langle D\phi(X(r)),b(r)\rangle_H\,\d r
  \nonumber\\
  &\quad
  +
  \int_0^t
  \bigl\langle D\phi(X(r)),\Sigma(r)\,\d W_\alpha^Q(r)\bigr\rangle_H  +
  \frac12\int_0^t
  \operatorname{Tr}\!\Bigl(
    \Sigma(r)\Sigma(r)^*D^2\phi(X(r))
  \Bigr)\,\d r.
  \label{eq:ito-cyl-H}
\end{align}
\medskip\noindent \textbf{Step 4: Expectations.} Because $\varphi\in C_b^2(\mathbb R^m)$ and $\Sigma$ is bounded in $L_2^{0,Q}$, the stochastic integral in \eqref{eq:ito-cyl-H} is a square-integrable martingale with zero expectation. Taking expectations in \eqref{eq:ito-cyl-H} and using Fubini gives
\begin{align*}
  \mathbb E[\phi(X(t))]
  &=
  \mathbb E[\phi(X(0))]
  +
  \int_0^t
  \mathbb E\bigl[\langle X(r),L^*D\phi(X(r))\rangle_H\bigr]\,\d r \\
  &\quad
  +
  \int_0^t
  \mathbb E\bigl[\langle D\phi(X(r)),b_\mu^\alpha(r,X(r))\rangle_H\bigr]\,\d r \\
  &\quad
  +
  \frac12\int_0^t
  \mathbb E\Bigl[
    \operatorname{Tr}\!\Bigl(
      \Sigma_\mu^\alpha(r,X(r))
      \bigl(\Sigma_\mu^\alpha(r,X(r))\bigr)^*D^2\phi(X(r))
    \Bigr)
  \Bigr]\,\d r.
\end{align*}
We conclude using $\calL(X(\cdot))=\mu_\alpha$ and $\mu_{\alpha,r}=(\mathrm{ev}_r)_\#\mu_\alpha$.
\end{proof}
\end{subsection}
\end{section}

%% file: Appendix.tex
\appendix\label{APP}
\begin{section}{Additional Proofs}\label{App_A}
\begin{proof}{(Theorem \ref{thm:wp-particle})}\label{thm:wp-particleappendix}
We proceed by adapting a standard Banach fixed-point argument to our scenario (cf. \cite{da2014stochastic}{, Theorem 7.2} for a similar case). We show the \textbf{construction of the solution} in detail and only give the proof idea of how to get the \textbf{solution properties}, as both of these follow rather standard steps.

Take some $N\ge1$ and write  $\mathbf{u}=(u_1,\dots,u_N)\in H^N$. Define
\begin{equation*}
  \alpha_A^N
  \coloneqq \sup_{1\le i\le N}\frac{1}{N}\sum_{j=1}^{N}(A_{ij}^N)^2,
  \qquad
  \hat\alpha_A^N
  \coloneqq \sup_{1\le i\le N}\frac{1}{N}\sum_{j=1}^{N}(\hat A_{ij}^N)^2.
\end{equation*}
For $\tau>0$, let $\mathcal{S}_\tau$ be the space of $H^N$-valued
predictable processes $\mathbf{u}^N=(u_1^N,\dots,u_N^N)$ on $[0,\tau]$ with finite norm
\begin{equation*}
  \vertiii{\mathbf{u}^N}_\tau^2
  \coloneqq \sup_{t\in[0,\tau]}\;\frac{1}{N}\sum_{i=1}^{N}
     \eval\bigl[\|u_i^N(t)\|_H^2\bigr].
\end{equation*}
We identify processes which are modifications of one another. With this convention, $\calS_\tau$ is Banach: a Cauchy sequence converges uniformly in time in $L^2(\Omega;H^N)$, and a subsequence whose increments have summable $\calS_\tau$-norms yields a predictable representative of the limit. We define the Picard map $\Gamma=(\Gamma_1,\dots,\Gamma_N)$ on $\calS_\tau$ by
\begin{equation}\label{eq:Picard}
  \Gamma_i(\mathbf{u}^N)(t)
  \coloneqq S(t)\,u_{i,0}^N
   + \int_0^t S(t-s)\,F_i(\mathbf{u}^N(s))\,ds
   + \int_0^t S(t-s)\,\Sigma_i(\mathbf{u}^N(s))\,dW^Q_i(s).
\end{equation}
Since $g$ and $h$ are Lipschitz, hence continuous, the processes
$s\mapsto F_i(\mathbf{u}^N(s))$ and $s\mapsto \Sigma_i(\mathbf{u}^N(s))$ are
predictable whenever $\mathbf{u}^N$ is predictable. Note that by construction, a mild solution of
\eqref{eq:mild-particle} is precisely a fixed point $\mathbf{u}^N=\Gamma(\mathbf{u}^N)$.

\medskip
\noindent\textbf{Step 1: Average Lipschitz Estimates.}
\smallskip
 We claim that for every $\mathbf{u},\mathbf{v}\in H^N$,
\begin{align}
  \frac{1}{N}\sum_{i=1}^{N}\|F_i(\mathbf{u})-F_i(\mathbf{v})\|_H^2
  &\le 4\,L_g^2\,\alpha_A^N\;
    \frac{1}{N}\sum_{i=1}^{N}\|u_i-v_i\|_H^2,
  \label{eq:Lip-drift}\\[4pt]
  \frac{1}{N}\sum_{i=1}^{N}
    \|\Sigma_i(\mathbf{u})-\Sigma_i(\mathbf{v})\|_{L_2^{0, Q}}^2
  &\le 4\,L_h^2\,\hat\alpha_A^N\;
    \frac{1}{N}\sum_{i=1}^{N}\|u_i-v_i\|_H^2.
  \label{eq:Lip-diff}
\end{align}
We now proceed with proving Equation \eqref{eq:Lip-drift}.
By the Lipschitz condition on $g$ and the triangle inequality, we have for all $i \in \set{1,\dots,N}$,
\begin{align*}
  \|F_i(\mathbf{u})-F_i(\mathbf{v})\|_H
  &= \biggl\|\frac{1}{N}\sum_{j=1}^N A_{ij}^N
    \bigl[g(u_i,u_j)-g(v_i,v_j)\bigr]\biggr\|_H \\
  &\le \frac{L_g}{N}\sum_{j=1}^N |A_{ij}^N|\,
    \bigl(\|u_i-v_i\|_H+\|u_j-v_j\|_H\bigr).
\end{align*}
Using Cauchy--Schwarz,
\begin{equation*}
  \|F_i(\mathbf{u})-F_i(\mathbf{v})\|_H^2
  \le
  \frac{L_g^2}{N^2}\Bigl(\sum_{j=1}^N(A_{ij}^N)^2\Bigr)
  \sum_{j=1}^N\bigl(\|u_i-v_i\|_H+\|u_j-v_j\|_H\bigr)^2.
\end{equation*}
With $(a+b)^2\le 2a^2+2b^2$, we can get an upper bound on the second sum as
\begin{equation*}
  \sum_{j=1}^N\bigl(\|u_i-v_i\|_H+\|u_j-v_j\|_H\bigr)^2
  \le
  2N\,\|u_i-v_i\|_H^2 + 2\sum_{j=1}^N\|u_j-v_j\|_H^2,
\end{equation*}
where we used that the first summand does not depend on $j \in \set{1,\dots,N}$. Plugging in the above and using $\sum_j(A_{ij}^N)^2\le N\,\alpha_A^N$, we get
\begin{equation*}
  \|F_i(\mathbf{u})-F_i(\mathbf{v})\|_H^2
  \le
  \frac{2\,L_g^2\,\alpha_A^N}{N}
  \Bigl(N\,\|u_i-v_i\|_H^2 + \sum_{j=1}^N\|u_j-v_j\|_H^2\Bigr).
\end{equation*}
Averaging over $i=1,\dots,N$ yields \eqref{eq:Lip-drift}. The proof of \eqref{eq:Lip-diff} is similar.

\medskip
\noindent\textbf{Step 2: The Map $\Gamma$ Takes $\mathcal{S}_\tau$ Into Itself.}
Let $\mathbf{u}^N\in\mathcal{S}_\tau$.

\smallskip
\textbf{(i) Initial Data:} 
By (\ref{eq:semigroup-bound}), we have
\begin{equation*}
  \eval\|S(t)\,u_{i,0}^N\|_H^2
  \le  e^{2\omega\tau}\,\eval\|u_{i,0}^N\|_H^2.
\end{equation*}
Since each $u_{i,0}^N$ has law $\bar\mu_0$ by \nameref{H1}, we can rewrite the right-hand side and average over $i$ as follows,
\begin{equation*}
  \frac{1}{N}\sum_{i=1}^N \eval\|S(t)\,u_{i,0}^N\|_H^2 \leq  \frac{  e^{2\omega\tau}}{N}\sum_{i=1}^N\eval\|u_{i,0}^N\|_H^2
  =  e^{2\omega\tau} \int_H\|x\|_H^2\,\bar\mu_0(dx)<\infty.
\end{equation*}
\smallskip
\textbf{(ii) Drift Term:} 
Since $g$ is bounded by $B_g$, we have for every $\mathbf{u}\in H^N$
\begin{equation}\label{eq:S22}
      \|F_i(\mathbf{u})\|_H
  \le \frac{B_g}{N}\sum_{j=1}^N|A_{ij}^N|
  \le B_g\sqrt{\alpha_A^N}.
\end{equation}
Therefore, by Jensen's inequality, the semigroup bound (\ref{eq:semigroup-bound}), and (\ref{eq:S22}),
\begin{equation*}
  \eval\biggl\|\int_0^t S(t-s)\,F_i(\mathbf{u}^N(s))\,ds\biggr\|_H^2
  \le t\int_0^t  e^{2\omega\tau}\,B_g^2\,\alpha_A^N\,ds
  \le  e^{2\omega\tau}\,B_g^2\,\alpha_A^N\,\tau^2.
\end{equation*}
\smallskip
\noindent\begin{minipage}{\linewidth}
\noindent\textbf{(iii) Stochastic Term:}
Similarly to (\ref{eq:S22}), we have
\begin{equation*}
  \|\Sigma_i(\mathbf{u})\|_{L_2^{0, Q}}
  \le \frac{B_h}{N}\sum_{j=1}^N|\hat A_{ij}^N|
  \le B_h\sqrt{\hat\alpha_A^N}.
\end{equation*}
\end{minipage}\par
\noindent Hence, using the It\^o isometry (\ref{eq:ito-isom}), the ideal property (\ref{eq:idealproperty}), and the semigroup bound (\ref{eq:semigroup-bound}), we get
\begin{align*}
  \eval\biggl\|\int_0^t S(t-s)\,\Sigma_i(\mathbf{u}^N(s))
    \,dW^Q_i(s)\biggr\|_H^2
  &= \int_0^t \eval\bigl\|
      S(t-s)\,\Sigma_i(\mathbf{u}^N(s))\bigr\|_{L_2^{0, Q}}^2\,ds\\
  &\le  e^{2\omega\tau}\,B_h^2\,\hat\alpha_A^N\,\tau.
\end{align*}
Combining the above estimates together with $(a+b+c)^2\le 3(a^2+b^2+c^2)$, we get
\begin{equation}\label{eq:helpboundapp1}
    \vertiii{\Gamma(\mathbf{u}^N)}_\tau^2
  \le 3\, e^{2\omega\tau}\Bigl(
    \int_H\|x\|_H^2\,\bar\mu_0(dx)
    + B_g^2\,\alpha_A^N\,\tau^2
    + B_h^2\,\hat\alpha_A^N\,\tau
  \Bigr)<\infty.
\end{equation}
Moreover, by the strong continuity of $S$, the bounds in (ii) and (iii), and Lemma \ref{lem:stoch-conv-max}, $\Gamma(\mathbf{u}^N)$ admits a continuous adapted modification, hence a predictable one. Thus, $\Gamma(\mathbf{u}^N)\in\mathcal{S}_\tau$.

\medskip
\noindent\textbf{Step 3: $\Gamma$ Is a Contraction for $\tau>0$ Sufficiently Small.}
Let $\mathbf{u}^N,\mathbf{v}^N\in\mathcal{S}_\tau$. For each $i$ and $t\in[0,\tau]$,
\begin{align*}
  \Gamma_i(\mathbf{u}^N)(t)-\Gamma_i(\mathbf{v}^N)(t)
  &= \int_0^t S(t-s)\bigl[F_i(\mathbf{u}^N(s))-F_i(\mathbf{v}^N(s))\bigr]\,ds \\
  &\quad + \int_0^t S(t-s)\bigl[\Sigma_i(\mathbf{u}^N(s))-\Sigma_i(\mathbf{v}^N(s))\bigr]
    \,dW^Q_i(s).
\end{align*}
By $\|a+b\|^2\le 2\|a\|^2+2\|b\|^2$, we have
\begin{align}
  \eval\bigl\|\Gamma_i(\mathbf{u}^N)(t)-\Gamma_i(\mathbf{v}^N)(t)\bigr\|_H^2
  &\le
  2\,\eval\biggl\|\int_0^t S(t-s)
    \bigl[F_i(\mathbf{u}^N(s))-F_i(\mathbf{v}^N(s))\bigr]\,ds\biggr\|_H^2 \notag\\
  &\quad + 2\,\eval\biggl\|\int_0^t S(t-s)
    \bigl[\Sigma_i(\mathbf{u}^N(s))-\Sigma_i(\mathbf{v}^N(s))\bigr]
    \,dW^Q_i(s)\biggr\|_H^2.
  \label{eq:diff-split}
\end{align}
We denote the first squared expectation by $D_i$ and the second one by $M_i$, without their factors of $2$.

\smallskip
\textbf{(i) Drift Term:} 
By Jensen's inequality and the semigroup bound (\ref{eq:semigroup-bound}), we can bound the first term by
\begin{align*}
  D_i(t)
  &\le t\int_0^t \|S(t-s)\|_{\mathcal{S}_{\infty}(H)}^2\;
    \eval\bigl\|F_i(\mathbf{u}^N(s))-F_i(\mathbf{v}^N(s))\bigr\|_H^2
    \,ds \\
  &\le \tau\, e^{2\omega\tau}
    \int_0^t \eval\bigl\|F_i(\mathbf{u}^N(s))-F_i(\mathbf{v}^N(s))\bigr\|_H^2
    \,ds.
\end{align*}
Averaging over $i$ and using the average Lipschitz estimate for the drift term from \eqref{eq:Lip-drift},
\begin{equation}\label{eq:drift-est}
  \begin{aligned}
  \frac{1}{N}\sum_{i=1}^N D_i(t)
  &\le
  4\,L_g^2\,\alpha_A^N\, e^{2\omega\tau}\,\tau
  \int_0^t \frac{1}{N}\sum_{i=1}^N
    \eval\bigl\|u_i^N(s)-v_i^N(s)\bigr\|_H^2\,ds \\
  &\le
  4\,L_g^2\,\alpha_A^N\, e^{2\omega\tau}\,\tau^2\;
  \vertiii{\mathbf{u}^N-\mathbf{v}^N}_\tau^2.
  \end{aligned}
\end{equation}
\smallskip
\noindent\begin{minipage}{\linewidth}
\noindent\textbf{(ii) Stochastic Term:} 
By the It\^o isometry and estimates similar to the above,
\begin{align*}
  M_i(t)
  &= \int_0^t \eval\bigl\|S(t-s)
    \bigl[\Sigma_i(\mathbf{u}^N(s))-\Sigma_i(\mathbf{v}^N(s))\bigr]
    \bigr\|_{L_2^{0, Q}}^2\,ds \\
  &\le  e^{2\omega\tau}\int_0^t
    \eval\bigl\|\Sigma_i(\mathbf{u}^N(s))-\Sigma_i(\mathbf{v}^N(s))
    \bigr\|_{L_2^{0, Q}}^2\,ds.
\end{align*}
\end{minipage}\par
\noindent Averaging over $i$ and using \eqref{eq:Lip-diff},
\begin{equation}\label{eq:stoch-est}
  \frac{1}{N}\sum_{i=1}^N M_i(t)
  \le
  4\,L_h^2\,\hat\alpha_A^N\, e^{2\omega\tau}\,\tau\;
  \vertiii{\mathbf{u}^N-\mathbf{v}^N}_\tau^2.
\end{equation}
\smallskip
Plugging \eqref{eq:drift-est} and \eqref{eq:stoch-est}
into \eqref{eq:diff-split}, taking the supremum over $t\in[0,\tau]$ and
averaging over $i$, we get
\begin{equation}\label{eq:contraction}
  \vertiii{\Gamma(\mathbf{u}^N)-\Gamma(\mathbf{v}^N)}_\tau^2
  \le
  \underbrace{8\, e^{2\omega\tau}
    \bigl(L_g^2\,\alpha_A^N\,\tau^2 + L_h^2\,\hat\alpha_A^N\,\tau\bigr)}
    _{=:\;\Lambda_N(\tau)}\;
  \vertiii{\mathbf{u}^N-\mathbf{v}^N}_\tau^2.
\end{equation}
Since $\Lambda_N(\tau)\to 0$ as $\tau\downarrow 0$, there exists some $\tau_0^N>0$
such that $\Lambda_N(\tau_0^N)<1$, making $\Gamma$ a contraction over $\calS_{\tau_0^N}$.

\medskip
\noindent\textbf{Step 4: Apply Banach Fixed-Point Theorem.}
Choose $\tau_0^N>0$ so that $\Lambda_N(\tau_0^N)<1$.
By the Banach fixed-point theorem, $\Gamma$ has a unique fixed-point
$\mathbf{u}^N\in\mathcal{S}_{\tau_0^N}$, which is the unique mild solution on
$[0,\tau_0^N]$.

\medskip
\noindent\textbf{Step 5: Concatenation in Time.}
We now extend the solution in finitely many steps. We proceed by induction on intervals of the type $[0, k \tau_0^N]$ for $k \in \N$ and use the typical concatenation argument used in the theory of ordinary differential equations, except we now have a stochastic term and we are working in infinite dimensions.

The base-case $k = 1$ is the one shown above. Now, suppose $\mathbf{u}^N$ has been constructed on $[0,k\tau_0^N]$ for some
$k \geq 1$ and satisfies $\mathbf{u}^N(k\tau_0^N)\in L^2(\Omega;H^N)$. For $t\in[k\tau_0^N,(k+1)\tau_0^N]\cap[0,T]$, we write the mild equation
\begin{equation*}
  u_i^N(t)
  = S(t-k\tau_0^N)\,u_i^N(k\tau_0^N) + \int_{k\tau_0^N}^{t} S(t-s)\,F_i(\mathbf{u}^N(s))\,ds
  + \int_{k\tau_0^N}^{t} S(t-s)\,\Sigma_i(\mathbf{u}^N(s))\,dW^Q_i(s).
\end{equation*}
Define the shifted Wiener processes $ W^{Q,k}_i(r)\coloneqq W^Q_i(k\tau_0^N+r)-W^Q_i(k\tau_0^N)$ for $r \geq 0$. By the stationary independent increments of the generalized $Q$-Wiener process,
each $W^{Q,k}_i$ is again a generalized $Q$-Wiener process with respect to the shifted filtration. Note that the upper bounds in Steps 2 and 3 only depend on the interval length and on the $L^2$-norm of the initial condition,
not on the initial time itself. Hence, the same contraction argument applies on each
sub-interval of length $\tau_0^N$, except that now we start from the initial
condition $\mathbf{u}^N(k\tau_0^N)$. By the bound \eqref{eq:helpboundapp1}, we have that the solution stays bounded over any interval of length $\tau_0^N$. Iterating
this finitely many times covers all of $[0,T]$ by concatenation. The estimate \eqref{eq:helpboundapp1} extends to the whole interval $[0, T]$, so that we get the a priori estimate \eqref{eq:apriori}.

Now, we sketch how to get the properties of the solution. Uniqueness up to modifications in $\calS_T$ follows from a Gr\"onwall argument applied to the difference of two mild solutions in $\calS_T$ and an estimate of the type \eqref{eq:contraction}. The existence of a continuous modification comes from the strong continuity of the semigroup, boundedness of the integrand and a dominated convergence argument for the drift term, and Lemma \ref{lem:stoch-conv-max} for the stochastic term. For indistinguishability, one takes two continuous modifications and extends $\P$-a.s.-equality on rational times $t \in [0,T]$ to one over all times $t \in [0,T]$ using continuity and the fact that the countable intersection of $\P$-full sets is again $\P$-full. 
\end{proof}

\begin{lemma}\label{lemma:appupper1}
    Assume \nameref{H3}--\nameref{H6} and \nameref{H7}, let $\mu\in\widetilde{\calN}_\infty$, and let $u_\alpha^\mu$ be as in Lemma \ref{lem:admiss} (iii). Then, there exists a constant $C_T<\infty$ independent of $\alpha \in I$ such that
\begin{equation*}
  \eval\norm{u_\alpha^\mu}_{*,T}^2
  \le
  C_T\Bigl(
    1+\eval\norm{\bar u_{\alpha,0}}_{H}^2
  \Bigr).
\end{equation*}
\end{lemma}

\begin{proof}
    
First, by the semigroup bound \eqref{eq:semigroup-bound},
\begin{equation*}
  \eval\sup_{0\le t\le T}\norm{S(t)\bar u_{\alpha,0}}_H^2
  \le
  e^{2\omega T}\,\eval\norm{\bar u_{\alpha,0}}_H^2.
\end{equation*}
Second, using again \eqref{eq:semigroup-bound} and the bound in Lemma \ref{lem:admiss} (ii),
\begin{align*}
  &\sup_{0\le t\le T}\norm{\int_0^t S(t-s)\,b_\mu^\alpha\bigl(s,u_\alpha^\mu(s)\bigr)\,ds}_H \\
  &\quad\le
  \sup_{0\le t\le T}\int_0^t \norm{S(t-s)}_{\calS_\infty(H)}
  \,\norm{b_\mu^\alpha(s,u_\alpha^\mu(s))}_H\,ds \\
  &\quad\le
  e^{\omega T} T B_g m_\eta.
\end{align*}
Hence,
\begin{equation*}
  \eval\sup_{0\le t\le T}\norm{\int_0^t S(t-s)\,b_\mu^\alpha\bigl(s,u_\alpha^\mu(s)\bigr)\,ds}_H^2
  \le
   e^{2\omega T} T^2 B_g^2 m_\eta^2.
\end{equation*}
Third, by the stochastic-convolution maximal estimate \eqref{eq:stoch-conv-max}, and again Lemma \ref{lem:admiss} (ii),
\begin{equation*}
  \begin{aligned}
  &\eval\sup_{0\le t\le T}\norm{\int_0^t S(t-s)\,\Sigma_\mu^\alpha\bigl(s,u_\alpha^\mu(s)\bigr)\,dW_\alpha^Q(s)}_H^2 \\
  &\quad\le
  4\,e^{2\omega T}
  \eval\int_0^T
  \norm{\Sigma_\mu^\alpha(s,u_\alpha^\mu(s))}_{L_2^{0,Q}}^2\,ds \\
  &\quad\le
  4\,e^{2\omega T}\,T\,B_h^2m_{\hat\eta}^2.
  \end{aligned}
\end{equation*}
Combining the three bounds, we conclude
\begin{equation*}
  \eval\norm{u_\alpha^\mu}_{*,T}^2
  \le
  3e^{2\omega T}\,\eval\norm{\bar u_{\alpha,0}}_H^2
  +3e^{2\omega T}T^2B_g^2m_\eta^2
  +12e^{2\omega T}TB_h^2m_{\hat\eta}^2.
\end{equation*}
\end{proof}

\begin{lemma}\label{lemma:appupper2}
Assume \nameref{H3}--\nameref{H6} and \nameref{H7}, let $\mu,\nu\in\widetilde{\calN}_\infty$, and let $\Delta_\alpha$ be as in \eqref{eq:stab-diff-star}. Then, there exist constants $C_1,C_2<\infty$ independent of $\alpha \in I$, $\mu$ and $\nu$ such that, for every $t\in[0,T]$,
\begin{align*}
  \eval\norm{\Delta_\alpha}_{*,t}^2
  &\le
  C_1\int_0^t \eval\norm{\Delta_\alpha}_{*,s}^2\,ds
  +
  C_2\int_0^t
  \Bigl[
    W_{2,s}^{\widetilde{\calN}_\infty,\infty}(\mu,\nu)
  \Bigr]^2\,ds.
\end{align*}
\end{lemma}

\begin{proof}
    
Let $t \in [0, T]$ and set $A_\alpha(s) \coloneqq b_\mu^\alpha\bigl(s,u_\alpha^\mu(s)\bigr) - b_\nu^\alpha\bigl(s,u_\alpha^\nu(s)\bigr)$ and $B_\alpha(s) \coloneqq \Sigma_\mu^\alpha\bigl(s,u_\alpha^\mu(s)\bigr) - \Sigma_\nu^\alpha\bigl(s,u_\alpha^\nu(s)\bigr)$, so that, by the mild formulations, \eqref{eq:stab-diff-star} becomes
\begin{equation*}
  \Delta_\alpha(t)
  =
  \int_0^t S(t-s)A_\alpha(s)\,ds
  +
  \int_0^t S(t-s)B_\alpha(s)\,dW_\alpha^Q(s).
\end{equation*}
By \((a+b)^2\le 2a^2+2b^2\), we have
\begin{align*}
  \eval\norm{\Delta_\alpha}_{*,t}^2
  &\le 2\,\eval\sup_{0\le r\le t} \norm{\int_0^r S(r-s)A_\alpha(s)\,ds}_{H}^2 \\
  &\quad + 2\,\eval\sup_{0\le r\le t} \norm{\int_0^r S(r-s)B_\alpha(s)\,dW_\alpha^Q(s)}_{H}^2.
\end{align*}
For the first term, we get with Cauchy--Schwarz,
\begin{align*}
  \eval\sup_{0\le r\le t}
  \norm{\int_0^r S(r-s)A_\alpha(s)\,ds}_{H}^2
  &\le
  \eval\sup_{0\le r\le t}
  \Bigl(
    \int_0^r \norm{S(r-s)}_{\mathcal S_{\infty}(H)}\,\norm{A_\alpha(s)}_{H}\,ds
  \Bigr)^2 \\
  &\le
  e^{2\omega T}\,
  \eval\sup_{0\le r\le t}
  \Bigl(
    \int_0^r \norm{A_\alpha(s)}_{H}\,ds
  \Bigr)^2 \\
  &\le
  e^{2\omega T}\,t\,
  \eval\int_0^t \norm{A_\alpha(s)}_{H}^2\,ds \\
  &\le
  e^{2\omega T}\,T\int_0^t
  \eval\norm{A_\alpha(s)}_{H}^2\,ds.
\end{align*}
Now applying \eqref{eq:drift-stab-star},
\begin{align*}
  &\eval\sup_{0\le r\le t}
  \norm{\int_0^r S(r-s)A_\alpha(s)\,ds}_{H}^2 \\
  &\quad\le
  e^{2\omega T}\,T\int_0^t
  \left[
    2L_g^2m_\eta^2\,\eval\norm{\Delta_\alpha(s)}_{H}^2
    +
    2C_g^2m_\eta^2
    \Bigl(
      W_{2,s}^{\widetilde{\calN}_\infty,\infty}(\mu,\nu)
    \Bigr)^2
  \right]ds \\
  &\quad\le
  2\,e^{2\omega T}\,T\,L_g^2m_\eta^2
  \int_0^t \eval\norm{\Delta_\alpha}_{*,s}^2\,ds \\
  &\qquad +
  2\,e^{2\omega T}\,T\,C_g^2m_\eta^2
  \int_0^t
  \Bigl(
    W_{2,s}^{\widetilde{\calN}_\infty,\infty}(\mu,\nu)
  \Bigr)^2 ds.
\end{align*}
Next, by the stochastic-convolution maximal estimate \eqref{eq:stoch-conv-max}, using $t\le T$,
\begin{align*}
  \eval\sup_{0\le r\le t}
  \norm{\int_0^r S(r-s)B_\alpha(s)\,dW_\alpha^Q(s)}_{H}^2
  &\le
  4\,e^{2\omega T}
  \int_0^t
  \eval\norm{B_\alpha(s)}_{L_2^{0,Q}}^2\,ds.
\end{align*}
Using \eqref{eq:diff-stab-star}, we get
\begin{align*}
  &\eval\sup_{0\le r\le t}
  \norm{\int_0^r S(r-s)B_\alpha(s)\,dW_\alpha^Q(s)}_{H}^2 \\
  &\quad\le
  4\,e^{2\omega T}
  \int_0^t
  \left[
    2L_h^2m_{\hat\eta}^2\,\eval\norm{\Delta_\alpha(s)}_{H}^2
    +
    2C_h^2m_{\hat\eta}^2
    \Bigl(
      W_{2,s}^{\widetilde{\calN}_\infty,\infty}(\mu,\nu)
    \Bigr)^2
  \right]ds \\
  &\quad\le
  8\,e^{2\omega T} L_h^2m_{\hat\eta}^2
  \int_0^t \eval\norm{\Delta_\alpha}_{*,s}^2\,ds \\
  &\qquad
  +
  8\,e^{2\omega T}C_h^2m_{\hat\eta}^2
  \int_0^t
  \Bigl(
    W_{2,s}^{\widetilde{\calN}_\infty,\infty}(\mu,\nu)
  \Bigr)^2 ds.
\end{align*}
Combining both bounds, we get
\begin{align*}
  \eval\norm{\Delta_\alpha}_{*,t}^2
  &\le
  \Bigl(
    4\,e^{2\omega T}\,T\,L_g^2m_\eta^2
    +
    16\,e^{2\omega T}L_h^2m_{\hat\eta}^2
  \Bigr)
  \int_0^t \eval\norm{\Delta_\alpha}_{*,s}^2\,ds \\
  &\quad
  +
  \Bigl(
    4\,e^{2\omega T}\,T\,C_g^2m_\eta^2
    +
    16\,e^{2\omega T}C_h^2m_{\hat\eta}^2
  \Bigr)
  \int_0^t
  \Bigl(
    W_{2,s}^{\widetilde{\calN}_\infty,\infty}(\mu,\nu)
  \Bigr)^2 ds.
\end{align*}
\end{proof}
\end{section}
\begin{section}{Existence and Uniqueness of the Independent Process}\label{subsec:existence}

The following lemma is the first step to show that \eqref{eq:indep-star} is well-posed at the level of laws.

\begin{lemma}[The Fixed-Point Map] \label{lem:admiss}
Assume \nameref{H3}--\nameref{H6} and \nameref{H7}. Let $\mu=(\mu_\alpha)_{\alpha\in I}\in\widetilde{\calN}_\infty$ and define $b_\mu^\alpha$, $\Sigma_\mu^\alpha$ by \eqref{eq:eff-drift-star} and \eqref{eq:eff-diff-star}, respectively. Then,
\begin{itemize}
\item[(i)] For every $\alpha\in I$, the maps $(t,x)\mapsto b_\mu^\alpha(t,x)$ and $(t,x)\mapsto \Sigma_\mu^\alpha(t,x)$ are measurable.

\item[(ii)] Uniformly in $\alpha\in I$, $t\in[0,T]$ and $x\in H$,
      \begin{equation*}
        \norm{b_\mu^\alpha(t,x)}_{H}\le B_g\,m_\eta,
        \qquad
        \norm{\Sigma_\mu^\alpha(t,x)}_{L_2^{0,Q}}\le B_h\,m_{\hat\eta},
      \end{equation*}
and, for all $x,x'\in H$,
      \begin{equation*}
        \norm{b_\mu^\alpha(t,x)-b_\mu^\alpha(t,x')}_{H}
        \le L_g\,m_\eta\,\norm{x-x'}_{H},
      \end{equation*}
      \begin{equation*}
        \norm{\Sigma_\mu^\alpha(t,x)-\Sigma_\mu^\alpha(t,x')}_{L_2^{0,Q}}
        \le L_h\,m_{\hat\eta}\,\norm{x-x'}_{H}.
      \end{equation*}
\item[(iii)] For each $\alpha\in I$ and for the fixed $\mu \in\widetilde{\calN}_\infty$ as above, the equation
\begin{equation*}
  u_\alpha^\mu(t) = S(t)\bar u_{\alpha,0} + \int_0^t S(t-s)\,b_\mu^\alpha\bigl(s,u_\alpha^\mu(s)\bigr)\,ds + \int_0^t S(t-s)\,\Sigma_\mu^\alpha\bigl(s,u_\alpha^\mu(s)\bigr)\,dW^Q_\alpha(s)
  \label{eq:frozen-star}
\end{equation*}
admits a unique adapted mild solution $u_\alpha^\mu\in L^2\bigl(\Omega;\mathcal X_T\bigr).$

\item[(iv)] The family $ F(\mu)_\alpha\coloneqq\calL\bigl(u_\alpha^\mu(\cdot)\bigr)$, $ \alpha\in I$, belongs to $\widetilde{\calN}_\infty$.
\end{itemize}
\end{lemma}

\begin{proof}
    The claims in (i) and (ii) come from the boundedness and Lipschitz properties of $g$ and $h$, together with the boundedness of the DGMs. Indeed, $(t,z)\mapsto z(t)$ is continuous on $[0,T]\times\mathcal X_T$, so $(\beta,t)\mapsto\mu_{\beta,t}$ is a Borel probability kernel. Integration against this kernel and the Borel kernels $\eta^\alpha$, $\hat\eta^\alpha$ shows that the coefficients are jointly Borel in $(\alpha,t,x)$. These are Bochner integrals in the separable spaces $H$ and $L_2^{0,Q}$. Moreover, for (ii), we have
\begin{equation*}
  \norm{b_\mu^\alpha(t,x)}_{H}
  \le
  \int_I\!\int_H \norm{g(x,y)}_{H}\,\mu_{\beta,t}(dy)\,\eta^\alpha(d\beta)
  \le
  B_g\,\eta^\alpha(I)\le B_g\,m_\eta,
\end{equation*}
and similarly
\begin{equation*}
  \norm{\Sigma_\mu^\alpha(t,x)}_{L_2^{0,Q}}
  \le
  B_h\,\hat\eta^\alpha(I)\le B_h\,m_{\hat\eta}.
\end{equation*}
The Lipschitz bounds in (ii) follow in the same way.

For (iii), since $b_\mu^\alpha$ and $\Sigma_\mu^\alpha$ are bounded and globally Lipschitz in the state variable, SPDE theory on Hilbert spaces yields a unique mild solution in $L^2(\Omega;\mathcal X_T)$ (cf. \cite{da2014stochastic}{, Section 7.1}). A more hands-on approach would follow similarly to the proof of Theorem \ref{thm:wp-particle} without the need for the product space. The continuous modification and finite path second moment of the stochastic convolution follow from Lemma \ref{lem:stoch-conv-max} and the boundedness of $\Sigma_\mu^\alpha$.

For (iv), first, using the semigroup bound \eqref{eq:semigroup-bound} and the stochastic-convolution maximal estimate \eqref{eq:stoch-conv-max}, we get a constant $C_T<\infty$ independent of $\alpha \in I$ such that
\begin{equation*}
  \eval\norm{u_\alpha^\mu}_{*,T}^2
  \le
  C_T\Bigl(
    1+\eval\norm{\bar u_{\alpha,0}}_{H}^2
  \Bigr).
\end{equation*}
The proof uses similar strategies to the ones used for the a priori bound of the finite particle system in Theorem \ref{thm:wp-particle}, but instead for the independent process (cf. Lemma \ref{lemma:appupper1}). With this bound, we get, together with \nameref{H7} and by taking the supremum on both sides, $\sup_{\alpha\in I}\eval\norm{u_\alpha^\mu}_{*,T}^2<\infty$, so, the uniform second-moment condition in $\widetilde{\calN}_\infty$ holds.

Next, we check measurability of $\alpha\mapsto F(\mu)_\alpha\in\calP_2(\mathcal X_T)$. For this, we define the Picard sequence by $u_{\alpha}^{\mu,0}(t)\coloneqq S(t)\bar u_{\alpha,0}$, and recursively for $n \geq 0$,
\begin{equation*}
  u_{\alpha}^{\mu,n+1}(t) \coloneqq S(t)\bar u_{\alpha,0} + \int_0^t S(t-s)\, b_\mu^\alpha\bigl(s,u_{\alpha}^{\mu,n}(s)\bigr)\,ds + \int_0^t S(t-s)\, \Sigma_\mu^\alpha\bigl(s,u_{\alpha}^{\mu,n}(s)\bigr)\,dW^Q_\alpha(s).
\end{equation*}
To verify Borel measurability of the laws, we may perform this iteration on an auxiliary standard probability space $\Omega'$ carrying a uniform random variable $V$ and an independent generalized $Q$-Wiener process $W^Q$, with the augmented filtration generated by both. A Borel randomization of the probability kernel $\alpha\mapsto\bar\mu_{\alpha,0}$ (cf. \cite{kallenberg2002foundations}, Lemma 3.22) gives initial variables $\mathcal R(\alpha,V)$ with the prescribed laws. We use these initial variables and the same $W^Q$ for every label in the auxiliary construction. The initial map is Borel into $L^2(\Omega';H)$. The jointly Borel, uniformly Lipschitz coefficient maps preserve Borel dependence on $\alpha$ in the corresponding $L^2$ spaces, and the deterministic and stochastic convolution maps are continuous into $L^2(\Omega';\mathcal X_T)$, by Cauchy--Schwarz and Lemma \ref{lem:stoch-conv-max}. Thus, each Picard iterate is Borel as a map from $I$ into $L^2(\Omega';\mathcal X_T)$. The law map is continuous from this space to $\calP_2(\mathcal X_T)$, since $W_{2,T}(\calL(X),\calL(Y))\le(\eval\norm{X-Y}_{*,T}^2)^{1/2}$. The resulting laws agree label by label with those of the original iteration, because the input law is $\bar\mu_{\alpha,0}\otimes\mathbb W^Q$ in both constructions. This argument uses Borel dependence of the coefficients and initial laws, rather than inferring it from measurability on the enlarged label space. To check convergence in the path norm, set
\begin{equation*}
  a_n(t)\coloneqq\sup_{\alpha\in I}
  \eval\norm{u_{\alpha}^{\mu,n+1}-u_{\alpha}^{\mu,n}}_{*,t}^2,
  \qquad n\ge0.
\end{equation*}
By the boundedness in (ii) and \eqref{eq:stoch-conv-max}, $a_0(T)<\infty$. The Lipschitz bounds in (ii), Cauchy--Schwarz for the drift, and \eqref{eq:stoch-conv-max} for the stochastic convolution give a constant $K_T<\infty$, independent of $n$ and $\alpha$, such that
\begin{equation*}
  a_n(t)\le K_T\int_0^t a_{n-1}(s)\,ds,
  \qquad
  a_n(T)\le a_0(T)\frac{(K_TT)^n}{n!},
  \qquad n\ge1.
\end{equation*}
Since $\sum_{n\ge0}\sqrt{(K_TT)^n/n!}<\infty$, the iterates are Cauchy in $L^2(\Omega;\mathcal X_T)$, uniformly in $\alpha$. Passing to the limit in the mild equation using the same Lipschitz and convolution estimates identifies the limit with $u_\alpha^\mu$ by uniqueness. Thus,
\begin{equation*}
  \sup_{\alpha\in I}
  \eval\norm{u_{\alpha}^{\mu,n}-u_\alpha^\mu}_{*,T}^2\to0,
\end{equation*}
as $n \to \infty$, and therefore, by minimality of the Wasserstein distance over couplings, also
\begin{equation*}
  \sup_{\alpha\in I}
  W_{2,T}\bigl(\calL(u_{\alpha}^{\mu,n}),\calL(u_\alpha^\mu)\bigr)\to0.
\end{equation*}
Hence, $\alpha\mapsto\calL(u_\alpha^\mu)=F(\mu)_\alpha$ is measurable as the pointwise limit of measurable maps into the Polish space $\calP_2(\mathcal X_T)$. We thus conclude that $F(\mu)\in\widetilde{\calN}_\infty$.
\end{proof}

By Lemma \ref{lem:admiss}, we get in particular that the map
\begin{equation*}
  F\colon\widetilde{\calN}_\infty\to\widetilde{\calN}_\infty,
  \qquad
  F(\mu)_\alpha\coloneqq\calL(u_\alpha^\mu(\cdot)),
\end{equation*}
is well-defined. We now get an estimate on the distance between the iterates of some $\nu_0 \in \widetilde{\calN}_\infty$ under $F$ in order to show that the iterates form a Cauchy sequence. Completeness (cf. Lemma \ref{lem:Ninfty-complete}) gives existence of a fixed-point of $F$, and its uniqueness follows from Gr\"onwall applied to two fixed-points. This is the well-posedness of the independent process.

\begin{proposition}[Existence and Uniqueness of the Independent Process] \label{prop:exist-uniq}
Under \nameref{H3}--\nameref{H6} and \nameref{H7}, there exists a unique $\mu=(\mu_\alpha)_{\alpha\in I}\in\widetilde{\calN}_\infty$ such that
\begin{equation*}
  \mu=F(\mu).
\end{equation*}
Equivalently, there exists a unique law-valued solution of the independent process \eqref{eq:indep-star}.
\end{proposition}

\begin{proof}
    Let $\mu,\nu\in\widetilde{\calN}_\infty$, and for $\alpha\in I$, we couple $u_\alpha^\mu$ and $u_\alpha^\nu$ by using the same initial condition $\bar u_{\alpha,0}$ and the same noise $W_\alpha^Q$. Set
\begin{equation}\label{eq:stab-diff-star}
      \Delta_\alpha(t)\coloneqq u_\alpha^\mu(t)-u_\alpha^\nu(t),
\end{equation}
so that
\begin{align*}
  \Delta_\alpha(t)
  &= \int_0^t S(t-s)\Bigl( b_\mu^\alpha\bigl(s,u_\alpha^\mu(s)\bigr) - b_\nu^\alpha\bigl(s,u_\alpha^\nu(s)\bigr) \Bigr)\,ds \\
  &\quad +\int_0^t S(t-s)\Bigl( \Sigma_\mu^\alpha\bigl(s,u_\alpha^\mu(s)\bigr) - \Sigma_\nu^\alpha\bigl(s,u_\alpha^\nu(s)\bigr) \Bigr)\,dW^Q_\alpha(s).
\end{align*}
\textbf{Step 1: Drift Term.} For $x\in H$,
\begin{equation*}
  \norm{b_\mu^\alpha(t,x)-b_\nu^\alpha(t,x)}_{H} = \norm{ \int_I \left( \int_H g(x,y)\,\mu_{\beta,t}(dy) - \int_H g(x,y)\,\nu_{\beta,t}(dy) \right)\eta^\alpha(d\beta) }_{H}.
\end{equation*}
Now, for $\xi\in H$ with $\norm{\xi}_{H}\le1$, the mapping $y \mapsto \varphi_{x,\xi}(y)\coloneqq\sp{g(x,y)}{\xi}_H$ belongs to $\mathrm{BL}(H)$ and satisfies
\begin{equation*}
  \norm{\varphi_{x,\xi}}_{\infty}\le B_g,
  \qquad
  \mathrm{Lip}(\varphi_{x,\xi})\le L_g,
\end{equation*}
thanks to \nameref{H4}. Hence, $ \norm{\varphi_{x,\xi}}_{\infty}+\mathrm{Lip}(\varphi_{x,\xi}) \le B_g+L_g.$ Therefore, by Def. \ref{def:dBL-H} and Remark \ref{rmk:dBL-W2},
\begin{equation*}
  \left|
    \int_H \sp{g(x,y)}{\xi}_H\,(\mu_{\beta,t}-\nu_{\beta,t})(dy)
  \right|
  \le
  C_g\,W_{2,t}(\mu_\beta,\nu_\beta),
\end{equation*}
with $C_g\coloneqq B_g+L_g$. Integrating over $\beta$ with respect to $\eta^{\alpha}$, taking the supremum over $\norm{\xi}_{H}\le1$, as well as using \nameref{H6} yields
\begin{equation*}
  \norm{b_\mu^\alpha(t,x)-b_\nu^\alpha(t,x)}_{H}
  \le
  C_g\,m_\eta\,
  W_{2,t}^{\widetilde{\calN}_\infty,\infty}(\mu,\nu).
\end{equation*}
Now, we add and subtract the term $b^\alpha_\mu\bigl(t,u^\nu_\alpha(t)\bigr)$ so that
\begin{equation*}
b^\alpha_\mu\bigl(t,u^\mu_\alpha(t)\bigr)-b^\alpha_\nu\bigl(t,u^\nu_\alpha(t)\bigr)
=
\Bigl(b^\alpha_\mu\bigl(t,u^\mu_\alpha(t)\bigr)-b^\alpha_\mu\bigl(t,u^\nu_\alpha(t)\bigr)\Bigr)
+
\Bigl(b^\alpha_\mu\bigl(t,u^\nu_\alpha(t)\bigr)-b^\alpha_\nu\bigl(t,u^\nu_\alpha(t)\bigr)\Bigr).
\end{equation*}
Hence, by \(\|x+y\|_H^2\le 2\|x\|_H^2+2\|y\|_H^2\),
\begin{align*}
  &\left\|b^\alpha_\mu\bigl(t,u^\mu_\alpha(t)\bigr)-b^\alpha_\nu\bigl(t,u^\nu_\alpha(t)\bigr)\right\|_H^2 \\
  &\quad\le 2\left\|b^\alpha_\mu\bigl(t,u^\mu_\alpha(t)\bigr)-b^\alpha_\mu\bigl(t,u^\nu_\alpha(t)\bigr)\right\|_H^2 \\
  &\qquad + 2\left\|b^\alpha_\mu\bigl(t,u^\nu_\alpha(t)\bigr)-b^\alpha_\nu\bigl(t,u^\nu_\alpha(t)\bigr)\right\|_H^2.
\end{align*}
The first term is bounded by the Lipschitz estimate from Lemma \ref{lem:admiss} (ii), yielding
\begin{equation*}
\left\|b^\alpha_\mu\bigl(t,u^\mu_\alpha(t)\bigr)-b^\alpha_\mu\bigl(t,u^\nu_\alpha(t)\bigr)\right\|_H^2
\le L_g^2 m_\eta^2 \|\Delta_\alpha(t)\|_H^2,
\end{equation*}
while the second term is bounded by the other estimate we showed above,
\begin{equation*}
\left\|b^\alpha_\mu\bigl(t,u^\nu_\alpha(t)\bigr)-b^\alpha_\nu\bigl(t,u^\nu_\alpha(t)\bigr)\right\|_H^2
\le C_g^2 m_\eta^2 \Bigl[W^{\widetilde{\calN}_\infty,\infty}_{2,t}(\mu,\nu)\Bigr]^2.
\end{equation*}
Combining this with the Lipschitz bound from Lemma \ref{lem:admiss} (ii) gives
\begin{equation}
  \norm{ b_\mu^\alpha\bigl(t,u_\alpha^\mu(t)\bigr) - b_\nu^\alpha\bigl(t,u_\alpha^\nu(t)\bigr) }_{H}^2 \le 2L_g^2m_\eta^2\norm{\Delta_\alpha(t)}_{H}^2 + 2C_g^2m_\eta^2 \Bigl[ W_{2,t}^{\widetilde{\calN}_\infty,\infty}(\mu,\nu) \Bigr]^2.
  \label{eq:drift-stab-star}
\end{equation}
\noindent\begin{minipage}{\linewidth}
\noindent\textbf{Step 2: Stochastic Term.} A similar argument gives
\begin{equation}
  \norm{ \Sigma_\mu^\alpha\bigl(t,u_\alpha^\mu(t)\bigr) - \Sigma_\nu^\alpha\bigl(t,u_\alpha^\nu(t)\bigr) }_{L_2^{0,Q}}^2 \le 2L_h^2m_{\hat\eta}^2\norm{\Delta_\alpha(t)}_{H}^2 + 2C_h^2m_{\hat\eta}^2 \Bigl[ W_{2,t}^{\widetilde{\calN}_\infty,\infty}(\mu,\nu) \Bigr]^2,
  \label{eq:diff-stab-star}
\end{equation}
where $C_h\coloneqq B_h + L_h$.
\end{minipage}\par

\textbf{Step 3: Combine and Bound (Lemma \ref{lemma:appupper2}).} Applying \eqref{eq:drift-stab-star}, \eqref{eq:diff-stab-star}, the semigroup bound \eqref{eq:semigroup-bound}, Cauchy--Schwarz in time for the drift convolution, and the stochastic-convolution maximal estimate \eqref{eq:stoch-conv-max}, we get constants $C_1,C_2<\infty$ such that
\begin{align}
  \eval\norm{\Delta_\alpha}_{*,t}^2
  &\le
  C_1\int_0^t \eval\norm{\Delta_\alpha}_{*,s}^2\,ds
  +
  C_2\int_0^t
  \Bigl[
    W_{2,s}^{\widetilde{\calN}_\infty,\infty}(\mu,\nu)
  \Bigr]^2\,ds,
  \label{eq:stab-Gronwall-star}
\end{align}
see Lemma \ref{lemma:appupper2}. By the definition of $\Delta_\alpha$ and the minimality of the Wasserstein distance with respect to all such couplings,
\begin{equation}\label{eq:help12}
W_{2,t}\bigl(F(\mu)_\alpha,F(\nu)_\alpha\bigr)^2
  \le
  \eval\norm{\Delta_\alpha}_{*,t}^2.
\end{equation}
Since $t\mapsto\sup_{\alpha\in I}\eval\norm{\Delta_\alpha}_{*,t}^2$ is monotone and, by Lemma \ref{lem:admiss} (iv), bounded, taking the supremum over \(\alpha\in I\) in \eqref{eq:stab-Gronwall-star}, applying Gr\"onwall's inequality, and then using \eqref{eq:help12} yields
\begin{align*}
\Bigl[
W_{2,t}^{\widetilde{\cal N}_\infty,\infty}
\bigl(F(\mu),F(\nu)\bigr)
\Bigr]^2
&\le
\sup_{\alpha \in I} \eval \norm{\Delta_{\alpha}}_{*, t}^2 \\
&\le
C_2e^{C_1t}
\int_0^t
\Bigl[
W_{2,s}^{\widetilde{\cal N}_\infty,\infty}(\mu,\nu)
\Bigr]^2\,ds \\
&\leq C \int_0^t
\Bigl[
W_{2,s}^{\widetilde{\cal N}_\infty,\infty}(\mu,\nu)
\Bigr]^2\,ds,
\end{align*}
for some constant $C=C(T,\omega,L_g,L_h,B_g,B_h,m_\eta,m_{\hat\eta})< \infty$. Thus,
\begin{equation}\label{eq:stab-final-star}
  \Bigl[
    W_{2,t}^{\widetilde{\calN}_\infty,\infty}\bigl(F(\mu),F(\nu)\bigr)
  \Bigr]^2
  \le
  C\int_0^t
  \Bigl[
    W_{2,s}^{\widetilde{\calN}_\infty,\infty}(\mu,\nu)
  \Bigr]^2\,ds.
\end{equation}
\textbf{Step 4: Iterates Are Cauchy.} Now take some $\nu_0\in\widetilde{\calN}_\infty$ and define
\begin{equation*}
a_n(t) \coloneqq \Bigl[ W_{2,t}^{\widetilde{\calN}_\infty,\infty} \bigl(F^{n+1}(\nu_0),F^n(\nu_0)\bigr) \Bigr]^2.
\end{equation*}
By \eqref{eq:stab-final-star},
\begin{equation*}
  a_n(t)\le C\int_0^t a_{n-1}(s)\,ds,
  \qquad n\ge1,
\end{equation*}
so, by induction,
\begin{equation*}
  a_n(T)\le \frac{(CT)^n}{n!}\,a_0(T).
\end{equation*}
Since $\sum_{n\ge0}\sqrt{(CT)^n/n!}<\infty$, the triangle inequality shows that $(F^n(\nu_0))_{n\ge0}$ is Cauchy in the complete metric space $\bigl(\widetilde{\calN}_\infty,W_{2,T}^{\widetilde{\calN}_\infty,\infty}\bigr)$ (cf. Lemma \ref{lem:Ninfty-complete}), and therefore converges to some $\mu\in\widetilde{\calN}_\infty$.

Taking \(t=T\) in \eqref{eq:stab-final-star} and using \(W_{2,s}^{\widetilde{\calN}_\infty,\infty}(\mu,\nu)\le W_{2,T}^{\widetilde{\calN}_\infty,\infty}(\mu,\nu)\) for \(s\le T\) and the standard inequality on integrals, we get
\begin{equation*}
W_{2,T}^{\widetilde{\calN}_\infty,\infty}\bigl(F(\mu),F(\nu)\bigr)
\le \sqrt{CT}
W_{2,T}^{\widetilde{\calN}_\infty,\infty}(\mu,\nu),
\end{equation*}
showing that \(F\) is Lipschitz in $\bigl(\widetilde{\calN}_\infty,W_{2,T}^{\widetilde{\calN}_\infty,\infty}\bigr)$. Hence, in particular, it is continuous, so that $F(\mu) = \mu$. Finally, if $\mu$ and $\nu$ are two fixed-points, then, yet again, \eqref{eq:stab-final-star} implies
\begin{equation*}
  \Bigl[
    W_{2,t}^{\widetilde{\calN}_\infty,\infty}(\mu,\nu)
  \Bigr]^2
  \le
  C\int_0^t
  \Bigl[
    W_{2,s}^{\widetilde{\calN}_\infty,\infty}(\mu,\nu)
  \Bigr]^2\,ds
\end{equation*}
and Gr\"onwall's lemma yields $\mu=\nu$.
\end{proof}

\end{section}